\documentclass[11pt,a4paper,reqno]{article}
\usepackage[utf8]{inputenc}
\usepackage{graphicx}
\usepackage[margin=1in]{geometry}
\usepackage{authblk}
\usepackage[english]{babel}
\usepackage{mathtools}
\usepackage{amsthm,amssymb}
\usepackage{esint}
\usepackage{amsmath}
\usepackage{mathrsfs}
\usepackage{parskip}
\usepackage{comment}
\usepackage[labelformat=simple]{subcaption}
\usepackage[backend=biber]{biblatex}
\usepackage{newtxmath}
\usepackage{newtxtext}
\usepackage{multirow}
\usepackage[table,xcdraw]{xcolor}
\usepackage{enumitem}
\usepackage{hyperref}
\usepackage{multirow}
\usepackage{esint}
\usepackage{array}

\usepackage{caption}

\usepackage{titlesec}

\hypersetup{                          
	colorlinks=true,                
        breaklinks=true,                
	urlcolor= cyan,                
	linkcolor= blue,                               
	bookmarksopen=false,
	citecolor=blue,
	linkcolor=blue,
	filecolor=black,
	citecolor=magenta,
	linkbordercolor=red
}
\usepackage{pgfplots}
\usepackage{tikz}
\usetikzlibrary{arrows.meta, positioning}
\usepackage{caption}
\usepackage{biblatex}
\usepackage{appendix}
\usepackage{chngcntr}
\usepackage{enumitem}
\usepackage[usenames,dvipsnames]{pstricks}
\usepackage{pstricks-add}
\usepackage{epsfig}
\usepackage{pst-grad} 
\usepackage{pst-plot} 
\usepackage[space]{grffile} 
\usepackage{etoolbox} 
\makeatletter 
\patchcmd\Gread@eps{\@inputcheck#1 }{\@inputcheck"#1"\relax}{}{}
\makeatother
\usepackage{tabularx}
\usepackage{array}

\newcolumntype{Y}{>{\centering\arraybackslash}X}

\pgfplotsset{compat=1.18, width=6cm}

\numberwithin{equation}{section}

\mathtoolsset{showonlyrefs} 
\newcounter{Hentry}

\newcolumntype{C}[1]{>{\centering\arraybackslash}m{#1}}
\theoremstyle{plain}
\newtheorem{theorem}{Theorem}[section]
\newtheorem{appthm}{Theorem}

\newtheorem{definition}[theorem]{Definition}

\newtheorem{lemma}[theorem]{Lemma}
\newtheorem{remark}[theorem]{Remark}

\newtheorem{corollary}{Corollary}[section]

\usepackage{tikz}

\begin{document}

\title{Convergence and unified error analysis of a reaction--diffusion equation with a nonlinear Lipschitz continuous reaction term using nonstandard FEMs in space}

\author[1]{Gopikrishnan Chirappurathu Remesan\thanks{mail:
		\href{mailto:gopikrishnan@iitpkd.ac.in}{gopikrishnan@iitpkd.ac.in}}}
\author[1]{Gokul Santhosh \thanks{mail:
		\href{mailto:212304003@smail.iitpkd.ac.in }{212304003@smail.iitpkd.ac.in}}}

\date{\today}

\affil[1]{\small{Department of Mathematics, Indian Institute of Technology Palakkad, Kanjikode, Palakkad, Kerala, 678623}}

\maketitle

\begin{abstract}
     This article discusses a unified framework for the analysis of lowest--order nonstandard finite element methods in space, such as the Crouzeix–Raviart (CR)  and the discontinuous Galerkin (dG) method,  with the backward Euler scheme in time, for a second--order semilinear parabolic equation subject to appropriate initial and boundary conditions. The proposed framework accommodates a generic Lipschitz continuous nonlinearity with a low regularity source term $f \in H^1(0,T;H^{-s}(\Omega))$ with $0\leq s\leq1$ wherever possible, and additional regularity on $f$ when imposed is explicitly mentioned. This necessitates the introduction of a smoother operator $Q=JI_{\mathrm{CR}}:V_h\to V$, where $I_{\mathrm{CR}}$ denotes the CR interpolation operator and \(J\) is a companion operator to handle the low--regularity source term within the nonconforming discretisation framework.   The existence and uniqueness of weak solutions via convergence analysis are established using the Faedo--Galerkin method. A set of abstract hypotheses establishes the best approximation property of the Ritz projection operator, which allows for semidiscrete and fully discrete error analysis.  A priori error estimates for both semi and fully discrete schemes are presented. Numerical experiments are conducted to validate the theoretical estimates. 
\end{abstract}



\section{Introduction}
This article presents a unified framework for a priori error analysis of   \emph{backward Euler in time} and \emph{piecewise linear finite elements in space}  discretisations applied to the time--dependent second--order in space equation:
\begin{align}
\left.
\begin{array}{rll} \label{eqn:Lmodel}
    \partial_t c -\eta \Delta c+ \mathfrak{g}(t,x,c)  = f \;\; \text{in}\;\;\Omega_{T},
\end{array}
\right.
\end{align}
with initial and boundary conditions given by
\begin{align*}
    c(0,\bullet) &= c_{\mathrm{ini}}(\bullet)  \;\; \mathrm{in}\;\; \Omega \;\; \text{and}\;\; c(t,\bullet)=0\;\; \text{on} \;\; \partial\Omega.
\end{align*}
Here, $\Omega\subset \mathbb{R}^2$ is a bounded polygonal domain with the Lipschitz continuous boundary $\partial \Omega$, $\Omega_{T} := (0,T) \times \Omega$ is the time--space domain, and $T > 0$ is the final time. The unknown $c:\Omega_{T} \to \mathbb{R}$ is a  function of the time--space variable $(t,\boldsymbol{x}).$  The constant $\eta>0$ is the coefficient of diffusivity. The term $\mathfrak{g}(t,x,c)$ is a nonlinear Lipschitz continuous function in  the unknown $c=c(t,\boldsymbol{x})$ and $f$ is a time--dependent source term.  In this article, it is assumed that the source term  $f\in H^1(0,T;H^{-s}(\Omega))$ with $0\leq s \leq1$ and the initial condition $c_{\mathrm{ini}} \in H_0^1(\Omega).$ Whenever additional regularity on $f$ and $c_\mathrm{ini}$ are required, it is explicitly mentioned. 

\medskip \noindent In the sequel, the terms finite element methods, Crouzeix--Raviart, and discontinuous Galerkin are abbreviated as FEM, CR, and dG, respectively.
\subsection{Physical relevance} \label{sec:Phy_rel}
Several problems from the
natural sciences conform to~\eqref{eqn:Lmodel} with an appropriate choice of $\mathfrak{g}(t,x,\bullet)$ and $f(\bullet)$.  
A crucial problem that fits~\eqref{eqn:Lmodel} originates from the mathematical modelling of avascular tumour growth. Such models are essential to understand the early stages of cancer development.  A seminal biphasic  model of avascular tumour growth is presented by C. J. W. Breward, H. M. Byrne, and C. E. Lewis in~\cite{byrne2002two}. 
In this model, the external diffusing nutrient concentration $c(t,\boldsymbol{x})$ is governed by a  
 time--dependent second--order in space semilinear reaction--diffusion equation:
\begin{align}
\left.
\begin{array}{rll} \label{eqn:Nmodel}
    \partial_t c -\eta \Delta c  +\displaystyle\frac{Q_0\alpha c}{1+Q_1 |c|}=0 \;\; \text{in}\;\;\Omega_{T}, 
\end{array}
\right.
\end{align}
with the initial and boundary conditions given by $c(0,\bullet) = c_{\mathrm{ini}}(\bullet)$ in $\Omega$ and $c(t,\bullet)=0$ on $\partial \Omega$.
The nutrient concentration $c:\Omega_{T} \to \mathbb{R}$ and the volume fraction of tumour cells $\alpha:\Omega_{T} \to \mathbb{R}$ are functions of $(t,\boldsymbol{x}).$ The constant $\eta>0$ is the coefficient of diffusivity that controls the ease of nutrients to diffuse through the tumour tissue. The positive constants $Q_0$ and $Q_1$ control the consumption of nutrients by the tumour cells for their proliferation.
This article assumes that the cell volume fraction is an \emph{a priori} given data that depends on time and space with the minimal regularity $\alpha \in L^\infty(\Omega_{T})$ and the temporal derivative $\partial_t \alpha \in L^2(0,T;L^2(\Omega)).$  To apply the abstract regularity result, we regard the additional time--space dependent variable $\alpha(t,x)$ as part of  the nonlinear function  defined by $\mathfrak{g}(t,x,c) := Q_0 \alpha(t,x) c/(1 + Q_1|c|).$ Thus, the analysis developed in this article applies to~\eqref{eqn:Nmodel} with $f  = 0$ and $\mathfrak{g}(t,x,c) = Q_0 \alpha(t,x) c/(1 + Q_1|c|)$, which is a Lipschitz continuous function in $c.$

\medskip
Another problem that fits~\eqref{eqn:Lmodel} is a modified Michaelis--Menten saturation kinetics arising from enzyme--catalyzed biochemical reactions~\cite{DF}. 
Here, the enzyme concentration $S : \Omega_T \rightarrow \mathbb{R}$ is governed by the following reaction--diffusion equation:
\begin{align}
\left.
\begin{array}{rll} \label{eqn:Mmodel}
    \partial_t S -D \Delta S  +\displaystyle\frac{kE_0 S}{|S|+K_M}= f \;\; \text{in}\;\;\Omega_{T}.
\end{array}
\right.
\end{align}
The parameter $D>0$ is the diffusivity coefficient,  $K_M>0$ is the Michaelis--Menten rate constant, $k$ and $E_0$ are positive constants, and $f$ is the external substrate supply.

\medskip \noindent 
The preceding examples exhibit physically relevant reaction–diffusion equations that admit the abstract representation~\eqref{eqn:Lmodel}. The remainder of the paper is devoted to the development of a unified finite element framework for~\eqref{eqn:Lmodel}. Under minimal structural assumptions on $\mathfrak{g}(t,x,\bullet)$ and $f(\bullet)$, convergence analysis that leads to well--posedness, stability, and error estimates for the discrete solutions are established making the analysis directly applicable to a broad class of semilinear problems.


\subsection{Literature review}
Time--dependent second--order in space equations have been widely studied both analytically and numerically due to their applications in heat conduction, diffusion–reaction processes, population dynamics, chemical kinetics, and biological systems (see Section~\ref{sec:Phy_rel}). A comprehensive treatment of the theory of Galerkin methods for parabolic problems is presented in V. Thomée's monograph \emph{Galerkin Finite Element Methods for Parabolic Problems}~\cite{Vidal}. 

M. Wheeler in~\cite{wheeler_1973} established a priori $L^2$ error estimates for Galerkin approximations applied to second--order nonlinear parabolic equation with  a globally Lipschitz continuous reaction term.  V. Thom\'{e}e and L. R. Wahlbin investigated Galerkin type approximations of semilinear parabolic equations with a Lipschitz continuous nonlinearity and homogeneous Dirichlet boundary conditions in~\cite{Galerkin_Methods_1975}. Here, they established optimal--order error estimates in $L^2$ and $H^1$ norms.
M. Zl\'{a}mal in~\cite{Zlamal_1977} presented finite element error analysis for a nonlinear parabolic initial--boundary value problem of the form $\alpha(t,\boldsymbol{x})\partial_tu=Pu,$ where $P$ is a nonlinear second--order elliptic operator with globally Lipschitz continuous coefficients. C. Johnson, S. Larsson, V. Thom\'{e}e, and L. R. Wahlbin in~\cite{Thomee_1987} proved error estimates for spatially discrete approximations of semilinear parabolic equations with a nonsmooth initial data and a smooth nonlinear reaction term. 
M. Crouzeix, V. Thom\'{e}e, and L. R. Wahlbin in~\cite{Thomee_1989} considered an  initial data of low regularity with the same assumptions as in~\cite{Thomee_1987}. S. L.  Keeling in~\cite{Keeling_1990} analysed Galerkin and Runge--Kutta discretisations of semilinear parabolic equations with a locally  Lipschitz continuous reaction term and proved high--order  convergence and addressed order reduction associated with time integration. Later, G. Akrivis and C. Makridakis in~\cite{GAkrivis_2004} developed continuous and discontinuous Galerkin time--stepping methods for nonlinear parabolic equations under local and global Lipschitz continuous coefficients, proving existence, uniqueness, and optimal a priori error estimates in an abstract Hilbert space framework. In~\cite{Suli_2007}, A. Lasis and E. S\"{u}li considered the hp--version of discontinuous Galerkin finite element method with interior penalty for semilinear parabolic equations with a locally Lipschitz continuous nonlinearity. In~\cite{Yang_2020}, a two--step backward differentiation formula (BDF2) Galerkin method is investigated and optimal error estimates in $L^2$ and $H^1$ norms are obtained.
W. Wang, J. Li, and C. Jin studied the semilinear parabolic equation with a locally Lipschitz continuous nonlinearity in~\cite{Wang_2024} and established error estimates for fully discrete finite element approximations. Recently, in~\cite{R_2025}, dG time--stepping methods have been developed for semilinear parabolic equations satisfying mild growth assumptions with a locally Lipschitz continuous reaction term.

Table~\ref{tab:LR} summarises seminal articles (though not exhaustive) on FE approximations of semilinear time--dependent equations, conditions on the nonlinearity, and error estimates. The norm on $\ell^\infty(0,T;H)$ in Table~\ref{tab:LR} represents $\max\limits_{\substack{1\leq n \leq N}}\|u(t_n)-u_h^n\|_H,$ where $H=L^2(\Omega)$ or $H=H^1(\Omega).$

\begin{table}[h!]
\centering
\small
\caption{\textbf{List of articles with their nonlinearity assumptions and their final error estimates}}
\label{tab:LR}
\renewcommand{\arraystretch}{1.6}

\resizebox{\textwidth}{!}{%
\begin{tabular}{|c|>{\centering\arraybackslash}m{10.3cm}|>{\centering\arraybackslash}m{5.5cm}|c|}
\hline

\textbf{Year} &
\textbf{Assumptions on nonlinear reaction term} &
\textbf{Norms used for error estimates} & \textbf{Reference}\\ \hline

1973
& Globally Lipschitz continuous
& $L^\infty(0,T;L^2(\Omega))$ and $L^\infty(0,T;H^1_0(\Omega))$  & \cite{wheeler_1973}
\\ \hline

 1975
& Smooth, globally Lipschitz continuous
& $L^\infty(0,T;L^2(\Omega))$ and $L^\infty(0,T;H^1(\Omega))$ &\cite{Galerkin_Methods_1975}

\\ \hline

1977
& Globally Lipschitz continuous coefficients of the nonlinear operator $P$
& $\ell^\infty(0,T;L^2(\Omega))$ & \cite{Zlamal_1977}

\\ \hline

 1987
&
\parbox{8.8cm}{\centering
Smooth $\mathfrak{g}(t,x,\bullet)$ with
$
|\mathfrak{g}(t,x,\bullet)|,\;
|\mathfrak{g}'(t,x,\bullet)|\le B
$
}
& $L^\infty(0,T;L^2(\Omega))$ and $L^2(0,T;H^1(\Omega,\mathcal{T}_h))$  & \cite{Thomee_1987}

\\ \hline

 1989
&
\parbox{8.8cm}{\centering
Smooth $\mathfrak{g}(t,x,\bullet)$ with
$
|\mathfrak{g}(t,x,\bullet)|,\;
|\mathfrak{g}'(t,x,\bullet)|\le B
$
}
&$L^\infty(0,T;L^2(\Omega))$ and $L^2(0,T;H^1(\Omega,\mathcal{T}_h))$ & \cite{Thomee_1989}

\\ \hline

 1990
& Locally Lipschitz continuous
& $\ell^\infty(0,T;L^2(\Omega))$ and $\ell^\infty(0,T;H^1(\Omega))$& \cite{Keeling_1990}

\\ \hline

 2004
& Locally and globally Lipschitz continuous coefficients
& $L^\infty(0,T;L^2(\Omega))$ and  $L^2(0,T;H^1(\Omega))$ & \cite{GAkrivis_2004}

\\ \hline

 2007
&
\parbox{10cm}{%
\[
\begin{aligned}
\text{Locally Lipschitz continuous with growth }& \text{condition:}\\
|\mathfrak{g}(\bullet,t,w)-\mathfrak{g}(\bullet,t,v)|
\le
G_{\mathfrak g}(1+|w|+|v|)^{\gamma}|w-v|,
 &\text{for }G_{\mathfrak g}>0,\ \gamma\ge0
\end{aligned}
\]
}
&  $L^2(0,T;H^1(\Omega,\mathcal{T}_h))$ and $L^\infty(0,T;L^2(\Omega))$  & \cite{Suli_2007}

\\ \hline

 2020
&
\parbox{8cm}{%
\[
\begin{aligned}
\text{Smooth}  \;\mathfrak{g}(t,x,\bullet)\text{ with } 
|\mathfrak{g}'(t,x,\bullet)|
\le  C& (1+|\bullet|^p)
\text{ for arbitrary }p,\\
|\mathfrak{g}(t,x,\bullet)|
+|\mathfrak{g}'(t,x,\bullet)|
+|\mathfrak{g}''&(t,x,\bullet)|
\le C.
\end{aligned}
\]
}
& $\ell^\infty(0,T;L^2(\Omega))$ and $\ell^\infty(0,T;H^1(\Omega))$ & \cite{Yang_2020}

\\ \hline

 2024
& Locally Lipschitz continuous
&  $\ell^\infty(0,T;L^2(\Omega))$ and $\ell^\infty(0,T;H^1(\Omega))$ & \cite{Wang_2024}

\\ \hline

 2025
&
\parbox{9cm}{%
\[
\begin{aligned}
\text{Locally Lipschitz continuous with mild}&  \text{ growth condition:}\\
|\mathfrak{g}(t,x,w)-\mathfrak{g}(t,x,v)|
\le
T_{\mathfrak g}(1+|w|+|v|)^\gamma |&w-v|,
\text{for }T_{\mathfrak g}>0,\ \gamma\ge0
\end{aligned}
\]
}
& $L^\infty(0,T;L^2(\Omega))$ and $L^2(0,T;H^1(\Omega))$  & \cite{R_2025}

\\ \hline

\end{tabular}%
}
\end{table}

 The analysis in this article employs the crucial features of the interpolation operator $I_\mathrm{CR}$~\cite{Guaranteedlowerbd,Ell_reg}, smoother operator $J$~\cite{Ell_reg}, and modified Ritz projection operator $R_h$~\cite{SemiFullyDisAn}. C. Carstensen and J. Gedicke~\cite{Guaranteedlowerbd}  employed the nonconforming Crouzeix–-Raviart (CR) interpolation operator $I_\mathrm{CR}$
 as a fundamental analytical tool in the study of the CRFEM.  C. Carstensen and N. Nataraj in~\cite{Ell_reg} presented a unified a priori and a posteriori error analysis of nonstandard finite element methods applied to the $\rm m$--harmonic problem with modified right hand side, allowing for general source terms in the dual space $H^{-\rm m}(\Omega).$
 They established best approximation properties, convergence rates in weaker Sobolev norms, and reliable residual--based a posteriori error estimates, making the analysis particularly relevant for data of low regularity.
 The convergence and error analysis of the Extended Fisher--Kolmogorov (EFK)  equation are presented by P. Danumjaya and A. K. Pani in~\cite{PaniD}. Recently, A. Das, N. Nataraj, and G. C. Remesan in~\cite{SemiFullyDisAn} presented a unified framework for the analysis of backward Euler in time and lowest--order FE in space schemes applied to the EFK equation. 

\begin{figure}[h!]
\centering

\begin{tikzpicture}[
    every node/.style={font=\small},
    line/.style={draw=blue, line width=1.2pt},
    arrow/.style={->, draw=blue, line width=1.2pt}
]

\def\yA{3}
\def\yB{1}
\def\yC{-1}
\def\yD{-3}

\draw[line] (-2.4,3) -- (-2.4,-3);

\draw[line] (-2.4,\yA) -- (-3,\yA);
\draw[line] (-2.4,\yB) -- (-3,\yB);
\draw[line] (-2.4,\yC) -- (-3,\yC);
\draw[line] (-2.4,\yD) -- (-3,\yD);

\node[left, align=center] at (-3.1,\yA)
{Existence of an interpolation\\operator $I_\mathrm{CR}:V+V_h\to S$\\
\textcolor{red}{J. Gedicke \emph{et al.}} (2014~\cite{Guaranteedlowerbd}),\\
\textcolor{red}{N. Nataraj \emph{et al.}} (2021~\cite{Ell_reg})};

\node[left, align=center] at (-3.1,\yB)
{Existence of a companion\\operator $J:S \to V$\\
\textcolor{red}{N. Nataraj \emph{et al.}} (2021~\cite{Ell_reg})};

\node[left, align=center] at (-3.1,\yC)
{Convergence analysis\\of EFK equation\\
\textcolor{red}{P. Danumjaya \emph{et al.}} (2006~\cite{PaniD})};

\node[left, align=center] at (-3.1,\yD)
{Error analysis of EFK equation\\using modified Ritz projection\\
\textcolor{red}{A. Das \emph{et al.}} (2025~\cite{SemiFullyDisAn})};

\node[left, align=center,
      draw=magenta,
      line width=1.4pt,
      minimum width=3.5cm,
      minimum height=2.1cm]
      (box) at (3.5,0)
      {\textbf{Current Work}\\
       \textcolor{black}{Convergence and }\\
       \textcolor{black}{ a priori error } \\
       \textcolor{black}{ analysis of} \eqref{eqn:Lmodel}};


\draw[arrow] (-2.4,0) -- (box.west);

\end{tikzpicture}

\caption{Schematic diagram of the current work. Here, $S$ is the CR space with homogeneous boundary condition, $V=H_0^1(\Omega)$ (resp. $V_h\subset H^1(\mathcal{T})$) is the continuous  (resp. discrete) space. }
\label{fig:timechart}
\end{figure}
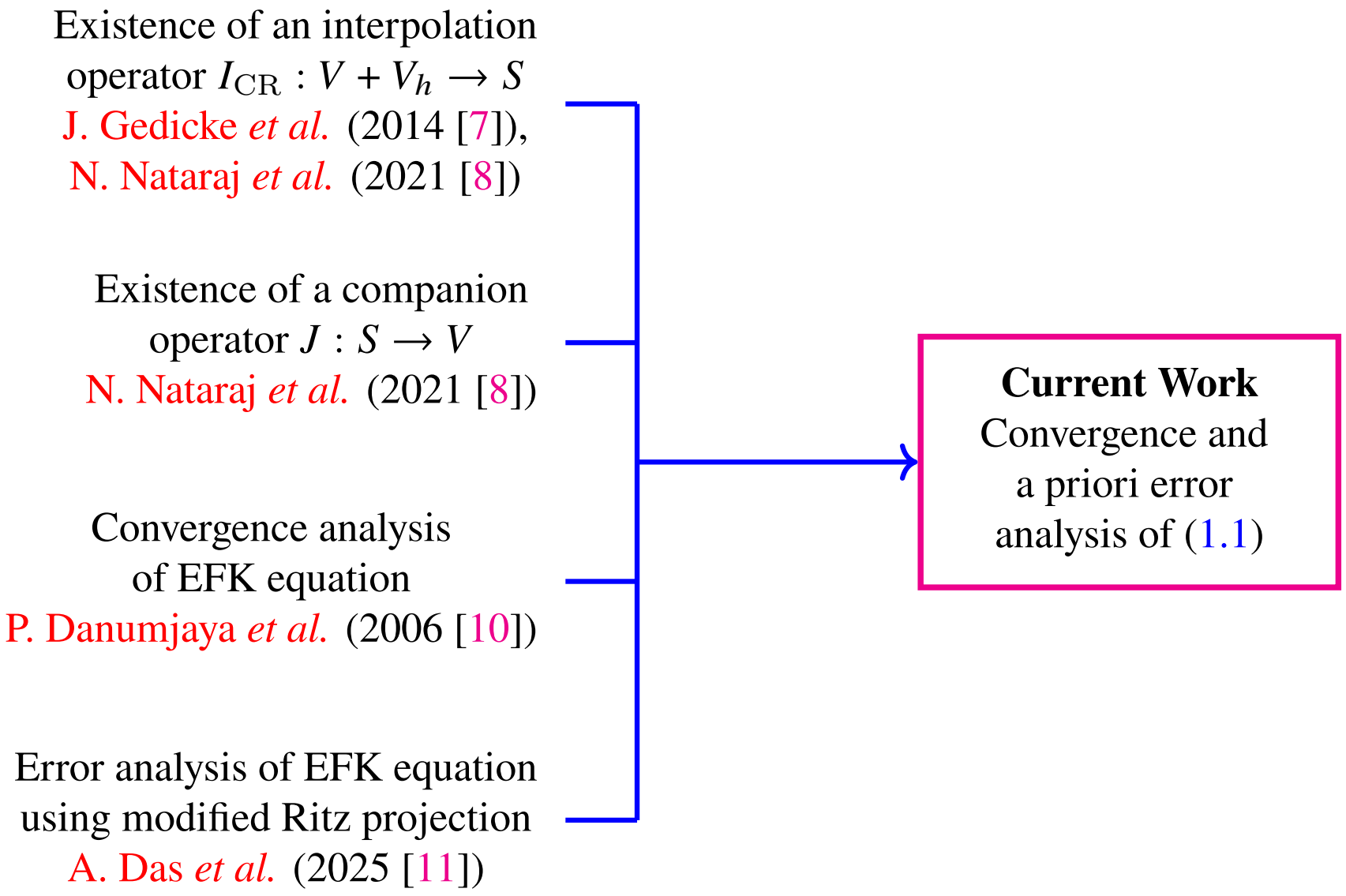

 This article presents a unified framework for a priori error analysis of backward Euler in time and lowest--order FEMs in space such as CR and dG schemes applied to second order time--dependent  equations with a generic Lipschitz continuous nonlinear reaction term $\mathfrak{g}(t,x,\bullet)$ and a rough source term $f\in H^1(0,T;H^{-s}(\Omega)).$ The semidiscrete and fully discrete error analysis are carried out through the Ritz projection operator from~\cite{SemiFullyDisAn}. A flow chart showing the evolution of the current work is depicted in Figure~\ref{fig:timechart}.

\subsection{Contributions}
The principal contributions of this article are as follows.
\begin{enumerate}
    \item \textbf{\emph{Unified framework for second--order in space equation}:} This article discusses a unified framework for analysis of lowest--order FEMs in space such as CR and dG, and a backward Euler in time for the second--order in space semilinear equation. The proposed framework provides a systematic and coherent approach to the well--posedness, stability, and a priori error analysis of these discretisation schemes. 
    \item \textbf{\emph{Generic Lipschitz continuous nonlinearity with minimal assumptions}:} The analysis of the proposed framework is carried out with only three assumptions on a generic Lipschitz continuous nonlinearity (see \ref{hyp:A1}--\ref{hyp:A3}). These minimal hypotheses enable the results to be readily applied to larger classes of semilinear time--dependent models.
    \item\textbf{\emph{Rough source term}:} Unlike most existing works that assume much smoother source terms, we establish semidiscrete and fully discrete error estimates for second--order in space semilinear PDE with a low--regularity source term  $f \in H^1(0,T;H^{-s}(\Omega))$ with $0\leq s\leq1$ \emph{wherever possible} and additional regularity on $f$ when imposed is explicitly mentioned. Accommodating such a low--regularity source term $f$ necessitates the introduction of a smoother operator $Q$, thereby enabling the duality pairing through the term $f(Qv_h)$ and extending the analysis beyond the classical setting. 
    \item\textbf{\emph{Convergence analysis leading to existence of solution}:} We employ a Faedo--Galerkin approximation to~\eqref{eqn:Lmodel} and derive uniform a priori estimates for the resulting approximate solutions. By exploiting compactness arguments and passing to the limit in the semilinear nonlinear term, we establish the strong convergences of the approximate sequence, thereby obtaining the existence of a weak solution to the continuous problem.
    \item\textbf{\emph{Error estimates for semidiscrete and fully discrete schemes}:} A priori semidiscrete error estimates for the proposed unified scheme is established. Furthermore, employing  backward Euler scheme in time, we obtain the corresponding fully discrete error estimates, leading to the  convergence of the numerical solution.
    \item\textbf{\emph{Numerical experiments that validate theoretical results}:} Numerical experiments are presented to validate the theoretical estimates for the proposed unified scheme for both  CRFEM and dG schemes.  The convergence rates in  $L^2$   and discrete energy norms are also demonstrated.

\end{enumerate}

 \subsection{Organization}
 The remainder of this article is organized as follows. Section~\ref{sec:Preliminaries} presents  the preliminaries which include notations, assumptions, and definitions of weak and discrete solutions used throughout the analysis. Main results of this article are also stated in this section.  Section~\ref{sec:Wellposedness_convergence} discusses the well--posedness of our problem through convergence analysis and the improved stability estimates of the weak solution. Section~\ref{sec:R_h} highlights the Ritz projection operator and derives its best approximation  property under a set of hypotheses, which play a crucial role in the subsequent semidiscrete error analysis. The well--posedness and the stability of the semidiscrete and fully discrete schemes are established in Section~\ref{sec:SFDF}.  Section~\ref{sec:SDEA} (resp. Section~\ref{sec:FDEA}) is devoted to the semidiscrete (resp. fully discrete) error analysis, where  optimal a priori error estimates are established.  The hypotheses imposed in this article are verified for each FE schemes in Section~\ref{sec:LOFE}. Section~\ref{sec:numerical_experiments} demonstrates the numerical experiments that validate the theoretical estimates  in this article.

\section{Preliminaries} \label{sec:Preliminaries}
This section  collates the preliminary setting employed in the further analysis. Section~\ref{subsec:gen_notations} presents the general notations. Section~\ref{subsec:assump_g} states the assumptions on the Lipschitz continuous  nonlinearity. Section~\ref{subsec:DON} defines   operators and norms, properties of various transfer operators, and hypotheses on bilinear forms.  
The weak and discrete (semi and fully discrete) solutions of~\eqref{eqn:Lmodel} are defined in Section~\ref{subsec:WDsol} and the compatibility conditions are presented in Section~\ref{subsec:CC}. The well--posedness, regularity results, the best approximation property of $R_h,$ and the error estimates for both semi and fully discrete solutions are stated in Section~\ref{subsec:MainTheorem}.
\subsection{General notations} \label{subsec:gen_notations}
 In the sequel, $|\Omega|$ denotes the Lebesgue measure of  a domain $\Omega.$ The standard inner product in $L^2(\Omega)$ is denoted by $(\bullet,\bullet).$ 

\emph{Function spaces and norms.} For $\mathit{k} \in \mathbb{N}$ and $1 \le \mathit{m} \le \infty$, define the Sobolev space 
\begin{align*}
    W^{\mathit{k},\mathit{m}}(\Omega) := \left\{u \in L^{\mathit{m}}(\Omega): \partial^\alpha u \in L^\mathit{m}(\Omega) \text{ for all multi--index } |\alpha| \le \mathit{k} \right\},
\end{align*}
endowed with the norm 
\begin{align}
\label{eqn:sobolev_norm}
\| u \|_{\mathit{k,m}} :=
\left\{
\begin{array}{ll}
\displaystyle
\left(
\sum_{|\alpha|\leq \mathit{k}}
\int_{\Omega} |\partial^\alpha u|^\mathit{m} \,\mathrm{d}x
\right)^{1/\mathit{m}}
& \text{if } 1\leq \mathit{m}<\infty, \\[1.2em]
\displaystyle
\max_{\substack{|\alpha|\leq \mathit{k}}}
\operatorname*{ess\,sup}_{\substack{\Omega}}
|\partial^\alpha u|
& \text{if } \mathit{m}=\infty.
\end{array}
\right.
\end{align}
The Hilbert space $W^{\mathit{k},2}(\Omega)$ is denoted by $H^{\mathit{k}}(\Omega).$ The class of all smooth functions on $\Omega$ is denoted by $\mathcal{C}^\infty(\Omega)$ and those having a compact support by $\mathcal{C}_0^\infty(\Omega).$
The Sobolev space $W^{\mathit{k},\mathit{m}}_0(\Omega)$ is understood as the closure of $C^{\infty}_0(\Omega)$ under the norm~\eqref{eqn:sobolev_norm}. 
For any real $s=k+t$ with $k \in \mathbb{N}\cup \{0\}$ and $0<t<1,$ the $2$D Sobolev--Slobodeckij seminorm of $u \in H^s(\Omega)$ reads 
\begin{align*}
    |u|_{H^s(\Omega)}:=\Bigg(\sum_{|\beta|=k}\int_\Omega\int_\Omega \frac{|\partial^\beta u(x)-\partial^\beta u(y)|^2}{|x-y|^{2+2t}}\mathrm{~d}x\mathrm{d}y\Bigg)^{1/2},
\end{align*}
and the norm of $u \in H^s(\Omega)$ is defined by $\|u\|_{H^s(\Omega)}:=(\|u\|_{H^k(\Omega)}^2+|u|_{H^s(\Omega)}^2)^{1/2}.$

Suppose $Y$ is a Banach space with the norm $\|\bullet\|_Y,$ then the Bochner space $L^p(0,T;Y)$ consists of all strongly measurable functions $f:[0,T]\to Y$ endowed with the norm
\begin{align*}
\|f\|_{L^p(0,T;Y)}:=
\left\{
\begin{array}{ll}
\displaystyle
\left(\int_0^T \|f(t,\bullet)\|_Y^p\,\mathrm{d}t\right)^{1/p}
& \mbox{if } 1\leq p<\infty,\\[1.2em]
\displaystyle
\operatorname*{ess\,sup}_{\substack{0\leq t\leq T}}
\|f(t,\bullet)\|_Y
& \mbox{if } p=\infty.
\end{array}
\right.
\end{align*}
Define $H^1(0,T;Y):=\{f:(0,T)\to Y: f \in L^2(0,T;Y),\; \partial_tf \in L^2(0,T;Y)\}.$

In the sequel, the space $V=:H^1_0(\Omega)$ is endowed with the norm $\|u\|_V=\big(\int_\Omega |\nabla u|^2 ~\mathrm{d}\boldsymbol{x}\big)^{1/2}.$ The dual space of $V$ is $H^{-1}(\Omega):=V^*.$ The duality pairing between $V^*$ (resp. $H^{-s}(\Omega)$) and $V$ (resp. $H_0^s(\Omega)$) is denoted by $\langle\bullet,\bullet\rangle$. 

\emph{Nonlinearity.} The Carath\'{e}odory function $\mathfrak{g}:(0,T)\times \Omega \times \mathbb{R}\to \mathbb{R}$ satisfies (i) $(t,x)\to \mathfrak{g}(t,x,u)$ is measurable for each $u,$ and (ii) $u \to \mathfrak{g}(t,x,u)$ is continuous for almost every $(t,x).$ The associated Nemytskii map is defined by $\mathscr{G}_u(t,x):=\mathfrak{g}(t,x,u(t,x)).$

\emph{Domain discretisation.} Suppose that $\mathcal{T}$ is a shape--regular triangulation of $\Omega.$ The Lebesgue measure of a cell $K \in \mathcal{T}$ is denoted by $|K|$ and the boundary (resp. diameter) of $K$ is denoted by $\partial K$ (resp. $\mathrm{diam}(K)$). The piecewise constant mesh--size $h_{\mathcal{T}} \in P_0(\mathcal{T})$ of $\mathcal{T}$ is defined by 
\begin{align*}
    h_{\mathcal{T} \vert K} := h_K = \mbox{diam} (K)\approx |K|^\frac{1}{2}\le \mathrm{C}_{\Omega} 
\end{align*}
in any triangle $K \in \mathcal{T}$ and the maximal mesh size by $h:= \max h_{\mathcal{T}}$, where the bounding constant $C_{\Omega} > 0$ is independent of the triangulation. The set of all (resp. interior or boundary) vertices in $\mathcal{T}$ are denoted by $\mathcal{N}$ (resp. $\mathcal{N}(\Omega)$ or $\mathcal{N}(\partial\Omega)$) and the set of all (resp. interior or boundary) edges by $\mathcal{E}$ (resp. $\mathcal{E}(\Omega)$ or $\mathcal{E}(\partial\Omega)$). Let $h_E$ denotes the length of an edge $E.$ The shape--regularity of $\mathcal{T}$ guarantees a constant $\mathrm{C_s} > 0$ independent of $\mathcal{T}$, $E$, and $K$ with 
\begin{align} \label{eqn:shape_reg}
    \mathrm{C_s}^{-1}h_{E} \le h_K \le \mathrm{C_s} h_{E}.
\end{align}
 The unit outward normal vector of $K\in\mathcal{T}$ along $\partial K$ is $\mathbf{\nu}_{K}.$ A given edge $E\in \mathcal{E}(\Omega)$ is shared between two triangles $K_+$ and $K_-$ so that $\nu_{K_+\vert E}=\nu_E=-\nu_{K_-\vert E}$ along the edge $E$ having a fixed orientation from $K_+$ to $K_-.$ For a given $\varphi\in L^2(\mathcal{T})\equiv\Pi_{K\in \mathcal{T}}L^2(K),$ the jump (resp. average) across the interior edge $E=\partial K_+\cap \partial K_-\in \mathcal{E}(\Omega)$ is defined as  $[\varphi]_E:=\varphi_{\vert K_+}-\varphi_{\vert K_-}$ (resp.  $\langle \varphi\rangle_E:=\frac{1}{2}(\varphi_{\vert K_+}+\varphi_{\vert K_-})$). For a boundary edge $E \in \mathcal{E}(\partial\Omega),$ define $[\varphi]_E:=\varphi_{\vert E}$ and $\langle \varphi\rangle_E:=\varphi_{\vert E}.$ The jump and average are understood componentwise for vector valued functions.
 
  The broken Sobolev space $H^1(\mathcal{T})$ is defined by $$H^1(\mathcal{T}):=\{v \in L^2(\Omega): v_{\vert K} \in H^1(K)\; \forall K \in \mathcal{T}\},$$ and is endowed with the seminorm  $|\bullet |_{H^1(\mathcal{T})}$ (resp. norm $\|\bullet \|_{H^1(\mathcal{T})}$) defined by $|\bullet|_{H^1(\mathcal{T})}=(\sum_{K\in \mathcal{T}}\|\nabla \bullet\|^2_{L^2(K)})^{1/2}$)  (resp. $\|\bullet\|_{H^1(\mathcal{T})}=(\sum_{K\in \mathcal{T}}\| \bullet\|^2_{H^1(K)})^{1/2}$).  The polynomial space $P_k(K)$ is defined as the collection of all  polynomials of degree at most $k$ over $K\in \mathcal{T}.$   The piecewise polynomial space $P_k(\mathcal{T})$ is  defined by $P_k(\mathcal{T})=\{v \in L^2(\Omega): v_{\vert K} \in P_k(K)\}.$

\emph{Temporal discretisation.} Let $0=t_{0}<t_{1}<\cdots< t_{N}=T$ be the uniform temporal discretisation with the discretisation factor $\tau=t_{n+1}-t_{n}$ and the time levels $t_n=n\tau,$ where $n \in \mathbb{N}\cup \{0\}$.

The notation $A \lesssim B$ abbreviates $A \leq CB$ for some positive generic constant $C,$ which depends only on $\Omega$ and the shape--regularity of $\mathcal{T}.$  Right hand side (resp. left hand side) is abbreviated as RHS (resp. LHS). This article employs the Young's inequality 
\begin{align} \label{ineq:Youngsineq}
ab\leq \frac{a^2}{2\epsilon}+\frac{\epsilon b^2}{2}\;\;\text{ for all}\; a,b,\epsilon > 0 .
\end{align}
\subsection{Assumptions on the nonlinearity } \label{subsec:assump_g}
The hypotheses~\ref{hyp:A1}--\ref{hyp:A3} are assumed on the nonlinear Lipschitz continuous function $\mathfrak{g}:(0,T)\times \Omega \times\mathbb{R} \to \mathbb{R}$ 
to facilitate the further analysis in this article. 
\begin{enumerate}[label= (A.\arabic*), ref= (A.\arabic*), left=1em]
    \item \label{hyp:A1} \textcolor{blue}{(Lipschitz continuity of $\mathfrak{g}$).} There exists a constant $L_\mathfrak{g}>0$ independent of $t$ and $x$ such that $|\mathfrak{g}(t,x,c_1)-\mathfrak{g}(t,x,c_2)|\leq L_\mathfrak{g}|c_1-c_2|$ for almost every $(t,x)\in (0,T)\times \Omega$ and for all $c_1,c_2\in \mathbb{R}.$  Moreover, the almost everywhere weak derivative satisfies $|\partial_c\mathfrak{g}(t,x,c)|\leq L_\mathfrak{g}.$ 
    \item \label{hyp:A2} \textcolor{blue}{(Homogeneity).} It holds $\mathfrak{g}(t,x,0)=0.$
    \item \label{hyp:A3} \textcolor{blue}{(Temporal variation).} For every $r,\; t\to \mathfrak{g}(t,x,r)$ is absolutely continuous for almost every $x$ with $|\partial_t\mathfrak{g}(t,x,r)|\leq \mathcal{K}(t,x)$ for some $\mathcal{K}\in L^2(0,T;L^2(\Omega)),$ uniformly in $r.$
\end{enumerate}
\begin{remark}[Lipschitz continuity of $\mathscr{G}_c(t,\bullet)$ in $L^2(\Omega)$] \label{rem:Lip}
    The Carath\'{e}odory conditions and the Nemytskii map induced by $\mathfrak{g}$ with~\textnormal{\ref{hyp:A1}} imply that $\|\mathscr{G}_{c_1}(t,\bullet)-\mathscr{G}_{c_2}(t,\bullet)\|\leq L_\mathfrak{g}\|c_1-c_2\|$ for all $c_1,c_2\in L^2(\Omega)$ and almost every $t \in(0,T).$
\end{remark}
\begin{remark}[Growth condition] \label{rem:GC}
    Observe that Cauchy inequality,~\textnormal{\ref{hyp:A2}}, and Remark~\textnormal{\ref{rem:Lip}} lead to the growth condition $|\big(\mathscr{G}_c(t,\bullet),c\big)|\leq L_\mathfrak{g}\|c\|^2.$
\end{remark}
\begin{remark}[Chain rule for $\partial_t\mathscr{G}_c(t,\bullet)$]\label{rem:chainrule}
    The time--dependent chain rule gives $\partial_t\mathscr{G}_c(t,x)=\partial_t\mathfrak{g}(t,x,c)+\partial_c\mathfrak{g}(t,x,c)\partial_tc.$ Triangle inequality,~\textnormal{\ref{hyp:A3}}, and~\textnormal{\ref{hyp:A1}} imply $\|\partial_t\mathscr{G}_c(t,\bullet)\|\leq \|\mathcal{K}(t,\bullet)\|+L_\mathfrak{g}\|\partial_tc\|.$
\end{remark}
\subsection{Operators and norms} \label{subsec:DON}
Define the bilinear form $a:V\times V\to \mathbb{R}$ by $a(v,w):=\eta(\nabla v,\nabla w)$ for all $v,w \in V.$ Note that $a(\bullet,\bullet)$ is continuous and coercive on $V$ with $a(v,w)\leq \eta \|v\|_V\|w\|_V$ and $a(v,v)\geq \eta\|v\|^2_V,$ respectively.

  Define the nonconforming Crouziex--Raviart (CR) finite element space over $\mathcal{T}$ by 
\[
S:=\left\{
\begin{aligned}
    v_\mathrm{CR} \in L^2(\Omega): {v_\mathrm{CR}}_{\vert K}\in P_1(K) \ \forall K\in\mathcal{T},  v_\mathrm{CR} \  \text{is continuous at interior}\\ \text{edge midpoints,} \;\; \text{and} \ v_\mathrm{CR}=0 \ \text{at the midpoints of the boundary edges}
\end{aligned}
\right\}.
\]
Let $V_h \subset H^1(\mathcal{T})$ be an abstract discrete space. In the sequel, we set $\widehat{V} : = V + V_h + S$. Suppose that $a_h:\widehat{V} \times \widehat{V}\to \mathbb{R}$ is a symmetric bilinear form which allows for the split
\begin{align} \label{eqn:a_h}
a_h(\widehat{v},\widehat{w}) = \eta a_{\rm pw}(\widehat{v},\widehat{w}) + \eta b_h(\widehat{v},\widehat{w})+\eta p_h(\widehat{v},\widehat{w}) \;\;\text{for all}\;\; \widehat{v}, \widehat{w} \in \widehat{V}.
\end{align}
Here, the bilinear form $a_{\rm pw}(\bullet,\bullet)$ is defined by 
\begin{align} \label{eqn:a_pw}
a_{\rm pw}(\widehat{v},\widehat{w}):=\sum_{K\in \mathcal{T}}\int_K\nabla \widehat{v} \cdot \nabla \widehat{w}\mathrm{~d}\boldsymbol{x}. 
\end{align}
The term $b_h(\bullet, \bullet)$ (resp. $p_h(\bullet, \bullet)$) represents the edge based jump--average contribution (resp. penalty contribution) from methods such as dGFEM. In the remainder of this article, we assume that 
 \begin{align*} 
 \hypertarget{HA}{\textbf{(H.A)}} \hspace{0.25cm} b_h(\bullet,\bullet)=0=p_h(\bullet,\bullet) \quad \text{ on } \quad V \times V,  
\end{align*}
which leads to
\begin{align} \label{eqn:a=a_pw}
    a(\bullet, \bullet)=\eta a_\mathrm{pw}(\bullet , \bullet) \quad \text{ on } \quad V \times V. 
\end{align}

\emph{Discrete norms.} Define the  seminorm on $H^1(\mathcal{T})$ induced by the bilinear form $a_{\rm pw}(\bullet, \bullet)$ by $\|\!\bullet\!\|_{\rm pw} := a_{\rm pw}(\bullet, \bullet)^{1/2}.$ The broken Sobolev space $H^1(\mathcal{T})$ is endowed with the abstract discrete norm $\|\!\bullet\!\|_h$
that satisfies
\begin{align*}   
    \hypertarget{HBa}{\textbf{(H.B)(a)}} \hspace{0.25cm} \|\!\bullet\!\|_{\rm pw} = \|\!\bullet\!\|_h \;\; \text{in}\;\;  V+S \;\;\;\;\;\;\;\;\; \hypertarget{Hbb}{\textbf{(H.B)(b)}} \hspace{0.25cm}\|\!\bullet\!\|_{\rm pw}\leq||\bullet\|_h \;\; \text{in}\;\;H^1(\mathcal{T}).
\end{align*}
Assume that $a_h(\bullet,\bullet)$ is continuous and coercive on $V_h,$ i.e., there exist $M>0$ and $\beta>0$  such that for all $v_h, w_h \in V_h,$
\begin{align}  
    \hypertarget{HCa}{\textbf{(H.C)(a)}} \hspace{0.25cm}a_h(v_h,w_h)\leq M\|v_h\|_h \|w_h\|_h \;\;\;\;\; \hypertarget{HCb}{\textbf{(H.C)(b)}} \hspace{0.25cm}  \beta\eta \|v_h\|_h^2\leq a_h(v_h,v_h).\nonumber
\end{align}
\emph{Discrete operators.} Analysis in the sequel relies on three crucial operators; interpolation operator, $I_\mathrm{CR};$ transfer operator, $I_h;$ and companion operator, $J.$ The existence results, properties, and assumptions on these operators are detailed below. 

 The \emph{interpolation operator} $I_{\rm CR} : V + V_h  \rightarrow S$ satisfies the properties in Table~\ref{tab:HypothesesI} for all $v \in V,v_\mathrm{pw}\in H^1(\mathcal{T}),$ and $v_h \in V_h.$ 

\begin{table}[h!]
\centering
\small
\caption{\textbf{Properties of the interpolation operator}}
\vspace{-4pt}
\label{tab:HypothesesI}
\renewcommand{\arraystretch}{1.3}
\resizebox{\textwidth}{!}{
\begin{tabular}{|c|c|c|c|}
\hline
 & \textbf{Property} & \textbf{Interpretation} & \textbf{Reference} \\ \hline
\hypertarget{eqn:ICR_a1}{(I.1)}  & $\mathrm{ D}_{\mathrm{ pw}} I_{\mathrm{ CR}}=\Pi_0 \mathrm{D}$ & Projection & Eqn (3.1)~\cite{Guaranteedlowerbd} \\ \hline
\hypertarget{eqn:ICR_b}{(I.2)}          & $\|h_\mathcal{T}^{-1}(1-I_\mathrm{CR})v\|\leq  \mathrm{C_{CR}}\|(1-I_\mathrm{CR})v\|_{\mathrm{pw}}$ & Approximation of smooth functions in $\|\!\bullet\!\|$ & Eqn (2.4)~\cite{Ell_reg}\\ \hline
\hypertarget{eqn:ICR_c}{(I.3)}          & \parbox{8cm}{\[\begin{aligned}\|(1-I_{\rm CR})v\|_{\rm pw} &\leq \mathrm{C}_{\mathrm{int}}(s)h^{1-s}\|v\|_{H^{2-s}(\Omega)} \\
\text{for} \ 1-\sigma\leq & \  s\leq 1 \ \text{with} \ \sigma\in (0,1] \end{aligned}\]} & Approximation of smooth functions in $\|\bullet\|_\mathrm{pw}$ & Eqn (4.2)~\cite{Ell_reg}\\ \hline
\end{tabular}%
}
\end{table}

In Table~\ref{tab:HypothesesI}, $\mathrm{C_{CR}}$ is a positive constant, $ \sigma$ is the index of elliptic regularity, and $0<\mathrm{C}_{\mathrm{int}}(s)<\infty$ exclusively depends on the shape regularity of $\mathcal{T}$ and $s.$ The proof of existence of an interpolation operator that satisfies the properties  in Table~\ref{tab:HypothesesI} is presented in~\cite{Guaranteedlowerbd} and~\cite{Ell_reg}. For the same interpolation operator, we assume the following property for a positive constant $\Lambda_{\mathrm{CR}}$, which will be verified in Section~\ref{sec:LOFE}.
\begin{align}
    \hypertarget{HD}{\textbf{(H.D)}} \hspace{0.25cm}\|(1-I_{\mathrm{CR}})v_h\|_h \leq \Lambda_{\mathrm{CR}}\|v-v_h\|_h.
\end{align}
The \emph{companion  operator} $J: S\to V$~\cite{Ell_reg}, which acts as a right--inverse of $I_\mathrm{CR},$  is a linear operator that satisfies the conditions in Table~\ref{tab:HypothesesJ} for all $v \in V,v_h \in V_h,v_{\rm CR}\in S,$ and $v_1 \in P_1(\mathcal{T}).$ In Table~\ref{tab:HypothesesJ}, $\Lambda_J$ is a  positive constant and $ 0<\mathrm{C}_c(r)<\infty$ depends on the shape regularity of $\mathcal{T}$ and $r.$ The proof of existence of a companion operator that satisfies the properties in Table~\ref{tab:HypothesesJ} is presented in~\cite{Ell_reg}.

\begin{table}[h!]
\centering
\small
\caption{\textbf{Properties of the companion operator}}
\vspace{-4pt}
\label{tab:HypothesesJ}
\renewcommand{\arraystretch}{1.3}
\resizebox{\textwidth}{!}{
\begin{tabular}{|c|c|c|c|}
\hline
 & \textbf{Property} & \textbf{Interpretation} & \textbf{Reference} \\ \hline
\hypertarget{eqn:J_a}{(J.1)}  & $I_\mathrm{CR} J=\mathrm{id} \; \text{in} \;  S, \;\; \text{i.e.,} \; I_\mathrm{CR}Jv_\mathrm{CR}=v_\mathrm{CR}\label{eqn:J_a}$ & Right--inverse of $I_\mathrm{CR}$& Eqn (2.7)~\cite{Ell_reg} \\ \hline
\hypertarget{eqn:J_b}{(J.2)}          & $(1-J)v_\mathrm{CR}\perp P_1(\mathcal{T}) \; \text{in }\; L^2(\Omega)$ & Orthogonality& Eqn (2.9)~\cite{Ell_reg} \\ \hline
\hypertarget{eqn:J_c}{(J.3)}         & $\|(1-J)v_\mathrm{CR}\|_{\mathrm{pw}} \leq \Lambda_J \|v-v_\mathrm{CR}\|_{\mathrm{pw}}$ & Approximation of rough functions &Eqn (2.8)~\cite{Ell_reg} \\ \hline
\hypertarget{eqn:J_d}{(J.4)}          & \parbox{8cm}{\[\begin{aligned}\|(1-JI_{\mathrm{CR}})v_1\|_{H^r(\mathcal{T})} &\leq  \mathrm{C}_c(r)h^{1-r}\|v-v_1\|_{\mathrm{pw}} \\
\text{for} \ 1-\sigma\leq r\leq 1& \ \text{with} \ \sigma\in (0,1]\end{aligned}\]} & Approximation of $P_1(\mathcal{T})$ polynomials& Theorem (4.1)(b)~\cite{Ell_reg}\\ \hline
\end{tabular}%
}
\end{table}

The \emph{transfer operator} $I_h:S\to V_h$ is assumed to satisfy the boundedness property: there exists a constant $\Lambda_h>0$ such that for all $v \in V$ and  $v_{\rm CR}\in S,$     \begin{align}   
   \hypertarget{HE}{\textbf{(H.E)}} \hspace{0.25cm}\|(1-I_h)v_{\rm CR} \|_h \leq \Lambda_h \|v-v_{\rm CR}\|_{\rm pw}.\nonumber
\end{align}
The  verification of \hyperlink{HE}{\textbf{(H.E)}} is performed in Section~\ref{sec:LOFE}.

A \emph{smoother operator} denoted by $Q$ is the map $Q:=JI_{\mathrm{CR}}:V_h \to V.$  The \emph{Ritz projection operator}  $R_h:V \to V_h$ maps  $v \in V$ to $R_hv \in V_h$ such that $R_hv$ satisfies
\begin{align} \label{eqn:Q_h}
       a_h(R_hv,v_h)=a(v,Qv_h)\;\; \text{for all } \;\; v_h \in V_h.
\end{align}
The operator of the form~\eqref{eqn:Q_h} that employs the smoother operator $Q$ is first introduced and analysed in~\cite{SemiFullyDisAn} to the best of our knowledge.

The hypotheses on the operators $a_\mathrm{pw}(\bullet,\bullet),b_h(\bullet,\bullet),$ and $c_h(\bullet,\bullet)$ to arrive at  the approximation properties of the Ritz projection are tabulated in Table~\ref{tab:Hypotheses}. In particular, it is assumed that~\hyperlink{hyp:H_1}{(H.1)}--\hyperlink{hyp:H_5}{(H.5)} in Table~\ref{tab:Hypotheses} holds for all $v,w\in V,v_h,w_h \in V_h,$ and $v_\mathrm{CR},w_\mathrm{CR}\in S.$ 
\begin{table}[h!]
\centering
\small
\caption{\textbf{Hypotheses for approximation properties of the Ritz projection operator}}
\vspace{-4pt}
\label{tab:Hypotheses}
\renewcommand{\arraystretch}{1.3}
\resizebox{\textwidth}{!}{
\begin{tabular}{|c|c|c|}
\hline
 & \textbf{Hypothesis} & \textbf{Interpretation} \\ \hline
\hypertarget{hyp:H_1}{(H.1)}   & $a_\mathrm{pw}(v_h,w_h)\leq \mathrm{M}_a\|v_h\|_\mathrm{pw}\|w_h\|_\mathrm{pw}$ & Boundedness \\ \hline
\hypertarget{hyp:H_2}{(H.2)}          & $b_h(v_h+v_{\mathrm{CR}},w_h+w_{\mathrm{CR}})\leq \mathrm{M}_b\|v_h+v_{\mathrm{CR}}\|_h\|w_h+w_{\mathrm{CR}}\|_h$ & Boundedness of edge contributions \\ \hline
\hypertarget{hyp:H_3}{(H.3)}          & $b_h(v_\mathrm{CR},w_\mathrm{CR})=0$ & Kernel of edge contributions \\ \hline
\hypertarget{hyp:H_4}{(H.4)}          & $p_h(v_h,w_h)\leq \Lambda_c\|v-v_h\|_h\|w-w_h\|_h$ & Consistency of edge penalty terms \\ \hline
\hypertarget{hyp:H_5}{(H.5)}          & $(a_\mathrm{pw}+b_h)(v_\mathrm{CR},(1-I_\mathrm{CR})w_h)\leq \Lambda_{\mathrm{dc}}\|v-v_\mathrm{CR}\|_{\mathrm{pw}}\|w-w_h\|_h$ & Discrete consistency \\ \hline
\end{tabular}%
}
\end{table}

\subsection{Definitions of weak and discrete solutions} \label{subsec:WDsol}
\begin{definition}[weak solution] \label{def:Weaksol} Suppose that $c_\mathrm{ini}\in L^2(\Omega)$ and $f \in L^2(0,T;V^*).$ Then, a
 weak solution to~\eqref{eqn:Lmodel} is  a function $c:\Omega_T\to \mathbb{R}$ that satisfies 
\begin{align} \label{eqn:Weak_sol}
\langle\partial_tc,v\rangle+ \eta(\nabla c,\nabla v)+\big(\mathscr{G}_c(t,\bullet),v\big)=&\langle f ,v\rangle \;\;\; \text{for all}\;v\in V , \;\; \text{and}\\
c(0,\bullet)=&c_\mathrm{ini}(\bullet). \nonumber
\end{align}
\end{definition}
\begin{definition}[semidiscrete solution] \label{def:SDS}Suppose that $c_\mathrm{ini}\in V$ and $f \in L^2(0,T;V^*).$  A semidiscrete solution to~\eqref{eqn:Lmodel} is a function 
    $c_h(t,\bullet):(0,T]\to V_h$ such that 
\begin{align} \label{eqn:SDS}(\partial_tc_h,v_h) + a_h(c_h,v_h)+(\mathscr{G}_{c_h}(t,\bullet),v_h)=\langle f,Qv_h\rangle  \quad \text{for all } v_h \in V_h, 
\end{align}
and
$c_h(0,\bullet)=c_{0h}(\bullet)=R_h c_\mathrm{ini}(\bullet)$, where $R_h$ is the modified Ritz projection.
\end{definition}
\begin{definition}[fully discrete solution]\label{def:FDS}Suppose that $c_\mathrm{ini}\in V$ and $f \in L^2(0,T;V^*).$  A fully discrete solution to~\eqref{eqn:Lmodel} is a finite sequence of functions $(c_h^n)_{1\leq n \leq N} \subset V_h$ such that 
\begin{align} \label{eqn:FDS}
   (\delta_\tau c_h^n,v_h)+a_h(c_h^n,v_h)+(\mathscr{G}_{c_h^n}(t_n,\bullet),v_h)=\langle f^n,Qv_h\rangle \quad \text{for all } v_h \in V_h,
\end{align}
 wherein $f^n=\fint_{t_{n-1}}^{t_n}f(\tilde{t},\bullet)\mathrm{~d}\tilde{t}$ and $c_h^0=R_h c_\mathrm{ini}\in V_h$. Here, $\delta_\tau c_h^n=(c_h^n-c_h^{n-1})/{\tau}$ is the backward difference operator.
\end{definition}
\subsection{Compatibility conditions} \label{subsec:CC}
The bilinear form $a(\bullet,\bullet)$ is continuous and coercive on $V.$ By Riesz representation theorem, there exists a unique linear operator $\mathcal{A}_r:V \to V^*$ such that $a(v,w)=\langle \mathcal{A}_rv,w \rangle$ for all $v,w \in V.$ By Lax--Milgram theorem, $\mathcal{A}_r:V\to V^*$ is an isomorphism.  Let $U$ be the unbounded operator in $L^2(\Omega)$ defined by $Uc:=\mathcal{A}_rc=-\eta\Delta c$ for $c\in D(U)$ where $D(U):=\{v \in V: \mathcal{A}_r v \in L^2(\Omega)\}.$ The spectrum of $U$ consists of a discrete sequence of nondecreasing strictly positive eigenvalues $(\lambda_k)_{k= 1}^\infty,$ with $ \lambda_k \to \infty $ as $k \to \infty$ and corresponding eigenfunctions $(w_k)_{k=1}^\infty$ forming an orthonormal basis of $L^2(\Omega)$ satisfying $Uw_k=\lambda_kw_k,\; k \in \mathbb{N}.$ Then, the fractional domain space for $s\geq 0$ via the spectral decomposition for Dirichlet Laplacian is defined by $D(U^s):=\{v=\sum_{k=1}^\infty (v,w_k)w_k \in L^2(\Omega):\sum_{k=1}^\infty\lambda_k^{2s}|(v,w_k)|^2<\infty\}.$

The following compatibility conditions~\ref{hyp:C1}--\ref{hyp:C2} are required to establish the regularity results. 
\begin{enumerate}[label= (C.\arabic*), ref= (C.\arabic*), left=1em]
    \item \label{hyp:C1}  For $c_\mathrm{ini}\in D(U)$ and $f\in H^1(0,T;L^2(\Omega)),$ the term $h_0:=\eta\Delta c_\mathrm{ini}-\mathfrak{g}(t,\bullet,c_\mathrm{ini})+f(0,\bullet)\in L^2(\Omega).$ 
    \item \label{hyp:C2} For $c_\mathrm{ini}\in D(U^{3/2})$  (i.e., $\nabla(\Delta c_\mathrm{ini})\in \boldsymbol{L}^2(\Omega)$)  and $f\in H^1(0,T;H^1(\Omega)),$ the term $h_0\in H_0^1(\Omega)$ is required for  $h_1:=\nabla h_0=\nabla(\eta\Delta c_\mathrm{ini})-\nabla\mathfrak{g}(t,\bullet,c_\mathrm{ini})+\nabla f(0,\bullet)\in \boldsymbol{L}^2(\Omega)$ and the boundary trace, where $\boldsymbol{L}^2(\Omega)=L^2(\Omega)\times L^2(\Omega).$
\end{enumerate}
\subsection{Main theorems} \label{subsec:MainTheorem}
\begin{theorem} \label{thrm:c_bd}
    Suppose that $c_\mathrm{ini}\in L^2(\Omega),f \in L^2(0,T;V^*),$ and the hypotheses~\textnormal{\ref{hyp:A1}}--\textnormal{\ref{hyp:A2}} hold. Then, for any $T>0,$ there exists a unique weak solution $c$ in the sense of Definition~\ref{def:Weaksol} such that the following hold
    \begin{align*}
        c \in L^\infty(0,T;L^2(\Omega))\cap L^2(0,T;V),\;\; \text{and} \;\; \partial_t c\in L^2(0,T;V^{\ast}),
    \end{align*}
    with the bounds 
    \begin{align} \label{ineq:cbd_1}
    &\mathrm{(a)}\;\|c\|_{L^\infty(0,T;L^2(\Omega))}\lesssim \Big(\|f\|^2_{L^2(0,T;V^*)}+\|c_\mathrm{ini}\|^2\Big)^{1/2}\exp(2TL_\mathfrak{g})^{1/2}, \; and \nonumber\;\;\\
    &\mathrm{(b)}\;\|c\|_{L^2(0,T;V)}\lesssim \eta^{-1/2}   \Big(\|f\|^2_{L^2(0,T;V^*)}+\|c_\mathrm{ini}\|^2\Big)^{1/2}(L_\mathfrak{g}T\exp(2TL_\mathfrak{g})+1)^{1/2},
    \end{align}
    where $L_\mathfrak{g}>0$ is the Lipschitz constant. 
\end{theorem}
\begin{theorem}[Regularity] \label{thrm:imp_regul}
    Suppose that $c_{\mathrm{ini}}\in V,0\leq s \leq 1$, the hypotheses~\textnormal{\ref{hyp:A1}--\ref{hyp:A3}}, and the compatibility conditions~\textnormal{\ref{hyp:C1}}--\textnormal{\ref{hyp:C2}} hold.  Then, for any $T>0,$ there exists a unique weak solution $c$  in the sense of Definition~\ref{def:Weaksol} such that the following regularity results hold
    \begin{enumerate}
    \renewcommand{\labelenumi}{\rm{(\alph{enumi})}}
        \item If $f\in L^\infty (0,T;H^{-s}(\Omega))$ and $\partial_t f\in L^2(0,T;H^{-s}(\Omega)),$ then\; $\eta^{1/2}c \in L^\infty(0,T;V),\;\partial_tc \in L^2(0,T;L^2(\Omega)),$ and $\eta c\in L^2(0,T;H^{2-s}(\Omega)).$
        \item If $f\in H^1(0,T;L^2(\Omega)),$ then $t\|\partial_tc\|^2\lesssim 1.$
        \item If $f\in H^1(0,T;H^1(\Omega)),$ then $\partial_{tt}c\in L^2(0,T;L^2(\Omega)),\; ta(\partial_tc,\partial_tc)\lesssim 1,~$and $~\eta \partial_t c\in L^2(0,T;H^{2-s}(\Omega)),$
    \end{enumerate}
    where $1-\sigma\leq s \leq 1\;$ and  $\sigma \in(0,1]$ is the index of elliptic regularity that depends on the geometry of $\Omega.$ 
\end{theorem}
\begin{theorem} [Best approximation property of the Ritz projection operator]\label{thrm:R_h}
    Suppose the hypotheses~\hyperlink{hyp:H_1}{\rm{(H.1)}}--\hyperlink{hyp:H_5}{\rm{(H.5)}}  from Table~\ref{tab:Hypotheses} and~\hyperlink{HA}{\rm{\textbf{(H.A)}}}--\hyperlink{HE}{\rm{\textbf{(H.E)}}} hold. 
    \begin{enumerate}
    \renewcommand{\labelenumi}{\rm{(\alph{enumi})}}
        \item Then, there exists a constant $\mathrm{C_{q_0}}>0$ such that
    \begin{align*}
        \|(1-R_h)c\|_h \leq \mathrm{C_{qo}}\|(1-I_\mathrm{CR})c\|_\mathrm{pw}.
    \end{align*}
    \item Further, for $1-\sigma \leq r \leq 1$ with  $\sigma \in (0,1],$ there exists a constant $\mathrm{C_{\ell o}}(r)>0$ such that
    \begin{align*}
    \|(1-R_h)c\|_{H^r(\mathcal{T})} \leq \mathrm{C_{\ell o}}(r)h^{1-r}\|(1-R_h)c\|_h.
    \end{align*}
    \end{enumerate}
\end{theorem}
\begin{theorem}[Error estimates for the semidiscrete solution] \label{thrm:SDEA} Suppose  $c(t,\bullet)$ \textnormal{(}resp. $c_h(t,\bullet)$\textnormal{)} solves~\eqref{eqn:Weak_sol}  \textnormal{(}resp. \eqref{eqn:SDS}\textnormal{)}, $c_\mathrm{ini}\in V,\;f \in H^1(0,T;H^{-s}(\Omega)),$ and the assumptions of Theorem~\ref{thrm:R_h} hold. Then, for  $\sigma\in (0,1]$ and time instants $t\leq T,$ it holds
\begin{enumerate}
\renewcommand{\labelenumi}{\rm{(\alph{enumi})}}
    \item $\|c(t,\bullet)-c_h(t,\bullet)\|\lesssim\eta^{-2}h^{},$ \; and
    \item $\|c(t,\bullet)-c_h(t,\bullet)\|_h\lesssim\eta^{-5/2}h^{\sigma}.$
\end{enumerate}
 Further, if $f\in H^1(0,T;L^2(\Omega)),$  then $\|c(t,\bullet)-c_h(t,\bullet)\|\lesssim\eta^{-2}h^{1+\sigma},$ and $\|c(t,\bullet)-c_h(t,\bullet)\|_h\lesssim\eta^{-5/2}h^{\sigma}.$ 
\end{theorem}
\begin{theorem}[Error estimates for fully discrete solution] \label{thrm:FDEA} Suppose  $c(t_n,\bullet)$  \textnormal{(}resp. $c_h^n$ \textnormal{)} solves~\eqref{eqn:Weak_sol}  \textnormal{(}resp. \eqref{eqn:FDS}\textnormal{)} and $f \in H^1(0,T;H^{-s}(\Omega))$.  Then, for sufficiently small $\tau<1/(2L_\mathfrak{g}+1),\;\sigma\in (0,1],$ and $ t_n\leq T,$ it holds
\begin{enumerate}
\renewcommand{\labelenumi}{\rm{(\alph{enumi})}}
    \item $\|c(t_n,\bullet)-c_h^n\|\lesssim\eta^{-2}h^{}+\tau,$ \; and
    \item $\|c(t_n,\bullet)-c_h^n\|_h\lesssim\eta^{-5/2}h^\sigma+\eta^{-1/2}\tau.$
\end{enumerate}
 Further, if $f\in H^1(0,T;L^2(\Omega)),$  then $\|c(t_n,\bullet)-c_h^n\|\lesssim\eta^{-2}h^{1+\sigma}+\tau,$ and $\|c(t_n,\bullet)-c_h^n\|_h\lesssim\eta^{-5/2}h^\sigma+\eta^{-1/2}\tau.$
\end{theorem}

\section{Well--posedness using convergence analysis} \label{sec:Wellposedness_convergence}
This section presents the well--posedness of~\eqref{eqn:Lmodel} in the sense of Definition~\ref{def:Weaksol}.  Improved regularity of $c$ when $c_{\mathrm{ini}}\in V$ is also discussed. The analysis relies on the Lipschitz continuity of the nonlinearity $\mathfrak{g}(t,x,c).$ 

\medskip
The existence, uniqueness, and regularity of solutions when $c_\mathrm{ini}\in L^2(\Omega)$ are presented next. For brevity, the dependence of $t$ on the variables is suppressed in the sequel. For instance, $\|c_n(t,\bullet)\|$ is denoted by $\|c_n\|.$ For brevity, we employ the same index to denote the subsequences whenever ambiguity does not arise, i.e., $(c_{n_k})_{k\geq 1}$ is denoted by $(c_n)_{n\geq 1}$.

\emph{Proof of Theorem~\ref{thrm:c_bd}.} The proof follows from finite dimensional approximation and convergence in appropriate spaces. For clarity, the proof is divided into several steps.

    \emph{Step 1. \textnormal{(}unique existence of $c_n$\textnormal{)}}.   Theorem~\ref{SCR:IntroPDEGBFolland} guarantees an  orthonormal basis $(\phi_i)_{i= 1}^\infty$ of $L^2(\Omega),$ which is also an orthogonal basis of $H_0^1(\Omega).$ Let $V_n\subset V=H_0^1(\Omega)$ be a finite dimensional subspace defined by $V_n:=\mathrm{span}\{\phi_1,\ldots,\phi_n\}.$ We seek an approximate solution $c_n(t,\bullet)=\sum_{i=1}^na_i(t)\phi_i(\bullet)$ in $V_n$ such that  
    \begin{align} \label{eqn:Dis_apprx}
        (\partial_t c_n,\phi_i)+a( c_n, \phi_i)+(\mathscr{G}_{c_n}(t,\bullet),\phi_i)=\langle f, \phi_i\rangle \;\; \text{for all} \;\; 1\leq i \leq n.
    \end{align}
    Suppose that $\Pi_n: V\to V_n$ is the orthogonal projection  and define $c_n(0,\bullet):=\Pi_n c_{\mathrm{ini}}.$  This and~\eqref{eqn:Dis_apprx} lead to a system of nonlinear ordinary differential equations and note that the nonlinearity $\mathscr{G}$ in~\eqref{eqn:Dis_apprx} is Lipschitz continuous. Thus, by Picard--Lindel\"{o}f's Theorem, there exists a unique solution $c_n$ in $(0,t_n)$ for some $t_n>0.$ The global existence is ensured by the a priori bounds that follows. 

    \emph{Step 2. \textnormal{(}a priori estimates\textnormal{)}}. Observe that equation~\eqref{eqn:Dis_apprx} holds for all $\phi \in V_n$ by linearity in the second argument of the operators in~\eqref{eqn:Dis_apprx}.  
    This and $c_n \in V_n$ show 
    \begin{align*} 
       (\partial_t c_n,c_n)+a( c_n,  c_n)+(\mathscr{G}_{c_n}(t,\bullet),c_n)=\langle f, c_n\rangle  . 
    \end{align*}
    The bound $\langle f,c_n\rangle \leq \|f\|_{V^*}\|c_n\|_V,$ a Young's inequality with $\epsilon>0$, and $-(\mathscr{G}_{c_n}(t,\bullet),c_n)\leq L_\mathfrak{g}\|c_n\|^2$ from Remark~\ref{rem:GC} applied to the last displayed equation  reveal
    \begin{align*}
        \frac{1}{2}\frac{\mathrm{d}}{\mathrm{d}t}\|c_n\|^2+\eta\| c_n\|_V^2\leq L_\mathfrak{g}\|c_n\|^2+\frac{\epsilon}{2}\|c_n\|_V^2+\frac{1}{2\epsilon}\|f\|_{V^*}^2 .
    \end{align*}
     Integrate the preceding inequality over $t\in(0,T)$ to obtain
    \begin{align*} 
        \frac{1}{2}\|c_n\|^2+\eta\int_0^T\| c_n\|_V^2\mathrm{~d}t \leq \int_0^T\Big(L_\mathfrak{g}\|c_n\|^2+\frac{\epsilon}{2}\|c_n\|_V^2+\frac{1}{2\epsilon}\|f\|_{V^*}^2 \Big)\mathrm{~d}t+\frac{1}{2}\|\Pi_nc_{\mathrm{ini}}\|^2 .
     \end{align*} 
    Note that $\Pi_n$ is a bounded linear operator with $\|\Pi_nv_n\|\leq \|v_n\|$ for all $v_n \in V.$ This implies  $\|\Pi_nc_\mathrm{ini}\|\leq \|c_\mathrm{ini}\|. $ Therefore, the last displayed inequality leads to
     \begin{align} \label{ineq:A_GI}
         \frac{1}{2}\|c_n\|^2+\Big(\eta-\frac{\epsilon}{2}\Big)\int_0^T\| c_n\|_V^2\mathrm{~d}t\leq \int_0^TL_\mathfrak{g}\|c_n\|^2\mathrm{~d}t+ \frac{1}{2\epsilon} \int_0^T\|f\|_{V^*}^2\mathrm{~d}t+\frac{1}{2}\|c_\mathrm{ini}\|^2 .
    \end{align}
    Since $\int_0^T\| c_n\|_V^2\mathrm{~d}t\geq 0$ and setting $\epsilon=\eta,$ an application of Gronwall's inequality (see Theorem~\ref{ref:GI}) on~\eqref{ineq:A_GI} leads to
\begin{align} \label{ineq:GL}
    \|c_n\|^2\lesssim (\|f\|^2_{L^2(0,T;V^*)}+\|c_\mathrm{ini}\|^2)\exp(2TL_\mathfrak{g}).
\end{align}
  This leads to the bound in~\eqref{ineq:cbd_1}(a) and note that the RHS of~\eqref{ineq:cbd_1}(a) is independent of $n.$  Thus $(c_n)_{n\geq 1}$ is uniformly bounded in $ L^\infty(0,T;L^2(\Omega)).$ Also,~\eqref{ineq:A_GI} implies
  \begin{align*}
      \int_0^T\| c_n\|_V^2\mathrm{~d}t\lesssim\eta^{-1} (\|f\|^2_{L^2(0,T;V^*)}+\|c_\mathrm{ini}\|^2)(L_\mathfrak{g}T\exp(2TL_\mathfrak{g})+1).
  \end{align*}
 Thus, $(c_n)_{n\geq 1}$ is uniformly bounded in $L^2(0,T;V)$ as well.

    Fix $v\in V=H_0^1(\Omega)$ with $\|v\|_V\leq1.$ The direct sum $V=V_n \oplus V_n^{\perp}$ allows for the split $v=v_1+v_2,$ where $v_1\in V_n$ and $(v_2,\phi_i)=0$ for $1\leq i\leq n.$  Since $v_1\in V_n,$~\eqref{eqn:Dis_apprx} reveals
    \begin{align} \label{eqn:Ndis_2}
        (\partial_t c_n,v_1)+a( c_n,  v_1)+(\mathscr{G}_{c_n}(t,\bullet),v_1)=\langle f, v_1\rangle .
    \end{align}
    Since $\partial_t c_n(t,\bullet)=\sum_{i=1}^ka_i'(t)\phi_i(\bullet),$ it follows $(\partial_t c_n,v_2)=\sum_{i=1}^ka_i'(t)(\phi_i,v_2)=0.$ Therefore,
    \begin{align*}
        \langle \partial_tc_n,v\rangle=(\partial_tc_n,v)=(\partial_tc_n,v_1)+(\partial_tc_n,v_2)=(\partial_tc_n,v_1). 
    \end{align*}
    This and~\eqref{eqn:Ndis_2} lead to
    \begin{align} \label{eqn:du_p}
        \langle \partial_tc_n,v\rangle=\langle f,v_1\rangle -(\mathscr{G}_{c_n}(t,\bullet), v_1)-a( c_n,  v_1).
    \end{align}
      A supremum over $\|v\|\leq 1$ in~\eqref{eqn:du_p} plus the observations  $\|v_1\|_V\leq \|v\|_V\leq 1$ and $a( c_n,  v_1)\leq \eta \|c_n\|_V $ lead to
    \begin{align*}
        \|\partial_t c_n\|_{V^*} \lesssim \big(\|f\|_{V^*}+L_\mathfrak{g}\|c_n\|+\eta \|c_n\|_V\big),
    \end{align*}
with~\ref{hyp:A2} and Remark~\ref{rem:Lip} in the last step. Integrate the above displayed inequality over $t\in(0,T)$  to obtain
\begin{align*}
    \int_0^T\|\partial_t c_n\|^2_{V^*}\mathrm{~d}t \lesssim \int_0^T\big(\|f\|_{V^*}^2+L_\mathfrak{g}^2\|c_n\|^2+\eta^2 \|c_n\|^2_V\big)\mathrm{~d}t. 
\end{align*}
 This, $f \in L^2 (0,T;V^*),$ and the uniform bounds from~\eqref{ineq:cbd_1}  yield $$\int_0^T\|\partial_t c_n\|^2_{V^*}\mathrm{~d}t \leq C,$$ where $C$ is a positive constant that depends only $f,c_\mathrm{ini},L_\mathfrak{g},$ and $T$ . Thus, $(\partial_tc_n)_{n\geq 1}$ is uniformly bounded in $L^2(0,T;V^*).$ 

\emph{Step 3. \textnormal{(}compactness\textnormal{)}}. Banach--Alaoglu theorem (see Theorem~\ref{SCR:FASSPDE}), the uniform bounds from~\eqref{ineq:cbd_1},  and $(\partial_tc_n)_{n\geq 1} \subset L^2(0,T;V^*)$ establish a subsequence $(c_n)_{n\geq 1} \subset L^\infty(0,T;L^2(\Omega)) \cap L^2(0,T;V) $ and $(\partial_tc_n)_{n\geq 1} \subset L^2(0,T;V^*),$ and   $c \in   L^\infty(0,T;L^2(\Omega))\cap L^2(0,T;V)$ and $\partial_tc \in L^2(0,T;V^*)$ such that
\begin{align*}
    c_n\rightharpoonup c \ \text{weakly in} \ L^2(0,T;V),\;\;
        c_n\rightharpoonup c \ &\text{weakly* in} \  L^\infty(0,T;L^2(\Omega)),\;\text{and} \\\;\partial_tc_n\rightharpoonup \partial_tc \ \text{weakly in}& \ L^2(0,T;V^*).
\end{align*}
Since $(c_n)_{n\geq 1}$ is uniformly bounded in $L^2(0,T;V)$ and $(\partial_tc_n)_{n\geq 1}$is bounded in $L^2(0,T;V^*),$ it is relatively compact in $L^2(0,T;L^2(\Omega))$ by Aubin--Lions--Simon theorem (see Theorem~\ref{SCR:MathtoolInNS}) which leads to the strong convergence $c_n\to c $  in $L^2(0,T;L^2(\Omega)).$ 

\emph{Step 4. \textnormal{(}convergence and existence\textnormal{)}}. Fix an integer $N$ and let $\varphi \in \mathcal{C}^1([0,T];V)$ be of the form $\varphi(t)=\sum_{i=1}^N a_i(t)\phi_i$ where $(a_i)_{i=1}^N$  are given smooth functions. Choose $n\geq N,$ multiply~\eqref{eqn:Dis_apprx} by $a_i(t),$ sum over $i=1$ to $N$ and integrate with respect to $t$ to obtain 
\begin{align*}
    \int_0^T(\partial_tc_n,\varphi)\mathrm{~d}t +\int_0^Ta(c_n,\varphi)\mathrm{~d}t +\int_0^T(\mathscr{G}_{c_n}(t,\bullet),\varphi)\mathrm{~d}t=\int_0^T\langle f,\varphi\rangle \mathrm{~d}t .
\end{align*}
The weak convergences $c_n\rightharpoonup c \ \text{in} \  L^2(0,T;V)$ and  $\partial_t c_n\rightharpoonup \partial_t c $ in $L^2(0,T;V^*)$ show  $$\int_0^T(\partial_tc_n,\varphi)\mathrm{~d}t \to\int_0^T\langle\partial_tc,\varphi\rangle\mathrm{~d}t \;\;\; \text{and}\;\;\;\int_0^Ta(c_n, \varphi)\mathrm{~d}t \to \int_0^Ta(c, \varphi)\mathrm{~d}t. $$  The Lipschitz continuity of $\mathscr{G}_{c_n}(t,\bullet)$ shows that
\begin{align*}
   \int_0^T\|\mathscr{G}_{c_n}(t,\bullet)-\mathscr{G}_{c}(t,\bullet)\|^2\mathrm{~d}t\leq L_\mathfrak{g}^2\int_0^T \|c_n-c\|^2\mathrm{~d}t.
\end{align*}
 Since $c_n \to c$ strongly in $L^2(0,T;L^2(\Omega)),$ the last displayed inequality shows   $\mathscr{G}_{c_n}(t,\bullet)\to \mathscr{G}_{c}(t,\bullet)$ strongly  in $L^2(0,T;L^2(\Omega)),$ which further implies $\int_0^T(\mathscr{G}_{c_n}(t,\bullet),\varphi)\mathrm{~d}t \to \int_0^T(\mathscr{G}_{c}(t,\bullet),\varphi)\mathrm{~d}t.$ A combination of the aforementioned convergences lead to  
\begin{align} \label{eqn:Conv4}
    \int_0^T\langle\partial_t c, \varphi\rangle\mathrm{~d}t+\int_0^T a( c,  \varphi)\mathrm{~d}t+\int_0^T(\mathscr{G}_{c}(t,\bullet), \varphi)\mathrm{~d}t=\int_0^T\langle f,\varphi\rangle\mathrm{~d}t.
\end{align}
Since functions of the form  $\varphi(t,\bullet)=\sum_{i=1}^N a_i(t)\phi_i(\bullet)$ are dense in $L^2(0,T;V),$ the last displayed equation holds for any $\varphi\in L^2(0,T;V). $ In particular, it follows
\begin{align*}
    \langle\partial_tc,\varphi\rangle+a(c,\varphi)+(\mathscr{G}_{c}(t,\bullet),\varphi)=\langle f,\varphi\rangle,
\end{align*}
 for each $\varphi\in V$  and almost every $t \in(0,T).$ This concludes the proof of existence of a weak solution of~\eqref{eqn:Lmodel}.

\emph{Step 5. \textnormal{(}initial condition\textnormal{)}}. 
In what follows, we establish that $c(0,\bullet)=c_\mathrm{ini}.$ Choose $\varphi \in \mathcal{C}^\infty(0,T;V)$ with $\varphi(T, \bullet)=0.$ Since $c\in L^2(0,T;V)$ and $\partial_tc \in L^2(0,T; V^*),$ an application of Lions--Magenes theorem (see Theorem~\ref{SCR:TRou}) shows $c\in \mathcal{C}([0,T];L^2(\Omega)).$ Therefore, it follows that $c(0,\bullet) \in L^2(\Omega).$ This and an integration by parts applied  to the first term on the LHS of~\eqref{eqn:Conv4} lead to
\begin{align} \label{eqn:WFC1}
    -\int_0^T(c, \partial_t \varphi)\mathrm{~d}t+\int_0^T a( c, \varphi)\mathrm{~d}t+\int_0^T(\mathscr{G}_{c}(t,\bullet), \varphi)\mathrm{~d}t=\int_0^T\langle f, \varphi\rangle \mathrm{~d}t+(c(0,\bullet),\varphi(0,\bullet)).
\end{align}
  The weak formulation of~\eqref{eqn:Lmodel} in $V_n$ reads 
\begin{align} \label{eqn:WF}
    \int_0^T(\partial_t c_n, \varphi_n)\mathrm{~d}t+\int_0^T a( c_n,  \varphi_n)\mathrm{~d}t+\int_0^T(\mathscr{G}_{c_n}(t,\bullet), \varphi_n)\mathrm{~d}t=\int_0^T\langle f, \varphi_n\rangle \mathrm{~d}t,
\end{align}
with $\varphi_n(t,\bullet)=\Pi_n\varphi(t,\bullet)\in V_n.$ An application of integration by parts to the first term on the LHS of~\eqref{eqn:WF} lead to 
\begin{align*} 
    -\int_0^T(c_n, \partial_t \varphi_n)\mathrm{~d}t+\int_0^Ta( c_n, \varphi_n)\mathrm{~d}t+\int_0^T(\mathscr{G}_{c_n}(t,\bullet), \varphi_n)\mathrm{~d}t=\int_0^T\langle f, \varphi_n\rangle \mathrm{~d}t+(\Pi_nc_{\mathrm{ini}},\varphi_n(0,\bullet)).
\end{align*}
Then, passing to the limit arguments yield
\begin{align} \label{eqn:WFC2}
    -\int_0^T(c, \partial_t \varphi)\mathrm{~d}t+\int_0^Ta( c, \varphi)\mathrm{~d}t+\int_0^T(\mathscr{G}_{c}(t,\bullet), \varphi)\mathrm{~d}t=\int_0^T\langle f, \varphi\rangle \mathrm{~d}t+(c_{\mathrm{ini}},\varphi(0,\bullet)),
\end{align}
with $(\Pi_n c_\mathrm{ini},\varphi_n)\to (c_\mathrm{ini},\varphi)$ in the last step. Since $\varphi$ is arbitrary, combine~\eqref{eqn:WFC1} and~\eqref{eqn:WFC2} to arrive at $c(0,\bullet)=c_\mathrm{ini}.$

\emph{Step 6. \textnormal{(}uniqueness\textnormal{)}}. For the uniqueness, let $c_1$ and $c_2$ be two solutions of~\eqref{eqn:Dis_apprx}. Then, $z=c_1-c_2$ satisfies for all $\varphi\in L^2(0,T:V),$
\begin{align*}
    \int_0^T\langle\partial_t z, \varphi\rangle\mathrm{~d}t+\int_0^Ta( z,  \varphi)\mathrm{~d}t=\int_0^T(\mathscr{G}_{c_2}(t,\bullet)-\mathscr{G}_{c_1}(t,\bullet), \varphi)\mathrm{~d}t. 
\end{align*}
Set $\varphi=z$ to arrive at
\begin{align*}
    \frac{1}{2}\int_0^T\frac{\mathrm{d}}{\mathrm{d}t}\|z\|^2\mathrm{~d}t+\eta\int_0^T\| z\|_V^2\mathrm{~d}t=\int_0^T(\mathscr{G}_{c_2}(t,\bullet)-\mathscr{G}_{c_1}(t,\bullet), z)\mathrm{~d}t.
\end{align*}
A Cauchy inequality and the  Lipschitz continuity of $\mathscr{G}_{c}(t,\bullet)$ show $|(\mathscr{G}_{c_1}(t,\bullet)-\mathscr{G}_{c_2}(t,\bullet),c_1-c_2)|\leq L_\mathfrak{g}\|c_1-c_2\|^2.$ This leads to
\begin{align*}
    \frac{1}{2}\|z\|^2+\eta\int_0^T\|z\|_V^2\mathrm{~d}t\leq L_\mathfrak{g}\int_0^T \|z\|^2\mathrm{~d}t+\frac{1}{2}\|z(0,\bullet)\|^2.
\end{align*}
 Since $z(0,\bullet)=0,$  the preceding inequality implies $\|z\|^2\leq C\int_0^T \|z\|^2\mathrm{~d}t.$
The proof then follows from an application of the  Gronwall's  inequality (see Theorem~\ref{ref:GI}).

\medskip
\emph{Proof of Theorem~\ref{thrm:imp_regul}.} For clarity, the proof is divided into steps.

\emph{Step 1. \textnormal{(}uniform bound on  $a(c,c)$ and $\|\partial_tc\|_{L^2(0,T;L^2(\Omega))}$\textnormal{)}}.
     Define the Lyapunov energy functional $\mathcal{L}:V\to\mathbb{R}$ by
    \begin{align*} 
        \mathcal{L}(v):=\frac{1}{2}a(v,v)+(\mathscr{G}_v(t,\bullet),v)-\langle f,v\rangle .
    \end{align*}
In the last displayed equation, set $v=c_n\in V$ and differentiate with respect to $t$ to arrive at
\begin{align} \label{eqn:L1}
    \frac{\mathrm{d}}{\mathrm{d}t}\mathcal{L}(c_n)=a(c_n,\partial_tc_n)+(\mathscr{G}_{c_n}(t,\bullet),\partial_tc_n)+(\partial_t\mathscr{G}_{c_n}(t,\bullet),c_n)-\langle f,\partial_tc_n\rangle -\langle \partial_tf,c_n\rangle,
\end{align}
with the  symmetry of bilinear form $a(\bullet,\bullet)$ in the last step. Multiply~\eqref{eqn:Dis_apprx} by $a_i'(t)$ and sum  over $1\leq i\leq n$  to obtain
\begin{align} \label{eqn:L2}
\|\partial_tc_n\|^2+a(c_n,\partial_tc_n)+(\mathscr{G}_{c_n}(t,\bullet),\partial_tc_n)-\langle f,\partial_tc_n\rangle =0.
\end{align}
A combination of~\eqref{eqn:L1} and~\eqref{eqn:L2} leads to
\begin{align} \label{eqn:L3}
    \frac{\mathrm{d}}{\mathrm{d}t}\mathcal{L}(c_n)+\|\partial_tc_n\|^2-(\partial_t\mathscr{G}_{c_n}(t,\bullet),c_n)+\langle \partial_tf,c_n\rangle =0.
\end{align}
Integrate~\eqref{eqn:L3} over $(0,t)$ for $t \in (0,T)$ to obtain
\begin{multline*}
   \mathcal{L}(c_n)+\int_0^t \|\partial_tc_n\|^2\mathrm{~d}\widetilde{t}-(\mathscr{G}_{c_n}(t,\bullet),c_n)+\int_0^t\langle \partial_tf,c_n\rangle \mathrm{~d}\widetilde{t} =\\\mathcal{L}(\Pi_nc_\mathrm{ini})-(\mathscr{G}_{\Pi_nc_\mathrm{ini}}(t,\bullet),\Pi_nc_\mathrm{ini}) -\int_0^t(\mathscr{G}_{c_n}(t,\bullet)
   ,\partial_tc_n)\mathrm{~d}\widetilde{t}, 
\end{multline*}
with an integration by parts applied to the term $\displaystyle\int_0^t(\partial_t\mathscr{G}_{c_n}(t,\bullet),c_n)\mathrm{~d}\widetilde{t}.$  This leads to 
\begin{multline} \label{eqn:App_L}
    \frac{1}{2}a(c_n,c_n)+\int_0^t \|\partial_tc_n\|^2\mathrm{~d}\widetilde{t} =\frac{1}{2}a(\Pi_nc_\mathrm{ini},\Pi_nc_\mathrm{ini})\\+\langle f,c_n-\Pi_nc_\mathrm{ini}\rangle  -\int_0^t(\mathscr{G}_{c_n}(t,\bullet)
   ,\partial_tc_n)\mathrm{~d}\widetilde{t}-\int_0^t\langle \partial_tf,c_n\rangle \mathrm{~d}\widetilde{t},
\end{multline}
with the definition of $\mathcal{L}(\bullet).$ Observe that $a(\Pi_nc_\mathrm{ini},\Pi_nc_\mathrm{ini})=\|\Pi_nc_\mathrm{ini}\|^2_V\leq \|c_\mathrm{ini}\|^2_V$ from the boundedness of $\Pi_n.$ The upper bounds of the terms in the RHS of~\eqref{eqn:App_L} are presented in Table~\ref{tab:Imp_Regu}. 
 
 \begin{table}[h!]
\centering
\small
\caption{\textbf{Upper bounds for terms in RHS of~\eqref{eqn:App_L}}}
\vspace{-4pt}
\label{tab:Imp_Regu}
\renewcommand{\arraystretch}{1.3}
\resizebox{\textwidth}{!}{
\begin{tabular}{|c|c|c|c|}
\hline
 & \textbf{Term} & \textbf{Upper bound} & \textbf{Reason} \\ \hline

1. &
$\langle f,c_n-\Pi_nc_\mathrm{ini}\rangle$ &
$\displaystyle\frac{1}{2\epsilon}\|f\|^2_{H^{-s}(\Omega)}+\frac{\epsilon}{2}\|c_n\|_V^2+\frac{\epsilon}{2}\|c_\mathrm{ini}\|_V^2$ &
\begin{tabular}[c]{@{}c@{}}
$\langle \bullet,\bullet\rangle \leq \|\bullet\|_{H^{-s}(\Omega)}\|\bullet\|_{H_0^s(\Omega)}$, Young's \\inequality with $\epsilon>0$, triangle inequality,\\  $\|\bullet\|_{H^s_0(\Omega)} \leq \|\bullet\|_V,$
 $\|\Pi_nc_\mathrm{ini}\|_V\leq \|c_\mathrm{ini}\|_V$
\end{tabular}
\\ \hline

2. &
$\displaystyle-\int_0^t(\mathscr{G}_{c_n}(t,\bullet),\partial_tc_n)\mathrm{~d}\widetilde{t}$ &
$\displaystyle\frac{1}{2\epsilon}\int_0^t\|c_n\|_V^2\mathrm{~d}\widetilde{t}
+\frac{\epsilon L_\mathfrak{g}^2}{2}\int_0^t\|\partial_tc_n\|^2\mathrm{~d}\widetilde{t}$ &
\begin{tabular}[c]{@{}c@{}}
Cauchy inequality, \ref{hyp:A2}, Remark~\ref{rem:Lip},\\ Young's inequality
with $\epsilon>0,$ \\$\|\bullet\|\lesssim \|\bullet\|_V$
\end{tabular}
\\ \hline

3. &
$-\displaystyle\int_0^t\langle \partial_tf,c_n\rangle \mathrm{~d}\widetilde{t}$ &
$\displaystyle\frac{1}{2}\int_0^t\|\partial_tf\|_{H^{-s}(\Omega)}^2\mathrm{~d}\widetilde{t}
+\frac{1}{2}\int_0^t\|c_n\|_V^2\mathrm{~d}\widetilde{t}$ &  \begin{tabular}[c]{@{}c@{}}
$|\langle \bullet,\bullet\rangle| \leq \|\bullet\|_{H^{-s}(\Omega)}\|\bullet\|_{H_0^s(\Omega)}$, AM--GM \\inequality, $\|\bullet\|_{H^{s}_0(\Omega)} \lesssim \|\bullet\|_V$ \end{tabular}\\ \hline

\end{tabular}
}
\end{table}
 
This  leads to
\begin{multline} \label{ineq:SS}
    \frac{1}{2}\Big(1-\frac{\epsilon}{\eta}\Big)a(c_n,c_n)+\Big(1-\frac{\epsilon L_\mathfrak{g}^2}{2}\Big)\int_0^t \|\partial_tc_n\|^2\mathrm{~d}\widetilde{t}\lesssim \frac{1}{2}(\epsilon+1)\|c_\mathrm{ini}\|_V^2+\displaystyle\frac{1}{2\epsilon}\|f\|^2_{H^{-s}(\Omega)}\\+\frac{1}{2}(\epsilon^{-1}+1)\int_0^t\|c_n\|_V^2\mathrm{~d}\widetilde{t}
+\displaystyle\frac{1}{2}\int_0^t\|\partial_tf\|_{H^{-s}(\Omega)}^2\mathrm{~d}\widetilde{t}
\lesssim 1,
\end{multline}
 with the definition $a(c_n,c_n)=\eta\|c_n\|^2_V,\; f \in L^\infty(0,T;H^{-s}(\Omega))$, $\|c_n\|_{L^2(0,T;V)}\lesssim 1$ from Theorem~\ref{thrm:c_bd}, and $\partial_tf \in L^2(0,T;H^{-s}(\Omega)).$  A sufficiently small choice of $\epsilon<\eta$ and passing to the limit arguments show
\begin{align} \label{ineq:part_tcbd}
    a(c,c)+\int_0^t \|\partial_tc\|^2\mathrm{~d}\widetilde{t}\lesssim 1.
\end{align}

\emph{Step 2. \textnormal{(}uniform bound on $\|\eta c\|_{L^2(0,T;H^{2-s}(\Omega))}$\textnormal{)}}. Set $F=f-\mathscr{G}_{c}(t,\bullet)-\partial_tc$ in Theorem~\ref{SCR:Ell_reg}. This leads to the  elliptic regularity for $1-\sigma\leq s\leq 1,$
\begin{align*}
    \|c\|_{H^{2-s}(\Omega)} \leq \frac{\mathrm{C_{reg}}(s)}{\eta}\|f-\mathscr{G}_c(t,\bullet)-\partial_tc\|_{H^{-s}(\Omega)} \leq \frac{\mathrm{C_{reg}}(s)}{\eta}\big(\|f\|_{H^{-s}(\Omega)}+L_\mathfrak{g}\|c\|+\|\partial_tc\|\big),
\end{align*}
with a triangle inequality, $\|\bullet\|_{H^{-s}(\Omega)}\lesssim \|\bullet\|,$  the hypotheses~\ref{hyp:A2}, and Remark~\ref{rem:Lip} applied in the last step. Integrate the last displayed inequality  over $(0,t)$ to arrive at
\begin{align} \label{ineq:ellreg1}
    \int_0^t \|c\|^2_{H^{2-s}(\Omega)}\mathrm{~d}\widetilde{t} \leq \frac{\mathrm{C_{reg}}(s)^2}{\eta^2}\Bigg(\int_0^t\|f\|_{H^{-s}(\Omega)}^2\mathrm{~d}\widetilde{t} +L_\mathfrak{g}^2\int_0^t\|c\|^2\mathrm{~d}\widetilde{t} +\int_0^t\|\partial_tc\|^2\mathrm{~d}\widetilde{t} \Bigg) .
\end{align}
Since $\|f\|_{ L^2(0,T;H^{-s}(\Omega))}\lesssim 1$ from the embedding $L^\infty(\Omega)\hookrightarrow L^2(\Omega)$, $\|c\|_{L^2(0,T;L^2(\Omega))}\lesssim 1$ from Theorem~\ref{thrm:c_bd} with the embedding $L^\infty(\Omega) \hookrightarrow L^2(\Omega),$   and $\int_0^T\|\partial_tc\|^2\mathrm{~d}t\lesssim 1$ from~\eqref{ineq:part_tcbd}, the inequality~\eqref{ineq:ellreg1} implies $\displaystyle \int_0^t\|c\|^2_{H^{2-s}(\Omega)}\mathrm{~d}t\lesssim \frac{\mathrm{C_{reg}}(s)^2}{\eta^2}.$ Thus, $\eta c \in L^2(0,T;H^{2-s}(\Omega)).$

\emph{Step 3. \textnormal{(}uniform bound on $\|\partial_tc\|^2$\textnormal{)}}. Here, we use $f \in H^1(0,T;L^2(\Omega)).$ Differentiate~\eqref{eqn:Dis_apprx} with respect to $t$ and multiply by $a_i'(t)$ to obtain
\begin{align*}
    (\partial_{tt} c_n,a_i'(t)\phi_i)+a(\partial_t c_n,a_i'(t)\phi_i)+(\partial_t\mathscr{G}_{c_n}(t,\bullet), a_i'(t)\phi_i)=(\partial_tf,a_i'(t)\phi_i) \;\; \text{for all} \;\; 1\leq i \leq n.
\end{align*}
A summation over $1\leq i\leq n$ leads to
\begin{align*}
\frac{1}{2}\frac{\mathrm{d}}{\mathrm{d}t}\|\partial_tc_n\|^2+a(\partial_tc_n,\partial_tc_n)+(\partial_t\mathscr{G}_{c_n}(t,\bullet),\partial_tc_n)=( \partial_tf,\partial_tc_n) .
\end{align*}
Integrate   over $(0,t)$ and apply chain rule $(\partial_t\mathscr{G}_{c_n}(t,\bullet),\partial_tc_n)=(\partial_t\mathfrak{g}(t,\bullet,c_n)+\partial_c\mathfrak{g}(t,\bullet,c_n)\partial_tc_n,\partial_tc_n)$ from Remark~\ref{rem:chainrule} to arrive at
\begin{multline}\label{eqn:ST3}
\|\partial_tc_n\|^2+2\int_0^ta(\partial_tc_n,\partial_tc_n)\mathrm{~d}\widetilde{t}+2\int_0^t(\partial_t\mathfrak{g}(t,x,c_n)+\partial_c\mathfrak{g}(t,x,c_n)\partial_tc_n,\partial_tc_n)\mathrm{~d}\widetilde{t}\\=2C+2\int_0^t( \partial_tf,\partial_tc_n)\mathrm{~d}\widetilde{t},
\end{multline}
where $C:=\|\partial_tc_n(0,\bullet)\|^2=\|h_0\|^2\leq( \eta^2\|c_\mathrm{ini}\|_{H^2(\Omega)}^2+L_\mathfrak{g}^2\|c_\mathrm{ini}\|^2+\|f(0,\bullet)\|^2)\lesssim 1$ from~\ref{hyp:C1}, with $f\in C([0,T];L^2(\Omega))$ obtained from the embedding $H^1(0,T;L^2(\Omega))\hookrightarrow C([0,T];L^2(\Omega)).$  This, Cauchy inequality, and Young's inequality applied to the third term in the LHS of~\eqref{eqn:ST3} with Remark~\ref{rem:chainrule},  and to  $( \partial_tf,\partial_tc_n)$ lead to 
\begin{multline*} 
\|\partial_tc_n\|^2+2\int_0^ta(\partial_tc_n,\partial_tc_n)\mathrm{~d}\widetilde{t}\lesssim (2L_\mathfrak{g}+1)\int_0^t\|\partial_tc_n\|^2\mathrm{~d}\widetilde{t}\\+\int_0^t\|\mathcal{K}(t,\bullet)\|^2\mathrm{~d}\widetilde{t}+\frac{1}{\epsilon}\int_0^t\|\partial_tf\|^2\mathrm{~d}\widetilde{t}+\epsilon\int_0^t\|\partial_tc_n\|_V^2\mathrm{~d}\widetilde{t},
\end{multline*} 
with  $\|\bullet\|\lesssim\|\bullet\|_V$. This, $\int_0^t\|\partial_tc_n\|^2\mathrm{~d}\widetilde{t}\lesssim 1$ from~\eqref{ineq:SS}, and $\mathcal{K},\partial_tf \in L^2(0,T;L^2(\Omega))$ lead to 
\begin{align}
\|\partial_tc_n\|^2+\Big(2-\frac{\epsilon}{\eta}\Big)\int_0^ta(\partial_tc_n,\partial_tc_n)\mathrm{~d}\widetilde{t}\lesssim 1.
\end{align}
 A sufficiently small choice of $\epsilon$ and passing  the  limit as $n \to \infty$ to obtain the bound $\|\partial_tc\|^2\lesssim 1.$ The bound $t\|\partial_tc\|^2\lesssim 1$ also follows.

 \emph{Step 4. \textnormal{(}uniform bound on $\int_0^t\|\partial_{tt}c\|^2\mathrm{~d}\widetilde{t}$ and $ta(\partial_tc,\partial_tc)$\textnormal{)}}. Here, we use $f \in H^1(0,T;H^1(\Omega)).$ Differentiate~\eqref{eqn:Dis_apprx} with respect to $t,$ multiply by $a_i''(t),$ and a summation over $1\leq i\leq n$ to arrive at
\begin{align*}
    \|\partial_{tt}c_n\|^2+\frac{1}{2}\frac{\mathrm{d}}{\mathrm{d}t}a(\partial_tc_n,\partial_tc_n)+(\partial_t\mathscr{G}_{c_n}(t,\bullet),\partial_{tt}c_n)=( \partial_tf,\partial_{tt}c_n).
\end{align*}
This, a Cauchy and a Young's inequality applied to $(\partial_t\mathscr{G}_{c_n}(t,\bullet),\partial_{tt}c_n)$ with Remark~\ref{rem:chainrule}, and to $( \partial_tf,\partial_{tt}c_n) $ in the last displayed equation lead to 
\begin{align*}
     \|\partial_{tt}c_n\|^2+\frac{1}{2}\frac{\mathrm{d}}{\mathrm{d}t}a(\partial_tc_n,\partial_tc_n)\leq \frac{L_\mathfrak{g}^2}{2 \epsilon}\|\partial_tc_n\|^2+\frac{1}{2\epsilon}\|\mathcal{K}(t,\bullet)\|^2+ \frac{1}{2\epsilon}\|\partial_tf\|^2+\frac{3}{2}\epsilon \|\partial_{tt}c_n\|^2.
\end{align*}
Integrate the last displayed equation over $(0,t)$ to obtain
\begin{multline*}
2\Big(1-\frac{3}{2}\epsilon\Big)\int_0^t\|\partial_{tt}c_n\|^2\mathrm{~d}\widetilde{t}+a(\partial_tc_n,\partial_tc_n)\lesssim\\ a(\partial_tc_n(0,\bullet),\partial_tc_n(0,\bullet))+ L_\mathfrak{g}^2\int_0^t  \|\partial_tc_n\|^2\mathrm{~d}\widetilde{t}+\int_0^t\|\mathcal{K}(t,\bullet)\|^2\mathrm{~d}\widetilde{t}+\int_0^t\|\partial_tf\|^2\mathrm{~d}\widetilde{t}.
\end{multline*}
Observe that $a(\partial_tc_n(0,\bullet),\partial_tc_n(0,\bullet))=\eta\|\partial_t\nabla c_n(0,\bullet)\|^2\leq \eta(\eta^2\|U^{3/2}c_n(0,\bullet)\|^2+L_\mathfrak{g}^2\|U^{1/2}c_n(0,\bullet)\|^2+\|U^{1/2}f(0,\bullet)\|^2)\leq \eta(\eta^2\|c_\mathrm{ini}\|^2_{D(U^{3/2})}+L_\mathfrak{g}^2\|U^{1/2}c_\mathrm{ini}\|^2+\|U^{1/2}f(0,\bullet)\|^2)\lesssim 1$ from~\ref{hyp:C2}, with  $f\in C([0,T];H^1(\Omega))$ from the embedding $H^1(0,T;H^1(\Omega))\hookrightarrow C([0,T];H^1(\Omega)).$ This and the above displayed inequality lead to
\begin{multline*}
2\Big(1-\frac{3}{2}\epsilon\Big)\int_0^t\|\partial_{tt}c_n\|^2\mathrm{~d}\widetilde{t}+a(\partial_tc_n,\partial_tc_n)\lesssim  L_\mathfrak{g}^2\int_0^t  \|\partial_tc_n\|^2\mathrm{~d}\widetilde{t}\\+\|\mathcal{K}\|^2_{L^2(0,T;L^2(\Omega))}+\|\partial_tf\|^2_{L^2(0,T;L^2(\Omega))}\lesssim 1,
\end{multline*}
with  $\int_0^t\|\partial_tc_n\|^2\mathrm{~d}\widetilde{t}\lesssim 1$ from~\eqref{ineq:SS} and $\mathcal{K},\partial_tf \in L^2(0,T;L^2(\Omega))$. A  sufficiently small choice of $\epsilon,$  and passing the limit  $n \to \infty$ lead to
\begin{align} \label{ref:bddd}
\int_0^t\|\partial_{tt}c\|^2\mathrm{~d}\widetilde{t}+a(\partial_tc,\partial_tc) \lesssim 1.
\end{align}
The bound $ta(\partial_tc,\partial_tc) \lesssim 1$ follows from~\eqref{ref:bddd}.

 \emph{Step 5. \textnormal{(}uniform bound on $\int_0^t\eta^2\|\partial_tc\|^2_{H^{2-s}(\Omega)}\mathrm{~d}\widetilde{t}$ \textnormal{)}}. Consider $ -\eta \Delta\partial_tc=\partial_tf-\partial_t\mathscr{G}_c(t,\bullet)-\partial_{tt} c.$ Set $F=\partial_tf-\partial_t\mathscr{G}_c(t,\bullet)-\partial_{tt}c$ and apply Theorem~\ref{SCR:Ell_reg} to arrive at  the  elliptic regularity for $1-\sigma\leq s\leq 1,$ 
\begin{multline*}
    \|\partial_tc\|_{H^{2-s}(\Omega)}\leq \frac{\mathrm{C_{reg}}(s)}{\eta}\|\partial_tf-\partial_t\mathscr{G}_c(t,\bullet)-\partial_{tt}c\|_{H^{-s}(\Omega)}\\ \leq \frac{\mathrm{C_{reg}}(s)}{\eta}\big(\|\partial_tf\|_{H^{-s}(\Omega)}+\|\mathcal{K}(t,\bullet)\|+L_\mathfrak{g}\|\partial_tc\|+\|\partial_{tt}c\|\big),
\end{multline*}
with a triangle inequality, $\|\bullet\|_{H^{-s}(\Omega)}\lesssim \|\bullet\|,$ and Remark~\ref{rem:chainrule}  in the last step. Integrate the last displayed inequality over $(0,t)$ to arrive at 
\begin{multline*}
    \int_0^t \|\partial_tc\|^2_{H^{2-s}(\Omega)}\mathrm{~d}\widetilde{t} \leq\\\frac{\mathrm{C_{reg}}(s)^2}{\eta^2}\Bigg(\int_0^t\|\partial_tf\|_{H^{-s}(\Omega)}^2\mathrm{~d}\widetilde{t}+\int_0^t\|\mathcal{K}(t,\bullet)\|^2\mathrm{~d}\widetilde{t}+L_\mathfrak{g}^2\int_0^t\|\partial_tc\|^2\mathrm{~d}\widetilde{t} +\int_0^t\|\partial_{tt}c\|^2\mathrm{~d}\widetilde{t} \Bigg) .
\end{multline*}
This, $\partial_tf\in L^2(0,T;H^{-s}(\Omega)),\mathcal{K} \in L^2(0,T;L^2(\Omega)),$ $\int_0^t\|\partial_tc\|^2\mathrm{~d}\widetilde{t}\lesssim 1$ from~\eqref{ineq:part_tcbd},  and $\int_0^t\|\partial_{tt}c\|^2\mathrm{~d}\widetilde{t}\lesssim 1$  from~\eqref{ref:bddd} lead to $\int_0^t \eta^2\|\partial_tc\|^2_{H^{2-s}(\Omega)}\mathrm{~d}\widetilde{t}\lesssim 1.$ This concludes the proof of Theorem~\ref{thrm:imp_regul}. 

\section{Best approximation property of the Ritz projection operator} \label{sec:R_h}
Hypotheses~\hyperlink{HA}{\textbf{(H.A)}}--\hyperlink{HCb}{\textbf{(H.C)}} and~\hyperlink{hyp:H_1}{(H.1)}--\hyperlink{hyp:H_5}{(H.5)} on the bilinear forms and norms, properties of interpolation operator (resp. companion operator) in Table~\ref{tab:HypothesesI} (resp. Table~\ref{tab:HypothesesJ}), hypotheses~\hyperlink{HD}{\textbf{(H.D)}} and~\hyperlink{HE}{\textbf{(H.E)}} allow for the best approximation in Theorem~\ref{thrm:R_h}, and its Corollary~\ref{cor:R_h} on the Ritz projection operator.

\emph{Proof of Theorem~\ref{thrm:R_h}(a).} The proof involves two steps. Step 1 establishes the key identity~\eqref{eqn:key_idd} and  Step 2 presents the control of terms in the right hand side of~\eqref{eqn:key_idd} that lead to a best approximation result.  

    \emph{Step 1. \textnormal{(}key identity\textnormal{)}} Define   $e_h:=(I_hI_{\mathrm{CR}}-R_h)c\in V_h.$ Then, note that $a_h(R_hc,e_h)=a(c,Qe_h)=\eta a_\mathrm{pw}(c,Qe_h)$  from~\eqref{eqn:Q_h} and~\eqref{eqn:a=a_pw}. This shows
    \begin{align*}
        a_h(e_h,e_h)=a_h(I_hI_\mathrm{CR}c,e_h)- \eta a_\mathrm{pw}(c,Qe_h).
    \end{align*}
The decomposition of the first term in RHS of the last displayed equation from the split~\eqref{eqn:a_h} and adding and subtracting $\eta a_\mathrm{pw}(c,e_h)$ lead to 
\begin{align} \label{eqn:sumI}
    a_h(e_h,e_h)&=\eta  a_\mathrm{pw}((I_hI_\mathrm{CR}-1)c,e_h)+\eta a_\mathrm{pw}(c,(1-Q)e_h)+\eta  b_h(I_hI_\mathrm{CR}c,e_h)+\eta p_h(I_hI_\mathrm{CR}c,e_h) \nonumber\\ 
    &=:S_1+S_2+S_3+S_4. 
\end{align}
In the analysis that follows, $S_1$ is retained as it is in~\eqref{eqn:sumI}. The analysis of $S_2$ is presented next. Note that $S_2$ can be expressed  as
\begin{align}
    S_2=\eta a_\mathrm{pw}((1-I_\mathrm{CR})c,(1-Q)e_h)+\eta a_\mathrm{pw}(I_\mathrm{CR}c,(1-I_\mathrm{CR})e_h) \label{eqn:S_2}
\end{align}
with $ a_\mathrm{pw}(I_\mathrm{CR}c,(I_\mathrm{CR}-Q)e_h)=0$ from~\hyperlink{eqn:J_a}{(J.1)} and~\hyperlink{eqn:I_a}{(I.1)}. Reformulate the term $S_3$ by adding and subtracting $\eta b_h(I_\mathrm{CR}c,e_h)$ and $\eta b_h(I_\mathrm{CR}c,I_\mathrm{CR}e_h)$ as   
\begin{align}
    S_3=\eta b_h((I_h-1)I_\mathrm{CR}c,e_h)+\eta b_h(I_\mathrm{CR}c,(1-I_\mathrm{CR})e_h) \label{eqn:S_3}
\end{align}
with $b_h(I_\mathrm{CR}c,I_\mathrm{CR}e_h)=0$ from~\hyperlink{hyp:H_3}{(H.3)}. A substitution of~\eqref{eqn:S_2} and~\eqref{eqn:S_3} in~\eqref{eqn:sumI} lead to
\begin{multline} 
\begin{aligned}
    a_h(e_h,e_h)={}&\eta  a_\mathrm{pw}((I_hI_\mathrm{CR}-1)c,e_h)+\eta a_\mathrm{pw}((1-I_\mathrm{CR})c,(1-Q)e_h)\\&+{}\eta (a_\mathrm{pw}+b_h)(I_\mathrm{CR}c,(1-I_\mathrm{CR})e_h)+ \eta b_h((I_h-1)I_\mathrm{CR}c,e_h)+\eta p_h(I_hI_\mathrm{CR}c,e_h)\\
    =:& \eta(T_1+T_2+T_3+T_4+T_5).\label{eqn:key_idd}
\end{aligned}    
\end{multline}

\emph{Step 2. \textnormal{(}error control\textnormal{)}} The upperbounds for the terms in the RHS of~\eqref{eqn:key_idd} are presented in Table~\ref{tab:ErrCon}. 
\begin{table}[h!]
\centering
\small
\caption{\textbf{Control of the terms in the RHS of~\eqref{eqn:key_idd}}}
\vspace{-4pt}
\label{tab:ErrCon}
\renewcommand{\arraystretch}{1.5}
\resizebox{\textwidth}{!}{
\begin{tabular}{|c|c|c|}
\hline
 & \textbf{Reasoning} & \textbf{Final bound} \\ \hline
$T_1$   & add and subtract $a_\mathrm{pw}(I_\mathrm{CR}c,e_h),$~\hyperlink{hyp:H_1}{(H.1)},~\hyperlink{HBa}{\textbf{(H.B)(a)}},~\hyperlink{HBb}{\textbf{(H.B)(b)}}  & $\mathrm{M_a}\Big(\|(I_h-1)I_\mathrm{CR}c\|_h+\|(1-I_\mathrm{CR})c\|_\mathrm{pw}\Big)\|e_h\|_h$ \\ \hline
$T_2$          & ~\hyperlink{hyp:H_1}{(H.1)},~\hyperlink{HBb}{\textbf{(H.B)(b)}}, boundedness of $1-Q$ & $\mathrm{M_a}\|(1-I_\mathrm{CR})c\|_\mathrm{pw} \|1-Q\|\|e_h\|_h$ \\ \hline
$T_3$         & ~\hyperlink{hyp:H_5}{(H.5)} with $v_\mathrm{CR}=I_\mathrm{CR}c, w_h=e_h,v=c$ and $w=0$ & $\Lambda_\mathrm{dc}\|(1-I_\mathrm{CR})c\|_\mathrm{pw}\|e_h\|_h$ \\ \hline
$T_4$          & \hyperlink{hyp:H_2}{(H.2)} with $v_h=I_hI_\mathrm{CR}c, v_\mathrm{CR}=-I_\mathrm{CR}c, w_h=e_h$ and $w_\mathrm{CR}=0$ & $\mathrm{M_b}\|(I_h-1)I_\mathrm{CR}c\|_h \|e_h\|_h$ \\ \hline

$T_5$          & \begin{tabular}[c]{@{}c@{}}~\hyperlink{hyp:H_4}{(H.4)} with $v_h=I_hI_\mathrm{CR}c,w_h=e_h,v=c$ and $w=0,$  triangle inequality\\ $\|(1-I_hI_\mathrm{CR})c||_h \leq \|(I_h-1)I_\mathrm{CR}c\|_h+\|(1-I_\mathrm{CR})c\|_h $,~\hyperlink{HBa}{\textbf{(H.B)(a)}} \end{tabular} & $\Lambda_c\Big(\|(I_h-1)I_\mathrm{CR}c\|_h+\|(1-I_\mathrm{CR})c\|_\mathrm{pw}\Big)\|e_h\|_h$  \\ \hline

\end{tabular}%
}
\end{table}

A  substitution of  upper bounds of $T_1$ to $T_5$ from Table~\ref{tab:ErrCon} in~\eqref{eqn:key_idd}, and the use of  inequality $\beta \eta\|e_h\|_h^2\leq a_h(e_h,e_h)$   result in 
\begin{align} \label{ineq:Errcontt}
    \hspace{-0.5cm}\beta \|e_h\|_h\leq \Big(\mathrm{M_a}+\mathrm{M_a}\|1-Q\|+\Lambda_\mathrm{dc}+\Lambda_\mathrm{c}\Big)\|(1-I_\mathrm{CR})c\|_\mathrm{pw}+\Big(\mathrm{M_a}+\mathrm{M_b}+\Lambda_\mathrm{c}\Big)\|(I_h-1)I_\mathrm{CR}c\|_h.
\end{align}
Add and subtract $I_\mathrm{CR}c$ and $I_hI_\mathrm{CR}c$ in $\|c-R_hc\|_h.$ This, a triangle inequality, and~\hyperlink{HBa}{\textbf{(H.B)(a)}} show 
\begin{align*}
    \|c-R_hc\|_h \leq \|(1-I_\mathrm{CR})c\|_\mathrm{pw}+\|(1-I_h)I_\mathrm{CR}c\|_h+\|e_h\|_h.
\end{align*}
 This,~\eqref{ineq:Errcontt}, and the inequality $\|(1-I_h)I_\mathrm{CR}c\|_h \leq \Lambda_h\|(1-I_\mathrm{CR})c\|_\mathrm{pw}$  from~\hyperlink{HE}{\textbf{(H.E)}} yield $\|c-R_hc\|_h \leq \mathrm{C_{qo}}\|(1-I_\mathrm{CR})c\|_\mathrm{pw},$ wherein
\begin{align*}
    \mathrm{C_{qo}}=1+\Lambda_h+\beta^{-1}\Big(\mathrm{M_a}+\mathrm{M_a}\|1-Q\|+\Lambda_\mathrm{dc}+\Lambda_\mathrm{c}\Big)+\beta^{-1}\Lambda_h\Big(\mathrm{M_a}+\mathrm{M_b}+\Lambda_\mathrm{c}\Big).
\end{align*}
This concludes the proof.

\emph{Proof of Theorem~\ref{thrm:R_h}(b).} This proof involves four steps. Step 1 delivers the duality result followed by the key identity in Step 2. Control of terms in the key identity and weaker Sobolev norm estimates are established in Step 3 and Step 4, respectively. 

\emph{Step 1. \textnormal{(}duality\textnormal{)}} Set $\psi:=QR_hc\in V$ and $x=c-\psi\in V.$ For $1-\sigma\leq r\leq 1,$ Theorem~\ref{SCR:Appl_HB} gives
\begin{align}
    \|c-\psi\|_{H^r(\Omega)}=\sup_{0\neq \widehat{G}\in H^{-r}(\Omega)}\displaystyle\frac{\widehat{G}(c-\psi)}{\|\widehat{G}\|_ {H^{-r}(\Omega)}}=G(c-\psi),
\end{align}
where the supremum is attained at $\ell_x:=G\in  H^{-r}(\Omega)\subset V^*$ with $\|G\|_{ H^{-r}(\Omega)}=1,$ where $V^*$ is the topological dual of $V.$ The unique Riesz representation $z\in V$ of the functional $G(\bullet)=a(\bullet,z)$  defined on the Hilbert space $V$ endowed with the norm $a(\bullet,\bullet)^{1/2}$ solves $-\eta\Delta z=G.$ This implies
\begin{align} \label{ref:Step_1a_h}
\|c-\psi\|_{H^r(\Omega)}=a(c-\psi,z).
\end{align}
The elliptic regularity (see Theorem~\ref{SCR:Ell_reg}) yields 
\begin{align} \label{eqn:ellptic_norm}
    \|z\|_{H^{2-r}(\Omega)}\leq \eta^{-1} \mathrm{C_{reg}}(r)
\end{align}
with $z\in V \cap H^{2-r}(\Omega) $ and $1\leq 2-r\leq 1+\sigma.$

Next, define $z_h:=I_hI_\mathrm{CR}z \in V_h$ and $\zeta:=Qz_h=JI_\mathrm{CR}z_h\in V.$ A substitution of $v=c$ and the test function $v_h=z_h $ in~\eqref{eqn:Q_h} gives $$a_h(R_hc,z_h)=a(c,\zeta).$$

\emph{Step 2. \textnormal{(}key identity\textnormal{)}} Add and subtract $a(c-\psi,\zeta)$ to $a(c-\psi,z)$ and employ the last displayed identity and~\eqref{eqn:a=a_pw} to arrive at 
\begin{align} \label{eqn:key_identity__precurser}
    a(c-\psi,z)=a(c-\psi,z-\zeta)+a_h(R_hc,z_h)-\eta a_\mathrm{pw}(\psi, \zeta).
\end{align}
The analysis of $a_h(R_hc,z_h)-\eta a_\mathrm{pw}(\psi, \zeta)$ in the RHS of~\eqref{eqn:key_identity__precurser} departs as below. 
The split~\eqref{eqn:a_h} applied to $a_h(R_hc,z_h)$ plus adding and subtracting the term  $\eta a_\mathrm{pw}(\psi,z_h)$ allow for
\begin{multline} \label{eqn:key_identity_precurser_1}
    a_h(R_hc,z_h)-\eta a_\mathrm{pw}(\psi, \zeta)=\eta a_\mathrm{pw}(R_hc-\psi,z_h)+\eta a_\mathrm{pw}(\psi,z_h-\zeta)  \\+\eta b_h(R_hc,z_h)+\eta p_h(R_hc,z_h).  
\end{multline}
 The analysis  that follows next is summarised here for clarity. The terms $\eta a_\mathrm{pw}(R_hc-\psi,z_h)+\eta a_\mathrm{pw}(\psi,z_h-\zeta)$ and $\eta b_h(R_hc,z_h)$ in the RHS of the last displayed equation are expanded using  algebra. The resulting expansions are combined with~\eqref{eqn:key_identity_precurser_1} and~\eqref{eqn:key_identity__precurser} to arrive at the key identity.  

Algebra applied on $\eta a_\mathrm{pw}(R_hc-\psi,z_h){}+{}\eta a_\mathrm{pw}(\psi,z_h-\zeta)$ in~\eqref{eqn:key_identity_precurser_1} with $a_\mathrm{pw}(I_\mathrm{CR}R_hc-\psi,I_\mathrm{CR}z_h)= 0 = a_\mathrm{pw}(I_\mathrm{CR}R_hc,I_\mathrm{CR}z_h-\zeta)$ from~\hyperlink{eqn:J_a}{(J.1)} and~\hyperlink{eqn:ICR_a1}{(I.1)} reveals
\begin{multline} \label{eqn:key_identity_2}
    \eta a_\mathrm{pw}(R_hc-\psi,z_h)+\eta a_\mathrm{pw}(\psi,z_h-\zeta)=\eta a_\mathrm{pw}(R_h c-\psi,(1-I_\mathrm{CR})z_h)\\+\eta a_\mathrm{pw}((1-I_\mathrm{CR})R_hc,I_\mathrm{CR}z_h)+\eta a_\mathrm{pw}(\psi-I_\mathrm{CR}R_hc,z_h-\zeta)+\eta a_\mathrm{pw}(I_\mathrm{CR}R_hc,(1-I_\mathrm{CR})z_h).
\end{multline}
Since $b_h(\bullet,\bullet)=0$ on $S \times S$ from~\hyperlink{hyp:H_3}{(H.3)}, it follows 
\begin{multline} \label{eqn:key_identity_3}
    \eta b_h(R_hc,z_h)=\eta b_h((1-I_\mathrm{CR})R_hc,(1-I_\mathrm{CR})z_h)\\+{}\eta b_h((1-I_\mathrm{CR})R_hc,I_\mathrm{CR}z_h)+\eta b_h(I_\mathrm{CR}R_hc,(1-I_\mathrm{CR})z_h).
\end{multline} \noeqref{eqn:key_identity_2}\noeqref{eqn:key_identity_3}
Combine~\eqref{eqn:key_identity__precurser}--\eqref{eqn:key_identity_3} to arrive at the key identity 
\begin{align}
    a(c-\psi,z) ={}& a(c-\psi,z-\zeta)+\eta a_\mathrm{pw}(R_h c-\psi,(1-I_\mathrm{CR})z_h)+\eta a_\mathrm{pw}(\psi-I_\mathrm{CR}R_hc,z_h-\zeta)\\&{}+{}\eta b_h((1-I_\mathrm{CR})R_hc,(1-I_\mathrm{CR})z_h)+\eta(a_\mathrm{pw}+b_h)(I_\mathrm{CR}R_hc,(1-I_\mathrm{CR})z_h)\\
    &{}+{}\eta (a_\mathrm{pw}+b_h)((1-I_\mathrm{CR})R_hc,I_\mathrm{CR}z_h)+\eta p_h(R_hc,z_h)\\ \label{eqn:KI}
    =:&K_1+\eta(K_2+K_3 + K_4+ K_5 + K_6+ K_7).
\end{align}

\emph{Step 3. \textnormal{(}control of terms in key identity\textnormal{)}} The control of terms $K_1$ to $K_7$ in the RHS of~\eqref{eqn:KI}, hypotheses used, and the final bounds are presented in Table~\ref{tab:ErrCon_3}. The intermediate bounds that lead to final bounds in Table~\ref{tab:ErrCon_3}  are presented in Table~\ref{tab:ErrCon_2}.

\begin{table}[h!]
\centering
\small
\caption{\textbf{Intermediate bounds that enables final bounds in Table~\ref{tab:ErrCon_3}}}
\vspace{-4pt}
\label{tab:ErrCon_2}
\renewcommand{\arraystretch}{1.5}
\resizebox{\textwidth}{!}{
\begin{tabular}{|c|p{5.5cm}|p{8cm}|}
\hline
 & \textbf{Reasoning} & \textbf{Upper bound} \\ \hline
\hypertarget{R:R_1}{(R.1)}   & \hyperlink{HE}{\textbf{(H.E)}} with $v_\mathrm{CR}=I_\mathrm{CR}z,v=z$ & $\|z_h-I_\mathrm{CR}z\|_h \leq \Lambda_h\|(1-I_\mathrm{CR})z\|_\mathrm{pw}$ \\ \hline
\hypertarget{R:R_2}{(R.2)}          & \hyperlink{HD}{\textbf{(H.D)}} with $v_h=R_hc,v=c$ & $\|(1-I_\mathrm{CR})R_hc\|_h \leq \Lambda_\mathrm{CR}\|(1-R_h)c\|_h$ \\ \hline
\hypertarget{R:R_3}{(R.3)}         & Add and subtract $I_\mathrm{CR}z,$  triangle inequality,~\hyperlink{HBa}{\textbf{(H.B)(a)}} with~\hyperlink{R:R_1}{(R.1)} & $\|z-z_h\|_h \leq(1+\Lambda_h)\|(1-I_\mathrm{CR})z\|_\mathrm{pw}$ \\ \hline
\hypertarget{R:R_4}{(R.4)}         & \hyperlink{HBa}{\textbf{(H.B)(a)}}, add and subtract $R_hc,$ triangle inequality,~\hyperlink{R:R_2}{(R.2)} & $\|(1-I_\mathrm{CR}R_h)c\|_\mathrm{pw}\leq (1+\Lambda_\mathrm{CR})\|(1-R_h)c\|_h$ \\ \hline
\hypertarget{R:R_5}{(R.5)}          & \hyperlink{HD}{\textbf{(H.D)}} with $v_h=z_h,v=z$ and~\hyperlink{R:R_3}{(R.3)} & $\|(1-I_\mathrm{CR})z_h\|_h \leq \Lambda_\mathrm{CR}(1+\Lambda_h)\|(1-I_\mathrm{CR})z\|_\mathrm{pw}$ \\ \hline
\hypertarget{R:R_6}{(R.6)}   & \hyperlink{HBa}{\textbf{(H.B)(a)}}, add and subtract $z_h,$ triangle inequality,~\hyperlink{R:R_3}{(R.3)} and~\hyperlink{R:R_5}{(R.5)} & $\|z-I_\mathrm{CR}z_h\|_\mathrm{pw}\leq(1+\Lambda_\mathrm{CR})(1+\Lambda_h)\|(1-I_\mathrm{CR})z\|_\mathrm{pw}$ \\ \hline
\hypertarget{R:R_7}{(R.7)}          & \hyperlink{eqn:J_c}{(J.3)} with $v_\mathrm{CR}=I_\mathrm{CR}R_hc,v=c,$~\hyperlink{R:R_4}{(R.4)} & $\|\psi-I_\mathrm{CR}R_hc\|_\mathrm{pw}\leq \Lambda_J (1+\Lambda_\mathrm{CR})\|(1-R_h)c\|_h$ \\ \hline
\hypertarget{R:R_8}{(R.8)}         & \hyperlink{eqn:J_c}{(J.3)} with $v_\mathrm{CR}=I_\mathrm{CR}z_h,v=z,$~\hyperlink{R:R_6}{(R.6)} & $\|\zeta-I_\mathrm{CR}z_h\|_\mathrm{pw}\leq \Lambda_J(1+\Lambda_\mathrm{CR})(1+\Lambda_h)\|(1-I_\mathrm{CR})z\|_\mathrm{pw}$ \\ \hline
\hypertarget{R:R_9}{(R.9)}         & Add and subtract $I_\mathrm{CR}R_hc,$ triangle inequality,~\hyperlink{R:R_4}{(R.4)} and~\hyperlink{R:R_7}{(R.7)} & $\|c-\psi\|_\mathrm{pw} \leq (1+\Lambda_J)(1+\Lambda_\mathrm{CR})\|(1-R_h)c\|_h$ \\ \hline
\hypertarget{R:R_10}{(R.10)}          & Add and subtract $I_\mathrm{CR}z_h,$ triangle inequality,~\hyperlink{R:R_6}{(R.6)} and~\hyperlink{R:R_8}{(R.8)} & $\|z-\zeta\|_\mathrm{pw}\leq (1+\Lambda_J)(1+\Lambda_\mathrm{CR})(1+\Lambda_h)\|(1-I_\mathrm{CR})z\|_\mathrm{pw}$ \\ \hline
\hypertarget{R:R_11}{(R.11)}         & Add and subtract $I_\mathrm{CR}R_hc,$ triangle inequality,~\hyperlink{HBa}{\textbf{(H.B)(a)}} with~\hyperlink{R:R_7}{(R.7)} and~\hyperlink{R:R_2}{(R.2)} & $\|\psi-R_hc\|_h \leq (\Lambda_\mathrm{CR}+\Lambda_J(1+\Lambda_\mathrm{CR}))\|(1-R_h)c\|_h$ \\ \hline
\hypertarget{R:R_12}{(R.12)}          & Add and subtract $I_\mathrm{CR}z_h,$ triangle inequality,~\hyperlink{HBa}{\textbf{(H.B)(a)}} with~\hyperlink{R:R_8}{(R.8)} and~\hyperlink{R:R_5}{(R.5)} & $\|\zeta-z_h\|_h\leq (1+\Lambda_h)(\Lambda_\mathrm{CR}+\Lambda_J(1+\Lambda_\mathrm{CR}))\|(1-I_\mathrm{CR})z\|_\mathrm{pw}$ \\ \hline

\end{tabular}%
}
\end{table}

\begin{table}[h!]
\centering
\small
\caption{\textbf{Control of the terms in the RHS of~\eqref{eqn:KI}}}
\vspace{-3pt}
\label{tab:ErrCon_3}
\renewcommand{\arraystretch}{1.5}
\resizebox{\textwidth}{!}{
\begin{tabular}{|c|p{6.3cm}|p{9.5cm}|}
\hline
 & \textbf{Reasoning} & \textbf{Final bound} \\ \hline
$K_1$  & Continuity of $a(\bullet,\bullet),~\|\bullet\|_V = \|\bullet\|_{\mathrm{pw}}$ in $V,$~\hyperlink{R:R_9}{(R.9)} and~\hyperlink{R:R_10}{(R.10)} & $\eta  (1+\Lambda_J)^2(1+\Lambda_\mathrm{CR})^2(1+\Lambda_h)\|(1-R_h)c\|_h\|(1-I_\mathrm{CR})z\|_\mathrm{pw}$ \\ \hline
$K_2$         & \hyperlink{hyp:H_1}{(H.1)},~\hyperlink{HBb}{\textbf{(H.B)(b)}},~\hyperlink{R:R_11}{(R.11)} and~\hyperlink{R:R_5}{(R.5)} & $\mathrm{M_a} \Lambda_\mathrm{CR}(1+\Lambda_h)(\Lambda_\mathrm{CR}+\Lambda_J(1+\Lambda_\mathrm{CR}))\|(1-I_\mathrm{CR})z\|_\mathrm{pw}\|(1-R_h)c\|_h$ \\ \hline
$K_3$        & \hyperlink{hyp:H_1}{(H.1)},~\hyperlink{HBb}{\textbf{(H.B)(b)}},~\hyperlink{R:R_7}{(R.7)} and~\hyperlink{R:R_12}{(R.12)} & $\mathrm{M_a}\Lambda_J (1+\Lambda_\mathrm{CR})(1+\Lambda_h)(\Lambda_\mathrm{CR}+\Lambda_J(1+\Lambda_\mathrm{CR}))\|(1-R_h)c\|_h\|(1-I_\mathrm{CR})z\|_\mathrm{pw}$ \\ \hline
$K_4$        & \hyperlink{hyp:H_2}{(H.2)} with $v_h=R_hc, v_\mathrm{CR}=-I_\mathrm{CR}R_hc,w_h=z_h,w_\mathrm{CR}=-I_\mathrm{CR}z_h,$~\hyperlink{R:R_2}{(R.2)} and~\hyperlink{R:R_5}{(R.5)} & $\mathrm{M_b}\Lambda_\mathrm{CR}^2(1+\Lambda_h)\|(1-R_h)c\|_h\|(1-I_\mathrm{CR})z\|_\mathrm{pw}$ \\ \hline
$K_5$          & \hyperlink{hyp:H_5}{(H.5)} with $v_\mathrm{CR}=I_\mathrm{CR}R_hc,w_h=z_h,v=c,w=z ,$~\hyperlink{R:R_4}{(R.4)} and~\hyperlink{R:R_3}{(R.3)} & $\Lambda_\mathrm{dc}(1+\Lambda_\mathrm{CR})(1+\Lambda_h)\|(1-R_h)c\|_h\|(1-I_\mathrm{CR})z\|_\mathrm{pw}$ \\ \hline
$K_6$   & \hyperlink{hyp:H_5}{(H.5)} with $w_h=R_hc,v_\mathrm{CR}=I_\mathrm{CR}z_h,w=c,v=z,$~\hyperlink{R:R_6}{(R.6)}& $\Lambda_\mathrm{dc}(1+\Lambda_\mathrm{CR})(1+\Lambda_h)\|(1-R_h)c\|_h\|(1-I_\mathrm{CR})z\|_\mathrm{pw}$ \\ \hline
$K_7$         & \hyperlink{hyp:H_4}{(H.4)} with $v_h=R_hc,w_h=z_h,v=c,w=z,$ ~\hyperlink{R:R_3}{(R.3)} & $ \Lambda_\mathrm{c}(1+\Lambda_h)\|(1-R_h)c\|_h\|(1-I_\mathrm{CR})z\|_\mathrm{pw}$ \\ \hline

\end{tabular}%
}
\end{table}

A  substitution of  upper bounds of $K_1$ to $K_7$ from Table~\ref{tab:ErrCon_3} in~\eqref{eqn:KI} 
lead to 
\begin{align} \label{ref:KI_bd}
a(c-\psi,z)\leq \eta\widehat{\mathrm{C}}\|(1-R_h)c\|_h\|(1-I_\mathrm{CR})z\|_\mathrm{pw},
\end{align}
wherein
\begin{multline*}
    \widehat{\mathrm{C}}=(1+\Lambda_J)^2(1+\Lambda_\mathrm{CR})^2(1+\Lambda_h)+\mathrm{M_a} \Lambda_\mathrm{CR}(1+\Lambda_h)(\Lambda_\mathrm{CR}+\Lambda_J(1+\Lambda_\mathrm{CR}))\\+\mathrm{M_a}\Lambda_J (1+\Lambda_\mathrm{CR})(1+\Lambda_h)(\Lambda_\mathrm{CR}+\Lambda_J(1+\Lambda_\mathrm{CR}))+\mathrm{M_b}\Lambda_\mathrm{CR}^2(1+\Lambda_h)\\+2\Lambda_\mathrm{dc}(1+\Lambda_\mathrm{CR})(1+\Lambda_h)+\Lambda_\mathrm{c}(1+\Lambda_h).
\end{multline*}

\emph{Step 4. \textnormal{(}weaker Sobolev norm estimates\textnormal{)}} Property~\hyperlink{eqn:ICR_c}{(I.3)} shows that the solution $z\in V$ of the dual problem in Step 1 for $1-\sigma \leq r \leq 1$ satisfies
\begin{align*}
    \|(1-I_\mathrm{CR})z\|_\mathrm{pw} \leq \eta^{-1}\mathrm{C_{int}} (r)\mathrm{C_{reg}}(r) h^{1-r},
\end{align*}
with~\eqref{eqn:ellptic_norm}  in the last step. Substitute~\eqref{ref:KI_bd} in~\eqref{ref:Step_1a_h} and use of the last displayed estimate to arrive at 
\begin{align} \label{eqn:triangle_lowernorm_1}
    \|c-\psi\|_{H^r(\Omega)} \leq \widehat{\mathrm{C}}\mathrm{C_{int}} (r)\mathrm{C_{reg}}(r) h^{1-r}\|(1-R_h)c\|_h.
\end{align}
The property~\hyperlink{eqn:J_d}{(J.4)} with $v_1 = R_h c,v = c,$ and~\hyperlink{HBb}{\textbf{(H.B)(b)}} shows 
\begin{align}  \label{eqn:triangle_lowernorm_2}
    \|\psi-R_hc\|_{H^r(\mathcal{T})}\leq \mathrm{C_c}(r)h^{1-r}\|(1-R_h)c\|_h,
\end{align}for $1-\sigma \le r \le 1.$ Then, the triangle inequality $\|(1-R_h)c\|_{H^r(\mathcal{T})} \le \|c-\psi\|_{H^r(\mathcal{T})} + \|\psi-R_hc\|_{H^r(\mathcal{T})}$, $\|\bullet\|_{H^r(\mathcal{T})} \le \|\bullet\|_{H^r(\Omega)}$, and~\eqref{eqn:triangle_lowernorm_1}--\eqref{eqn:triangle_lowernorm_2} reveal
\begin{align} 
    \|(1-R_h)c\|_{H^r(\mathcal{T})}\leq \mathrm{C_{\ell o}}(r) h^{1-r}\|(1-R_h)c\|_h, 
\end{align}
where $\mathrm{C_{\ell o}}(r)=\mathrm{C_c}(r)+\widehat{\mathrm{C}}\mathrm{C_{int}}(r)\mathrm{C_{reg}}(r).$ This concludes the proof.
\begin{corollary} \label{cor:R_h}
    If $c\in H_0^1(\Omega)\cap H^{2-s}(\Omega)$  with $1-\sigma\leq r,s \leq 1$ and $\sigma \in (0,1],$ then the following hold
    \begin{enumerate}
    \renewcommand{\labelenumi}{\rm{(\alph{enumi})}}
        \item  $\|(1-R_h)c\|_h \leq \mathrm{C_{qo}}\mathrm{C_{int}}(s)h^{1-s}\|c\|_{H^{2-s}(\Omega)}, $  \; and 
        \item $\|(1-R_h)c\|_{H^{r}(\mathcal{T})}\leq \mathrm{C_\mathrm{\ell o}}(r)\mathrm{C_{qo}}\mathrm{C_{int}}(s)h^{2-(r+s)}         \|c\|_{H^{2-s}(\Omega)}.$
    \end{enumerate}
\end{corollary}

\emph{Proof of Corollary~\ref{cor:R_h}(a).} The proof follows from Theorem~\ref{thrm:R_h}(a) and~\hyperlink{eqn:ICR_c}{(I.4)}.  

\emph{Proof of Corollary~\ref{cor:R_h}(b).} The proof directly follows from Theorem~\ref{thrm:R_h}(b).
\begin{remark}
    In Corollary~\ref{cor:R_h}, the index $s$ quantifies regularity of the solution $c$ and $r$ quantifies the order of weaker Sobolev norm. Further, the elliptic regularity index $\sigma$ is a constant that depends on the geometry of the domain. For convex polygonal domain, it follows $\sigma =1$~\emph{\cite{Ell_reg}.} Table~\ref{tab:Hypotheses_rateC} presents the rate of convergence for the lowest and highest values of $s.$ In particular, for $r=0,$ the order of convergence for $\|\bullet\|$ is $h^{1+\sigma}$~(resp. $h$) ~for $s=1-\sigma$~(resp. $s=1$).  
\end{remark}

\begin{table}[h!]
\centering
\small
\caption{\textbf{Rate of convergence for different values of s}}
\vspace{-2pt}
\label{tab:Hypotheses_rateC}
\renewcommand{\arraystretch}{1.2}
\newcolumntype{C}{>{\centering\arraybackslash}m{3cm}}
\resizebox{0.9\textwidth}{!}{
\begin{tabular}{|C|C|C|>{\centering\arraybackslash}p{4.5cm}|}
\hline

\multirow{2}{*}{\parbox{3cm}{\centering \textbf{Value of $s$}}} & 
\multirow{2}{*}{\parbox{3cm}{\centering \textbf{Regularity of $c$}}} & 
\multicolumn{2}{c|}{\textbf{Rate of convergence }} \\ \cline{3-4}

 & & $\|\bullet\|_h$-norm & \shortstack{Lower order norm $\|\bullet\|_{H^r(\mathcal{T})}$ \\ $(1-\sigma \leq r \leq 1)$} \\ 
\hline

General result  & $H^{2-s}(\Omega)$ & $h^{1-s}$ & $h^{2-(r+s)}$ \\ 
\hline

$s=1-\sigma$ & $H^{1+\sigma}(\Omega)$ & $h^\sigma$ & $h^{1-r+\sigma}$ \\ 
\hline

$s=1$ & $H^1(\Omega)$ & $1$ & $h^{1-r}$ \\ 
\hline

\end{tabular}%
}
\end{table}
\section{Well--posedness and stability of semi and fully discrete solutions} \label{sec:SFDF}
This section presents the well--posedness and stability estimates of semi and fully discrete solutions from Definitions~\ref{def:SDS} and~\ref{def:FDS}, respectively in Theorems~\ref{thrm:WP_SD}--\ref{thrm:St_FD}. 
\begin{remark} \label{rem:Qv_h}
    Triangle inequality and a choice of $v=0,v_1=v_h$ in~\hyperlink{eqn:J_d}{\textnormal{(J.4)}} lead to
    \begin{align*}
        \|Qv_h\|_V= \|Qv_h\|_\mathrm{pw}\leq \|(1-Q)v_h\|_\mathrm{pw}+\|v_h\|_\mathrm{pw}\lesssim \|v_h\|_h,
    \end{align*}
    with~\hyperlink{Hbb}{\textnormal{\textbf{(H.B)(b)}}} in the last step. 
\end{remark}
\begin{theorem}[Well--posedness of semidiscrete solution] \label{thrm:WP_SD}
  Suppose that $c_\mathrm{ini}\in V,f \in L^2(0,T;V^*),$ and hypotheses~\textnormal{\ref{hyp:A1}--\ref{hyp:A2}} hold.   Then, for any $T>0,$ there exists a unique  $c_h$ to~\eqref{eqn:SDS} such that the following hold,
    \begin{align*}
        c_h \in L^\infty(0,T;L^2(\Omega))\cap L^2(0,T;V)\;\; \text{and} \;\; \partial_t c_h\in L^2(0,T;V^*).
    \end{align*}
\end{theorem}
\emph{Proof of Theorem~\ref{thrm:WP_SD}.} Since $V_h$ is finite dimensional and~\eqref{eqn:SDS}  forms a system of nonlinear ordinary differential equations for each  $t \in(0,T],$ Picard--Lindel\"{o}f's Theorem guarantees  unique existence of a local solution $c_h$ in $(0,t^*)$ for some $t^*>0.$ The global existence and uniqueness are ensured by the a priori bounds  and analytical continuation arguments similar to Theorem~\ref{thrm:c_bd}.
\begin{theorem}[Stability of semidiscrete solution] \label{thrm:St_SD}
Suppose that $c_{\mathrm{ini}}\in V,f\in L^\infty(0,T;H^{-s}(\Omega)), \; \partial_tf \in L^2(0,T;H^{-s}(\Omega))$  for $0\leq s \leq 1$, the  hypotheses~\textnormal{\ref{hyp:A1}--\ref{hyp:A3}}, and the compatibility conditions~\textnormal{\ref{hyp:C1}}--\textnormal{\ref{hyp:C2}} hold. Then, for any $T>0,$ there exists a unique  $c_h$ to~\eqref{eqn:SDS}  such that the following regularity results hold with the extra regularity assumptions on $f$ as in Theorem~\ref{thrm:imp_regul},
    \begin{align*}
        \eta\|c_h\|_h^2+\int_0^t \|\partial_tc_h\|^2\mathrm{~d}\widetilde{t}\lesssim1\;\;\text{and} 
\int_0^t\|\partial_{tt}c_h(\widetilde{t},\bullet)\|^2\mathrm{d}\widetilde{t}\lesssim 1,
    \end{align*}
    where $1-\sigma\leq s \leq 1\;$ and  $\sigma \in(0,1]$ is the index of elliptic regularity that depends on the geometry of $\Omega.$  
 \end{theorem}
 \emph{Proof of Theorem~\ref{thrm:St_SD}.} Define the Lyapunov energy functional $\mathcal{L}:V_h\to\mathbb{R}$ by
    \begin{align*} 
        \mathcal{L}(v_h):=\frac{1}{2}a_h(v_h,v_h)+(\mathscr{G}_{v_h}(t,\bullet),v_h)-\langle f,Qv_h\rangle .
    \end{align*}
Set $v_h=c_h\in V$ in the last displayed equation and differentiate with respect to $t$ to arrive at
\begin{align} \label{eqn:SL1}
    \frac{\mathrm{d}}{\mathrm{d}t}\mathcal{L}(c_h)=a_h(c_h,\partial_tc_h)+(\mathscr{G}_{c_h}(t,\bullet),\partial_tc_h)+(\partial_t\mathscr{G}_{c_h}(t,\bullet),c_h)-\langle f,\partial_tQc_h\rangle -\langle \partial_tf,Qc_h\rangle.
\end{align}
 Choose the test function $v_h=\partial_tc_h\in V_h$ in~\eqref{eqn:SDS}   to obtain
\begin{align} \label{eqn:SL2}
\|\partial_tc_h\|^2+a_h(c_h,\partial_tc_h)+(\mathscr{G}_{c_h}(t,\bullet),\partial_tc_h)-\langle f,\partial_tQc_h\rangle =0.
\end{align}
A combination of~\eqref{eqn:SL1} and~\eqref{eqn:SL2} leads to
\begin{align} \label{eqn:SL3}
    \frac{\mathrm{d}}{\mathrm{d}t}\mathcal{L}(c_h)+\|\partial_tc_h\|^2-(\partial_t\mathscr{G}_{c_h}(t,\bullet),c_h)+\langle \partial_tf,Qc_h\rangle =0.
\end{align}
Integrate~\eqref{eqn:SL3} over $(0,t)$ for $t \in (0,T)$ to obtain
\begin{multline*}
   \mathcal{L}(c_h)+\int_0^t \|\partial_tc_h\|^2\mathrm{~d}\widetilde{t}-(\mathscr{G}_{c_h}(t,\bullet),c_h)+\int_0^t\langle \partial_tf,Qc_h\rangle \mathrm{~d}\widetilde{t} =\\\mathcal{L}(c_{0h})-(\mathscr{G}_{c_{0h}}(t,\bullet),c_{0h}) -\int_0^t(\mathscr{G}_{c_h}(t,\bullet)
   ,\partial_tc_h)\mathrm{~d}\widetilde{t}, 
\end{multline*}
with an integration by parts applied to the term $\displaystyle\int_0^t(\partial_t\mathscr{G}_{c_h}(t,\bullet),c_h)\mathrm{~d}\widetilde{t}.$  This and the definition of $\mathcal{L}(\bullet)$ lead to
\begin{multline} \label{eqn:SApp_L}
    \frac{1}{2}a_h(c_h,c_h)+\int_0^t \|\partial_tc_h\|^2\mathrm{~d}\widetilde{t} =\frac{1}{2}a_h(c_{0h},c_{0h})\\+\langle f,Q(c_h-c_{0h})\rangle  -\int_0^t(\mathscr{G}_{c_h}(t,\bullet)
   ,\partial_tc_h)\mathrm{~d}\widetilde{t}-\int_0^t\langle \partial_tf,Qc_h\rangle \mathrm{~d}\widetilde{t}.
\end{multline}
 The boundedness $a_h(\bullet,\bullet)\leq M\|\bullet\|^2_h$  and the coercivity $\beta \eta\|\bullet\|_h^2\leq a_h(\bullet,\bullet)$ of $a_h(\bullet,\bullet),$  the similar bounds in Table~\ref{tab:Imp_Regu}, and Remark~\ref{rem:Qv_h}  lead to
\begin{multline} \label{ineq:SSS}
    (\beta \eta-\epsilon)\|c_h\|_h^2+(2-\epsilon L_\mathfrak{g}^2)\int_0^t \|\partial_tc_h\|^2\mathrm{~d}\widetilde{t}\lesssim (M+\epsilon)\|c_{0h}\|_h^2+\frac{1}{\epsilon}\|f\|^2_{H^{-s}(\Omega)}\\+\frac{1}{\epsilon}\int_0^t\|c_h\|_V^2\mathrm{~d}\widetilde{t}
+\int_0^t\|\partial_tf\|_{H^{-s}(\Omega)}^2\mathrm{~d}\widetilde{t}+\int_0^t\|c_h\|^2_h\mathrm{~d}\widetilde{t}.
\end{multline}
This, Gronwall's inequality (see Theorem~\ref{ref:GI}) with  $ f \in L^\infty(0,T;H^{-s}(\Omega))$, $\|c_h\|_{L^2(0,T;V)}\lesssim 1$ from Theorem~\ref{thrm:WP_SD},  $\partial_tf \in L^2(0,T;H^{-s}(\Omega)),$ and a sufficiently small choice of $\epsilon$  show $\|c_h\|_h^2\lesssim 1.$  This in~\eqref{ineq:SSS} leads to $\eta\|c_h\|^2_h+\int_0^t\|\partial_tc_h\|^2\mathrm{~d}\widetilde{t}\lesssim1.$

 The remaining regularity result is established using the arguments similar to the  proof of  Theorem~\ref{thrm:imp_regul}, and hence is omitted here. 
\begin{lemma} \label{lem:f^n}
      Suppose that $f \in L^2(0,T;H^{-s}(\Omega))$ for $0\leq s \leq 1.$ Then, the set $\{f^n\}_{n=1}^N$  defined by $f^n=\fint_{t_{n-1}}^{t_n}f(\tilde{t},\bullet)\mathrm{~d}\tilde{t}$ satisfies
      \begin{align} \label{ineq:f^n-f1}
         \hspace{-0.7cm}\mathrm{(a)}~\tau\sum_{n=1}^N\|f^n\|^2_{H^{-s}(\Omega)}\lesssim\|f\|^2_{L^2(0,T;H^{-s}(\Omega))},~\text{and}~\mathrm{(b)}~\sum_{n=1}^N\int_{t_{n-1}}^{t_n}\|f^n-f\|^2_{H^{-s}(\Omega)}\mathrm{d}t\to 0 \; \text{as} \; \tau \to 0.
      \end{align}
      If $f \in H^\gamma(0,T;H^{-s}(\Omega))$ for some $\gamma\in [0,1],$ then 
      \begin{align}  \label{ineq:f^n-f2}
          \sum_{n=1}^N\int_{t_{n-1}}^{t_n}\|f^n-f\|^2_{H^{-s}(\Omega)}\mathrm{~d}t\leq \mathrm{C}_f\tau^{2\gamma} \|f\|^2_{H^\gamma(0,T;H^{-s}(\Omega))}.
      \end{align}
  \end{lemma}
\emph{Proof of Lemma~\ref{lem:f^n}.} The proof of~\eqref{ineq:f^n-f1} follows directly using the same arguments as in~\cite{TemamNSE} and~\eqref{ineq:f^n-f2} as in~\cite{hou_2006}. 

\begin{theorem}[Well--posedness of fully discrete solution] \label{thrm:WP_FD}
    For $n\in\{1,2,\ldots,N-1\}$ and  let $c_h^{n-1}$ be given. If the temporal discretisation factor  $\tau<1/(2L_\mathfrak{g}+1),$ then~\eqref{eqn:FDS} admits a unique solution  $c_h^n\in V_h.$ 
\end{theorem} 
\emph{Proof of Theorem~\ref{thrm:WP_FD}.}  The proof is divided into two parts, existence and uniqueness. 
    
    \emph{\textnormal{(}Existence\textnormal{)}}~\emph{Step 1. \textnormal{(}definition of map\textnormal{)}} Fix $n$ and suppose that $c_h^{n-1}$  is given. Define a  map $F:V_h\to V_h$ that takes $c_h^n\to F(c_h^n)$  by  
    \begin{align} \label{eqn:Ex_FD}  \hspace{-0.7cm} a_h\big((F(c_{h}^n),v_h\big)=\ell(v_h)=(c_h^n,v_h)+\tau a_h(c_h^n, v_h)+\tau(\mathscr{G}_{c_h^n}(t_n,\bullet),v_h)-\tau\langle f^n,Qv_h\rangle -(c_{h}^{n-1},v_h^n).
    \end{align}
    Note that $a_h(\bullet,\bullet)$ is a bounded and continuous bilinear form on $V_h$ and $\ell(\bullet)$ is  a continuous linear form on $V_h.$ Therefore, Lax--Milgram theorem (see Theorem~\ref{SCR:LM}) guarantees the existence of a unique $F(c_h^n)\in V_h$ corresponding to each $c_h^n \in V_h$ that solves~\eqref{eqn:Ex_FD}.

\emph{Step 2. \textnormal{(}continuity of map\textnormal{)}} Hypotheses~\hyperlink{HCa}{\textbf{(H.C)(a)}}--\hyperlink{HCb}{\textbf{(H.C)(b)}} and the Lipschitz continuity of $\mathscr{G}$   show
\begin{align*}
    \beta\eta\|F(c_h^n)-F(\widetilde{c_h^n})\|_h\leq (1+\tau(M+L_\mathfrak{g}))\|c_h^n-\widetilde{c_h^n}\|_h.
\end{align*}
 Thus $F(c_h^n)\to F(\widetilde{c_h^n})$ in $V_h$ as $c_h^n\to \widetilde{c_h^n}$ in $V_h.$ This shows the continuity of map $F.$

\emph{Step 3. \textnormal{(}existence of ${c_h^{n^*}}$\textnormal{)}}
Set $v_h=c_{h}^n$ in~\eqref{eqn:Ex_FD}. Remark~\ref{rem:GC} and $\|Qv_h\|_{H_0^s(\Omega)}\lesssim\|Qv_h\|_V \lesssim  \|v_h\|_h$ from Remark~\ref{rem:Qv_h} yield
\begin{align*}
      a_h\big(F(c_{h}^n),c_{h}^n\big) \geq \|c_{h}^n\|^2(1-\tau L_\mathfrak{g})+\tau \beta\eta \|c_h^n\|^2_h-\tau\|f^n\|_{H^{-s}(\Omega)}\|c_h^n\|_h-\|c_{h}^{n-1}\|\|c_{h}^n\| . 
 \end{align*}
Choose $\tau$ sufficiently small so that $1-\tau L_\mathfrak{g}=1/2$ and use $\|c_h^n\|\leq \|c_h^n\|_h=\mathrm{R}$ to  get 
\begin{align*}
    a_h\big(F(c_{h}^n),c_{h}^n\big) \geq \Big(\frac{1}{2}\|c_h^n\|-\|c_h^{n-1}\|\Big)\|c_h^n\|+\tau \mathrm{R}(\beta \eta \|c_h^n\|-\|f^n\|_{H^{-s}(\Omega)}).
\end{align*}
Set $\|c_{h}^n\|>3\|c_{h}^{n-1}\|=\mathrm{C_1}$  and $\beta \eta \|c_h^n\|\geq 2\|f^n\|_{H^{-s}(\Omega)}=\mathrm{C_2}.$ Choose $\mathrm{C}=\mathrm{min}\{\mathrm{C_1,C_2}\}$ and this reveals
$a_h\big(F(c_{h}^n),c_{h}^n\big) \geq \mathrm{C}(\|c_h^n\|+\tau \|c_h^n\|_h)>0.$ Theorem~\ref{SCR:Topisin_FA_Kesavan} guarantees the existence of some ${c_h^{n^*}}$ with $\|c_h^{n^*}\|_h\leq \mathrm{R}$ such that $F({c_h^{n^*}})=0.$

\emph{\textnormal{(}Uniqueness\textnormal{)}} Let $c_h^n$ and $d_h^n$ be two solutions satisfying~\eqref{eqn:FDS}. Then, $z_h^n=c_h^n-d_h^n$ satisfies
    \begin{align*}
      \bigg( \frac{z_h^n-z_h^{n-1}}{\tau},v_h\bigg)+a_h\big(z_h^n,v_h\big)=(\mathscr{G}_{d_h^n}(t_n,\bullet)-\mathscr{G}_{c_h^n}(t_n,\bullet),v_h). 
    \end{align*}
    Set $v_h=z_h^n.$ The use of $\big(\partial_t z_h^n,z_h^n\big)\geq \frac{1}{2}\partial_t \|z_h^n\|^2$, Cauchy inequality and the Lipschitzness of $\mathscr{G}$  yield
    \begin{align*}
        \frac{1}{2}\partial_t \|z_h^n\|^2+\beta\eta\| z_h^n\|_h^2\leq L_\mathfrak{g}\|z_h^n\|^2.
    \end{align*} 
    Thus, $\partial_t \|z_h^n\|^2\leq 2L_\mathfrak{g} \|z_h^n\|^2 .$ This leads to 
    \begin{align*}
        \|z_h^n\|^2\leq \frac{1}{1-2\tau L_\mathfrak{g}}\|z_h^{n-1}\|^2.
    \end{align*}
    Observe that $z_h^0=0$ and assume  that $z_h^{n-1}=0.$ Thus, for sufficiently small $\tau$ with $1-2\tau L_\mathfrak{g} >0,$  we obtain $z_h^n=0$ by the above displayed inequality, and thus arrive at a contradiction. Thus, the uniqueness of discrete solution $c_h^n$ follows.
\begin{theorem}[Stability of fully discrete solution] \label{thrm:St_FD}
If the temporal discretisation factor  $\tau<1/(2L_\mathfrak{g}+1),$ then the solution $c_h^n\in V_h$ of the fully discrete problem~\eqref{eqn:FDS} satisfies the following 
\begin{align}
    \sum_{n=1}^N\tau\|c_h^n\|^2_h\lesssim \eta^{-1}(\|c_{h}^0\|^2_h+\|f\|^2_{L^2(0,T;H^{-s}(\Omega))})\;\;\; \text{for all }\;\; n\geq 1.
\end{align}
\end{theorem}
\emph{Proof of Theorem~\ref{thrm:St_FD}.} Choose $v_h=c_h^n$ in~\eqref{eqn:FDS}. This, the identity $(\delta_tc_h^n,c_h^n)=\frac{1}{2 \tau}(\|c_h^n\|^2-\|c_h^{n-1}\|^2+\|c_h^n-c_h^{n-1}\|^2)$ and the nonnegativeness of $\|c_h^n-c_h^{n-1}\|^2$ lead to 
    \begin{align*}
        \frac{1}{2 \tau}(\|c_h^n\|^2-\|c_h^{n-1}\|^2)+a_h(c_h^n,c_h^n)+(\mathscr{G}_{c_h^n}(t_n,\bullet),c_h^n)\leq\langle f^n,Qc_h^n\rangle. 
    \end{align*}
    Multiply the last displayed equation throughout by $2\tau.$ Hypothesis~\hyperlink{HCb}{\textbf{(H.C)(b)}},~\ref{hyp:A2}, Remark~\ref{rem:Lip}, the bound $\langle f^n, Qc_h^n\rangle \leq \|f^n\|_{{H^{-s}}(\Omega)}\|\|c_h^n\|_h$ from $\|Qc_h^n\|_{H^s_0(\Omega)}\lesssim\|Qc_h^n\|_V \lesssim\|c_h^n\|_h$ in Remark~\ref{rem:Qv_h}, followed by  Young's inequality with $\epsilon>0$ reveal
    \begin{align*}
        (1-2 \tau L_\mathfrak{g})\|c_h^n\|^2+2 \tau \Big(\beta \eta-\frac{\epsilon}{2}\Big)\|c_h^n\|_h^2\lesssim \|c_h^{n-1}\|^2+\frac{\tau}{2\epsilon}\|f^n\|^2_{{H^{-s}}(\Omega)}.
    \end{align*}
    By the choice of $\tau<1/(2L_\mathfrak{g}+1)$ and a sufficiently small choice of $\epsilon>0,$ sum over $1\leq n \leq N$ in the above inequality to obtain
    \begin{align*}
\|c_h^N\|^2+\eta\sum_{n=1}^N\tau\|c_h^n\|_h^2\lesssim \|c_{h}^0\|^2+\tau\sum_{n=1}^N\|f^n\|^2_{{H^{-s}}(\Omega)}\lesssim \|c_{h}^0\|_h^2+\|f\|^2_{L^2(0,T;H^{-s}(\Omega))},
    \end{align*}
    with $\|c_h^0\|\lesssim\|c_h^0\|_h$ and~\eqref{ineq:f^n-f1}$\mathrm{(a).}$  This leads to $\sum_{n=1}^N\tau\|c_h^n\|_h\lesssim \eta^{-1/2}(\|c_{h}^0\|_h+\|f\|_{L^2(0,T;H^{-s}(\Omega))}).$
\section{Semidiscrete error analysis} \label{sec:SDEA}
This section presents a priori error estimates for the semidiscrete scheme. The error $e=c-c_h$ is defined as 
 \begin{align} \label{eqn:error_split}
     c-c_h:=\rho+\theta \;\; \text{where}\;\; \rho=c-R_hc\;\text{and}\; \theta=R_hc-c_h.
 \end{align}
The estimate for $\rho$ is proved in Theorem~\ref{thrm:R_h} and Corollary~\ref{cor:R_h}. 
 The key identity and the control of nonlinear terms in establishing error estimates involving $\theta$ are proved in Lemma~\ref{ref:KI_lemma} and Lemma~\ref{lem:CNT} respectively. Estimate for $\theta$ is established in Theorem~\ref{thrm:Rhc-ch}.
\begin{lemma}[Key identity] \label{ref:KI_lemma}
     Suppose $c$  \textnormal{(}resp. $c_h$\textnormal{)} solves~\eqref{eqn:Weak_sol} \textnormal{(}resp. \eqref{eqn:SDS}\textnormal{)}. Then, for all $v_h \in V_h$
     \begin{align} \label{eqn:key_id}
         (\partial_t \theta,v_h)+a_h(\theta,v_h)=(\partial_tc+\mathscr{G}_c(t,\bullet),(1-Q)v_h)-(\partial_t \rho,v_h)-(\mathscr{G}_c(t,\bullet)-\mathscr{G}_{c_h}(t,\bullet),v_h).
     \end{align}
 \end{lemma}
\emph{Proof of Lemma~\ref{ref:KI_lemma}.} Set $v=c$ in~\eqref{eqn:Q_h}. Then,  $a_h(R_hc,v_h)=a(c,Qv_h)$ for all $v_h \in V_h.$ This leads to $ a_h(\theta,v_h)+a_h(c_h,v_h)=a(c,Qv_h).$
    Observe that~\eqref{eqn:error_split} gives $\partial_tc_h=\partial_tc-\partial_t\theta-\partial_t \rho.$ Also,~\eqref{eqn:SDS} shows
    \begin{align*}
          a_h(c_h,v_h)=-(\partial_tc_h,v_h)-\big(\mathscr{G}_{c_h}(t,\bullet),v_h\big)+\langle f,Qv_h\rangle.
    \end{align*}
    A combination of all this reveals
    \begin{align}
        (\partial_t \theta,v_h) +a_h(\theta,v_h)=(\partial_tc,v_h)-(\partial_t\rho,v_h)+a(c,Qv_h)+\big(\mathscr{G}_{c_h}(t,\bullet),v_h\big)-\langle f,Qv_h\rangle.
    \end{align}
    The bilinear form $a(c,Qv_h)=-\langle\partial_tc,Qv_h\rangle-\big(\mathscr{G}_c(t,\bullet),Qv_h\big)+\langle f,Qv_h\rangle=-(\partial_tc,Qv_h)-\big(\mathscr{G}_c(t,\bullet),Qv_h\big)+\langle f,Qv_h\rangle $ from the definition of weak solution~\eqref{eqn:Weak_sol} and $\partial_tc\in L^2(0,T;L^2(\Omega))$ from Theorem~\ref{thrm:imp_regul}, add and subtract $\big(\mathscr{G}_{c}(t,\bullet),v_h\big),$ and elementary algebra yield~\eqref{eqn:key_id}.

\begin{lemma}[Control of nonlinear terms] \label{lem:CNT} 
     Suppose $c$ \textnormal{(}resp. $c_h$\textnormal{)} solves~\eqref{eqn:Weak_sol} \textnormal{(}resp. \eqref{eqn:SDS}\textnormal{)}. Then, for any $\epsilon_1,\epsilon_2>0,$ it holds
     \begin{enumerate}
     \renewcommand{\labelenumi}{\rm{(\alph{enumi})}}
         \item $|(\mathscr{G}_c(t,\bullet)-\mathscr{G}_{c_h}(t,\bullet),\theta)|\lesssim L_\mathfrak{g}(\epsilon_1+\epsilon_1^{-1})\|\theta\|^2+L_\mathfrak{g}\epsilon_1^{-1}\|\rho\|^2,$ \; and
         \item $|(\mathscr{G}_{c}(t,\bullet)-\mathscr{G}_{c_h}(t,\bullet),\partial_t\theta)|\lesssim L_\mathfrak{g} \epsilon_2\|\partial_t\theta\|^2+L_\mathfrak{g}\epsilon_2^{-1}(\|\rho\|^2+\|\theta\|^2),$
     \end{enumerate}
     where the constant absorbed in $\lesssim$ is just a factor of $1/2.$
\end{lemma}

\emph{Proof of Lemma~\ref{lem:CNT}(a).}  Cauchy inequality, Remark~\ref{rem:Lip}, and the error split~\eqref{eqn:error_split} lead to
\begin{align} \label{ref:MVT}
    |(\mathscr{G}_c(t,\bullet)-\mathscr{G}_{c_h}(t,\bullet),\psi)|\leq L_\mathfrak{g}\|\rho+\theta\|\|\psi\|.
\end{align}
 Set $\psi=\theta$ in~\eqref{ref:MVT}, apply Young's inequality and then, triangle inequality to obtain
\begin{align*}
    |(\mathscr{G}_c(t,\bullet)-\mathscr{G}_{c_h}(t,\bullet),\theta)|\leq \frac{L_\mathfrak{g}\epsilon_1}{2}\|\theta\|^2+\frac{L_\mathfrak{g}}{2\epsilon_1}\|\rho+\theta\|^2\lesssim L_\mathfrak{g}(\epsilon_1+\epsilon_1^{-1})\|\theta\|^2+L_\mathfrak{g}\epsilon_1^{-1}\|\rho\|^2.
\end{align*}
\emph{Proof of Lemma~\ref{lem:CNT}(b).} Set $\psi=\partial_t\theta$ in~\eqref{ref:MVT} and apply Young's inequality to get
\begin{align*}
    |(\mathscr{G}_c(t,\bullet)-\mathscr{G}_{c_h}(t,\bullet),\partial_t\theta)| \leq \frac{L_\mathfrak{g}\epsilon_2}{2}\|\partial_t\theta\|^2+\frac{L_\mathfrak{g}}{2\epsilon_2}\|\rho+\theta\|^2 \lesssim  L_\mathfrak{g} \epsilon_2\|\partial_t\theta\|^2+L_\mathfrak{g}\epsilon_2^{-1}(\|\rho\|^2+\|\theta\|^2),
\end{align*}
with triangle inequality  in the last step. 
\begin{theorem}[Estimates for $R_hc-c_h$] \label{thrm:Rhc-ch}
    Suppose $c$ \textnormal{(}resp. $c_h$\textnormal{)} solves~\eqref{eqn:Weak_sol} \textnormal{(}resp. \eqref{eqn:SDS}\textnormal{)} and $c_\mathrm{ini}\in V.$ For $0< t\leq T$  and $\sigma\in (0,1],$ it holds
    \begin{enumerate}
    \renewcommand{\labelenumi}{\rm{(\alph{enumi})}}
        \item $\|R_hc-c_h\|\lesssim \eta^{-2}h^{},$ \; and
        \item $\|R_hc-c_h\|_h\lesssim \eta^{-5/2}h^{}.$
    \end{enumerate}
\end{theorem}

\emph{Proof of Theorem~\ref{thrm:Rhc-ch}(a).} This proof involves 3 steps. Firstly, the energy estimate for $\theta$ is established. Various bounds for the RHS of the energy estimate are shown in Step 2. Step 3 involves the application of Gronwall's inequality that will lead to our required estimate.

\emph{Step 1. \textnormal{(}energy estimate for $\theta$\textnormal{)}} Set $v_h=t\theta$ in~\eqref{eqn:key_id}. This leads to
\begin{align} \label{eqn:KI_theta}
         ( \partial_t \theta,t\theta)+ta_h(\theta,\theta)=t\big[(\partial_tc+\mathscr{G}_c(t,\bullet),(1-Q)\theta)-(\partial_t \rho,\theta)-(\mathscr{G}_c(t,\bullet)-\mathscr{G}_{c_h}(t,\bullet),\theta)\big].
     \end{align}
Observe that the basic product rule for derivatives gives the identity $( \partial_t \theta,t\theta)=\frac{1}{2}\frac{\mathrm{d}}{\mathrm{d}t}t\|\theta\|^2-\frac{1}{2}\|\theta\|^2.$ An application of Young's inequality leads to $|(\partial_t \rho,\theta)|\leq \epsilon_3\|\partial_t\rho\|^2+\epsilon_3^{-1}\|\theta\|^2$ with some $\epsilon_3>0.$ A combination of these in~\eqref{eqn:KI_theta} with the Cauchy inequality  leads to the energy estimate
\begin{multline} \label{ref:SDS_energyest}
    \frac{1}{2}\frac{\mathrm{d}}{\mathrm{d}t}t\|\theta\|^2+ta_h(\theta,\theta)\leq (\frac{1}{2}+\epsilon_3^{-1}t)\|\theta\|^2\\+t\big[(\|\partial_tc\|+L_\mathfrak{g}\|c\|)\|\theta-Q\theta\|_{L^2(\mathcal{T})}+\epsilon_3\|\partial_t\rho\|^2-\big(\mathscr{G}_c(t,\bullet)-\mathscr{G}_{c_h}(t,\bullet),\theta\big)\big],
\end{multline}
with $\|\bullet\|_{L^2(\mathcal{T})}\leq\|\bullet\|$   in the last step. 

\emph{Step 2. \textnormal{(}intermediate bounds for~\eqref{ref:SDS_energyest}\textnormal{)}}   Remark~\ref{rem:Lip} and Lemma~\ref{lem:CNT} in~\eqref{ref:SDS_energyest} show
\begin{multline} \label{ref:St_2}
    \frac{1}{2}\frac{\mathrm{d}}{\mathrm{d}t}t\|\theta\|^2+ta_h(\theta,\theta)\lesssim (\frac{1}{2}+t(\epsilon_3^{-1}+L_\mathfrak{g}(\epsilon_1+\epsilon_1^{-1})))\|\theta\|^2\\+t\big[(\|\partial_tc\|+L_\mathfrak{g}\|c\|)\|\theta-Q\theta\|_{L^2(\mathcal{T})}+\epsilon_3\|\partial_t\rho\|^2+L_\mathfrak{g}\epsilon_1^{-1}\|\rho\|^2\big].
\end{multline}
 Observe that $\|\theta-Q\theta\|_{L^2(\mathcal{T})}\lesssim h\|\theta\|_\mathrm{pw}\lesssim\eta^{-1/2}ha_h(\theta,\theta)^{1/2}$ from~\hyperlink{eqn:J_d}{(J.4)} with $r=0$,~\hyperlink{HBb}{\textbf{(H.B)(b)}}, and the coercivity property~\hyperlink{HCb}{\textbf{(H.C)(b)}}.  An application of Young's inequality leads to
 \begin{align*}
   t(\|\partial_tc\|+L_\mathfrak{g}\|c\|)\|\theta-Q\theta\|_{L^2(\mathcal{T})}\lesssim \frac{t}{2}(\|\partial_tc\|^2+L_\mathfrak{g}^2\|c\|^2)\eta^{-1}h^2+\frac{t}{2} a_h(\theta,\theta).
 \end{align*}
The bound $t\|\partial_tc\|^2\lesssim 1$ from Theorem~\ref{thrm:imp_regul} applied to the above inequality results in
\begin{align} \label{ref:Sec}
    t(\|\partial_tc\|+L_\mathfrak{g}\|c\|)\|\theta-Q\theta\|_{L^2(\mathcal{T})}\lesssim \frac{1}{2}(1+L_\mathfrak{g}^2\|c\|^2t)\eta^{-1}h^{2}+\frac{t}{2}a_h(\theta,\theta).
\end{align}
 Corollary~\ref{cor:R_h} with $s=1-\sigma$ and $r=0$ in Table~\ref{tab:Hypotheses_rateC} shows 
\begin{align} \label{ref:Thi}
    t(\epsilon_3\|\partial_t\rho\|^2+L_\mathfrak{g}\epsilon_1^{-1}\|\rho\|^2) \lesssim t\eta^{-2}h^{2(1+\sigma)}(\epsilon_3\|\partial_tc\|^2_{H^{1+\sigma}(\Omega)}+L_\mathfrak{g}\epsilon_1^{-1}\|c\|^2_{H^{1+\sigma}(\Omega)}).
\end{align}

 Observe that
\begin{align} \label{ref:part_r+r}
    \int_0^t \widetilde{t}(\epsilon_3\|\partial_t\rho\|^2+L_\mathfrak{g}\epsilon_1^{-1}\|\rho\|^2)\mathrm{~d}\widetilde{t} \lesssim \eta^{-4}h^{2(1+\sigma)}t(\epsilon_3+L_\mathfrak{g}\epsilon_1^{-1}),
\end{align}
where $\int_0^t \eta^2\|\partial_tc\|^2_{H^{1+\sigma}(\Omega)}\mathrm{~d}\widetilde{t}\lesssim1  $ and $\eta c\in L^2(0,T;H^{1+\sigma}(\Omega))$ from Theorem~\ref{thrm:imp_regul} used in the above step. Choose $\epsilon_1=1/2$ and substitute~\eqref{ref:Sec} and~\eqref{ref:Thi} in~\eqref{ref:St_2} with some elementary algebra lead to 
\begin{multline} \label{ref:main_st}
    \frac{\mathrm{d}}{\mathrm{d}t}t\|\theta\|^2+ta_h(\theta,\theta)\lesssim (\frac{1}{2}+t(\epsilon_3^{-1}+L_\mathfrak{g}))\|\theta\|^2+(1+L_\mathfrak{g}^2\|c\|^2t)\eta^{-1}h^{2}\\+t\eta^{-2}h^{2(1+\sigma)}(\epsilon_3\|\partial_tc\|^2_{H^{1+\sigma}(\Omega)}+L_\mathfrak{g}\|c\|^2_{H^{1+\sigma}(\Omega)}).
\end{multline}

 Integrate~\eqref{ref:main_st} over $(0,t),$ use $\|c\|_{L^2(0,T;L^2(\Omega))}\lesssim 1$ from~\eqref{ineq:cbd_1}, embedding $L^\infty \hookrightarrow L^2(\Omega),$  and apply~\eqref{ref:part_r+r}  to get
\begin{align*}
t\|\theta\|^2+\int_0^t\widetilde{t}a_h(\theta,\theta)\mathrm{~d}\widetilde{t}\lesssim \int_0^t (\frac{1}{2}+\widetilde{t}(\epsilon_3^{-1}+L_\mathfrak{g}))\|\theta\|^2\mathrm{~d}\widetilde{t}+t(1+L_\mathfrak{g}^2)\eta^{-1}h^{2}+\eta^{-4}h^{2(1+\sigma)}t(\epsilon_3+L_\mathfrak{g}).
\end{align*}
A simple cancellation of $t$ in the above displayed inequality leads to
\begin{align} \label{ref:St_3}
\|\theta\|^2\lesssim t^{-1} \int_0^t (\frac{1}{2}+\widetilde{t}(\epsilon_3^{-1}+L_\mathfrak{g}))\|\theta\|^2\mathrm{~d}\widetilde{t}+(1+L_\mathfrak{g}^2)\eta^{-1}h^{2}+\eta^{-4}h^{2(1+\sigma)}(\epsilon_3 +L_\mathfrak{g}).
\end{align}

\emph{Step 3. \textnormal{(}Gronwall's inequality\textnormal{)}} Set $\epsilon_3=t.$ Observe that $\widetilde{t}(\epsilon_3^{-1}+L_\mathfrak{g})<1+L_\mathfrak{g}T$ by the fact that $\widetilde{t}/t<1$ and $\widetilde{t}<T.$ This in~\eqref{ref:St_3} leads to 
\begin{align*}
    \|\theta\|^2\lesssim t^{-1} \int_0^t \|\theta\|^2\mathrm{~d}\widetilde{t}+(1+L_\mathfrak{g}^2)\eta^{-1}h^{2}+\eta^{-4}h^{2(1+\sigma)}(T+L_\mathfrak{g}).
\end{align*}
An application of Gronwall's inequality (see Theorem~\ref{ref:GI}) to the above displayed inequality yields
\begin{align} \label{ref:CGI_1}
    \|\theta\|^2\lesssim \big((1+L_\mathfrak{g}^2)\eta^{-1}h^{2}+\eta^{-4}h^{2(1+\sigma)}(T+L_\mathfrak{g})\big)T. 
\end{align}
This and $h\leq \mathrm{C}_\Omega$ lead to $\|R_hc-c_h\|\lesssim \eta^{-2}h^{}.$

\emph{Proof of Theorem~\ref{thrm:Rhc-ch}(b).} This proof involves 3 steps. Step 1 involves the energy estimate for $\partial_t\theta$ and some identities. Estimates for  terms in Step 1 are established in Step 2.  Gronwall's inequality is worked out in Step 3 which  concludes the proof.

\emph{Step 1. \textnormal{(}ODE in time\textnormal{)}}  Set $v_h=t\partial_t \theta$ in~\eqref{eqn:key_id} to get
\begin{multline} \label{ref:ODE_t}
    t\|\partial_t\theta\|^2+a_h(\theta,t\partial_t \theta)=t\big[( \partial_tc+\mathscr{G}_c(t,\bullet),(1-Q)\partial_t\theta)\\-(\partial_t \rho,\partial_t\theta)-(\mathscr{G}_c(t,\bullet)-\mathscr{G}_{c_h}(t,\bullet),\partial_t\theta)\big].
\end{multline}
Observe that the symmetry of $a_h(\bullet,\bullet)$ yields $\displaystyle\frac{\mathrm{d}}{\mathrm{d}t} (ta_h(\theta,\theta))=2a_h(\theta,t\partial_t \theta)+a_h(\theta,\theta),$ and
\begin{multline*}
     \frac{\mathrm{d}}{\mathrm{d}t}\big[t(\partial_tc+\mathscr{G}_c(t,\bullet),(1-Q)\theta)\big]=(\partial_tc+\mathscr{G}_c(t,\bullet),(1-Q)\theta)\\+t(\partial_{tt}c+\partial_t\mathfrak{g}(t,\bullet,c)+\partial_c\mathfrak{g}(t,\bullet,c)\partial_tc,(1-Q)\theta)+t\big(\partial_tc+\mathscr{G}_c(t,\bullet),(1-Q)\partial_t \theta\big),
\end{multline*}
from Remark~\ref{rem:chainrule}. The above two identities and~\eqref{ref:ODE_t} lead to
\begin{align} \label{ref:St_1_id}
     t\|\partial_t\theta\|^2+\frac{1}{2}\frac{\mathrm{d}}{\mathrm{d}t}(ta_h(\theta,\theta))\leq& \frac{1}{2}a_h(\theta,\theta)-t(\partial_t \rho,\partial_t\theta)-(\partial_tc+\mathscr{G}_c(t,\bullet),(1-Q)\theta)\nonumber\\ \nonumber-&t(\partial_{tt}c+\partial_t\mathfrak{g}(t,\bullet,c)+\partial_c\mathfrak{g}(t,\bullet,c)\partial_tc,(1-Q)\theta)\\-&t\big(\mathscr{G}_c(t,\bullet)-\mathscr{G}_{c_h}(t,\bullet),\partial_t\theta\big)+\frac{\mathrm{d}}{\mathrm{d}t}\big[t(\partial_tc+\mathscr{G}_c(t,\bullet),(1-Q)\theta)\big].
\end{align}

\emph{Step 2. \textnormal{(}estimates for the terms in~\eqref{ref:St_1_id}\textnormal{)}} The use of Young's inequality yields
\begin{align*}
    t(\partial_t \rho,\partial_t\theta)\leq 4t\|\partial_t\rho\|^2+\frac{1}{4}t\|\partial_t \theta\|^2.
\end{align*}
 Cauchy inequality and  $\|\theta-Q\theta\|_{H^r(\mathcal{T})}\lesssim h^{1-r}\|\theta\|_\mathrm{pw}\lesssim\eta^{-1/2}h^{1-r}a_h(\theta,\theta)^{1/2}$ with $r=0$   lead to 
 \begin{align*}
     (\partial_tc+\mathscr{G}_c(t,\bullet),(1-Q)\theta) \lesssim (\|\partial_tc\|+L_\mathfrak{g}\|c\|)\eta^{-1/2}h^{}a_h(\theta,\theta)^{1/2},
 \end{align*}
where  $\|\bullet\|_{L^2(\mathcal{T})}\leq \|\bullet\|,$~\ref{hyp:A2}, and Remark~\ref{rem:Lip} are used. An application of Young's inequality applied to the above inequality with $\|\partial_tc\|^2\lesssim 1$ from Theorem~\ref{thrm:imp_regul} and $\|c\|^2\lesssim\|c\|_{V}^2=\eta^{-1}a(c,c)\lesssim \eta^{-1}$ from~\eqref{ineq:part_tcbd} to arrive at
\begin{align*}
    (\partial_tc+\mathscr{G}_c(t,\bullet),(1-Q)\theta) \lesssim (1+\eta^{-1}L_\mathfrak{g}^2)\eta^{-1}h^{2}+a_h(\theta,\theta) .
\end{align*}
Again, Cauchy inequality and  $\|\theta-Q\theta\|_{H^r(\mathcal{T})}\lesssim h^{1-r}\|\theta\|_\mathrm{pw}\lesssim\eta^{-1/2}h^{1-r}a_h(\theta,\theta)^{1/2}$ with $r=0$ lead to 
\begin{align*}
    t(\partial_{tt}c+\partial_t\mathfrak{g}(t,\bullet,c)+\partial_c\mathfrak{g}(t,\bullet,c)\partial_tc,(1-Q)\theta) \lesssim &t(\|\partial_{tt}c\|+\|\mathcal{K}(t,\bullet)\|+L_\mathfrak{g}\|\partial_tc\|)\eta^{-1/2}h^{} a_h(\theta,\theta)^{1/2}\\
    \lesssim& t\eta^{-1} h^{2}(\|\partial_{tt}c\|^2+\|\mathcal{K}(t,\bullet)\|^2+L_\mathfrak{g}^2\|\partial_tc\|^2+) +ta_h(\theta,\theta),
\end{align*}
where  Young's inequality is used in the last step. The bound $\|\partial_tc\|^2\lesssim\|\partial_tc\|^2_{V} =\eta^{-1}a(\partial_tc,\partial_tc) $  in the above inequality arrives at
\begin{multline*}
     t(\partial_{tt}c+\partial_t\mathfrak{g}(t,\bullet,c)+\partial_c\mathfrak{g}(t,\bullet,c)\partial_tc,(1-Q)\theta) \lesssim \\t\eta^{-1} h^{2}(\|\partial_{tt}c\|^2+\|\mathcal{K}(t,\bullet)\|^2+\eta^{-1}L_\mathfrak{g}^2a(\partial_tc,\partial_tc)) +ta_h(\theta,\theta).
\end{multline*}
Set $\epsilon_2=1/4L_\mathfrak{g}$ in Theorem~\ref{lem:CNT} to get
\begin{align*}
    t\big|\big(\mathscr{G}_c(t,\bullet)-\mathscr{G}_{c_h}(t,\bullet),\partial_t\theta\big)\big|\lesssim \frac{1}{4}t\|\partial_t\theta\|^2+4tL_\mathfrak{g}^2(\|\rho\|^2+\|\theta\|^2).
\end{align*}

\emph{Step 3. \textnormal{(}Gronwall's inequality\textnormal{)}} Substitute all the above estimates in~\eqref{ref:St_1_id} to get
\begin{align*}
    t\|\partial_t\theta\|^2+\frac{\mathrm{d}}{\mathrm{d}t}(ta_h(\theta,\theta)) \lesssim (1+t)a_h(\theta,\theta)+(1+\eta^{-1}L_\mathfrak{g}^2)\eta^{-1}h^{2}+t\|\partial_t\rho\|^2+t\eta^{-1} h^{2}(\|\partial_{tt}c\|^2+\|\mathcal{K}(t,\bullet)\|^2\\+\eta^{-1}L_\mathfrak{g}^2a(\partial_tc,\partial_tc))+tL_\mathfrak{g}^2(\|\rho\|^2+\|\theta\|^2)+\frac{\mathrm{d}}{\mathrm{d}t}\big[t(\partial_tc+\mathscr{G}_c(t,\bullet),(1-Q)\theta)\big].
\end{align*}
Integrate the above displayed inequality over $(0,t)$ to obtain 
\begin{align} \label{ref:Main_St2}
\int_0^t\widetilde{t}\|\partial_t\theta\|^2\mathrm{~d}\widetilde{t}+ta_h(\theta,\theta) \leq& \int_0^t (1+\widetilde{t})a_h(\theta,\theta)\mathrm{~d}\widetilde{t}+t(1+\eta^{-1}L_\mathfrak{g}^2)\eta^{-1}h^{2}\nonumber\\+&\int_0^t\widetilde{t}\|\partial_t\rho\|^2\mathrm{~d}\widetilde{t}+\int_0^t\widetilde{t}\eta^{-1} h^{2}(\|\partial_{tt}c\|^2+\|\mathcal{K}(t,\bullet)\|^2+\eta^{-1}L_\mathfrak{g}^2a(\partial_tc,\partial_tc))\mathrm{~d}\widetilde{t}\nonumber\\+&L_\mathfrak{g}^2\int_0^t\widetilde{t}(\|\rho\|^2+\|\theta\|^2)\mathrm{~d}\widetilde{t}+t(\partial_tc+\mathscr{G}_c(t,\bullet),(1-Q)\theta).
\end{align}
Observe that
\begin{align*}
    \int_0^t \widetilde{t}\|\partial_t \rho\|^2\mathrm{~d}\widetilde{t}\lesssim& \eta^{-4}h^{2(1+\sigma)}t ,\;\;\;
    L_\mathfrak{g}^2\int_0^t\widetilde{t}\|\rho\|^2\mathrm{~d}\widetilde{t}\lesssim \eta^{-4}h^{2(1+\sigma)} L_\mathfrak{g}^2t,\;\;\text{and}\\
    \int_0^t\widetilde{t}\eta^{-1} h^{2}(\|\partial_{tt}c\|^2+\|\mathcal{K}(t,\bullet)\|^2&+\eta^{-1}L_\mathfrak{g}^2a(\partial_tc ,\partial_tc))\mathrm{~d}\widetilde{t}\lesssim \eta^{-1}h^{2}(1+\|\mathcal{K}\|_{L^2(0,T;L^2(\Omega))}^2+\eta^{-1}L_\mathfrak{g}^2)t,
\end{align*}
obtained from~\eqref{ref:part_r+r} and~\eqref{ref:bddd}. Cauchy inequality, the bound $\|\theta-Q\theta\|_{H^{r}(\mathcal{T})}\lesssim\eta^{-1/2}h^{1-r}a_h(\theta,\theta)^{1/2}$ with $r=0,$ Young's inequality with $\|\partial_tc\|^2\lesssim 1$ from Theorem~\ref{thrm:imp_regul}, and $\|c\|^2\lesssim\|c\|_{V}^2=\eta^{-1}a(c,c)\lesssim \eta^{-1}$ from~\eqref{ineq:part_tcbd} lead to
\begin{align*}
    t(\partial_tc+\mathscr{G}_c(t,\bullet),(1-Q)\theta)\lesssim t(1+\eta^{-1}L_\mathfrak{g}^2)\eta^{-1}h^{2}+\frac{1}{2}ta_h(\theta,\theta). 
\end{align*}
Observe that~\eqref{ref:CGI_1} reads 
\begin{align*}
L_\mathfrak{g}^2\int_0^t\widetilde{t}\|\theta\|^2\mathrm{~d}\widetilde{t}\lesssim L_\mathfrak{g}^2 t^2\big((1+L_\mathfrak{g}^2)\eta^{-1}h^{2}+\eta^{-4}h^{2(1+\sigma)}(T+L_\mathfrak{g})\big)T.
\end{align*}
A substitution of all these bounds in~\eqref{ref:Main_St2}, multiply throughout by $t^{-1},$ and   $1+\widetilde{t}\leq 1+T$ give
\begin{align*}
t^{-1}\int_0^t\widetilde{t}\|\partial_t\theta\|^2\mathrm{~d}\widetilde{t}+a_h(\theta,\theta)\lesssim t^{-1}\int_0^t a_h(\theta,\theta)\mathrm{~d}\widetilde{t}+H(\eta,h,T).
\end{align*}
Here, 
\begin{align*}
   H(\eta,h,T)= & (1+\eta^{-1}L_\mathfrak{g}^2)\eta^{-1}h^{2}+\eta^{-4}h^{2(1+\sigma)}  + (1+\|\mathcal{K}\|_{L^2(0,T;L^2(\Omega))}^2+\eta^{-1}L_\mathfrak{g}^2)\eta^{-1}h^{2}\\ +& L_\mathfrak{g}^2\big(\eta^{-4}h^{2(1+\sigma)} +  T^2\big((1+L_\mathfrak{g}^2)\eta^{-1}h^{2}+\eta^{-4}h^{2(1+\sigma)}(T+L_\mathfrak{g})\big)\big)  +(1+\eta^{-1}L_\mathfrak{g}^2)\eta^{-1}h^{2}.
\end{align*}
This can be controlled by a constant times $\eta^{-4}h^{2}$ with the boundedness of $\eta$ and $t \leq T$ in the last step. An application of Gronwall's inequality (see Theorem~\ref{ref:GI}) reveals $a_h(\theta,\theta)\lesssim \eta^{-4}h^{2}T.$ This and~\hyperlink{HCb}{\textbf{(H.C)(b)}} give  $\|\theta\|_h\lesssim \eta^{-5/2}h^{}.$ 
 \begin{remark}[If $f(t,\bullet)$ is smooth]
    If the source term $f(t,\bullet)\in C(\widebar\Omega)\subset L^2(\Omega)$ , the smoother operator is set as $Q=\mathrm{id}.$ Thus, the key identity in Lemma~\textnormal{\ref{ref:KI_lemma}} modifies to 
    \begin{align} \label{ref:ModKI_lemma}
        (\partial_t \theta,v_h)+a_h(\theta,v_h)=-(\partial_t \rho,v_h)-(\mathscr{G}_c(t,\bullet)-\mathscr{G}_{c_h}(t,\bullet),v_h).
    \end{align}
    Similar arguments in Theorem~\textnormal{\ref{thrm:Rhc-ch}}$\mathrm{(a)}$ \textnormal{(}resp. Theorem~\textnormal{\ref{thrm:Rhc-ch}}$\mathrm{(b)}$\textnormal{)} work for a smooth $f(t,\bullet)$  using~\eqref{ref:ModKI_lemma} to obtain  $\|R_hc-c_h\|\lesssim \eta^{-2}h^{1+\sigma}$ \textnormal{(}resp. $\|R_hc-c_h\|_h\lesssim\eta^{-5/2}h^{1+\sigma}$\textnormal{)}.
\end{remark}

\emph{Proof of Theorem~\ref{thrm:SDEA}(a).} The use of triangle inequality leads to
\begin{align*}
     \|c(t,\bullet)-c_h(t,\bullet)\|\leq \|c(t,\bullet)-R_hc(t,\bullet)\|+\|R_hc(t,\bullet)-c_h(t,\bullet)\|.
 \end{align*}
This gives
\begin{align*}
    \|c(t,\bullet)-c_h(t,\bullet)\|\lesssim h^{1+\sigma} \|c\|_{H^{1+\sigma}(\Omega)}+\eta^{-2}h
    \lesssim  \eta^{-2}h^{}(\eta^2 h^\sigma\|c\|_{H^{1+\sigma}(\Omega)}+1),
\end{align*}
where Corollary~\ref{cor:R_h}(b) with $s=1-\sigma, r=0$ and Theorem~\ref{thrm:Rhc-ch}(a) are used. This and the elliptic regularity (see Theorem~\ref{SCR:Ell_reg}) follow that $\|c(t,\bullet)-c_h(t,\bullet)\|\lesssim\eta^{-2}h^{}.$

\emph{Proof of Theorem~\ref{thrm:SDEA}(b).}  Triangle inequality gives
 \begin{align*}
     \|c(t,\bullet)-c_h(t,\bullet)\|_h\leq \|c(t,\bullet)-R_hc(t,\bullet)\|_h+\|R_hc(t,\bullet)-c_h(t,\bullet)\|_h.
 \end{align*}
The use of Corollary~\ref{cor:R_h}(a) with $s=1-\sigma$ and Theorem~\ref{thrm:Rhc-ch}(b) lead to 
\begin{align*}
    \|c(t,\bullet)-c_h(t,\bullet)\|_h\lesssim h^\sigma \|c\|_{H^{1+\sigma}(\Omega)}+\eta^{-5/2}h^{}
    \lesssim  \eta^{-5/2}h^{\sigma}(\eta^{5/2}\|c\|_{H^{1+\sigma}(\Omega)}+h^{1-\sigma}).
\end{align*}
This and the elliptic regularity (see Theorem~\ref{SCR:Ell_reg}) follow that $\|c(t,\bullet)-c_h(t,\bullet)\|_h\lesssim\eta^{-5/2}h^{\sigma}.$ 
\begin{remark}[Semidiscrete error estimates for a smooth $f(t,\bullet)$]
    For a smooth $f(t,\bullet),$ we obtain $\|c(t,\bullet)-c_h(t,\bullet)\|\lesssim\eta^{-2}h^{1+\sigma},$ and $\|c(t,\bullet)-c_h(t,\bullet)\|_h\lesssim\eta^{-5/2}h^{\sigma}.$
\end{remark}

\section{Fully discrete error analysis} \label{sec:FDEA}
This section presents a priori error estimates for the backward Euler fully discrete scheme.
The error $e^n=c(t_n,\bullet)-c_h^n$ is defined as 
 \begin{align} \label{eqn:error_split_FDS}
     c(t_n,\bullet)-c_h^n:=\rho^n+\theta^n+\chi^n, 
 \end{align}
  where $\rho^n=c(t_n,\bullet)-R_hc(t_n),\; \theta^n=R_hc(t_n)-c_h(t_n), \;\text{and}\;\chi^n=c_h(t_n)-c_h^n .$ The estimates for $\rho^n$ and $\theta^n$ are  established in  Corollary~\ref{cor:R_h} and Theorem~\ref{thrm:Rhc-ch}. This section focusses on deriving  estimates for $\chi^n.$

 \begin{theorem}[Estimates for $\chi^m$] \label{thrm:chi}Suppose $c_h(t_m,\bullet)$ and $c_h^m$ solve~\eqref{eqn:SDS} and~\eqref{eqn:FDS}  for $0\leq m\leq N,$ respectively. For sufficiently small $\tau<1/(2L_\mathfrak{g}+1)$ and $0< m\leq N\;(0<t_m\leq  T)$, the following error estimates hold
 \begin{enumerate}
 \renewcommand{\labelenumi}{\rm{(\alph{enumi})}}
     \item $\|c_h(t_m,\bullet)-c_h^m\|\lesssim \tau ,$ \; and 
     \item $\|c_h(t_m,\bullet)-c_h^m\|_h\lesssim\eta^{-1/2}\tau.$
 \end{enumerate}    
 \end{theorem}
\emph{Proof of Theorem~\ref{thrm:chi}(a).} Let $1\leq n\leq m$ and subtract~\eqref{eqn:FDS} from~\eqref{eqn:SDS} with $\chi^0=0$ for all $v_h\in V_h.$ This arrives at
\begin{align} \label{ref:keyid_6} 
(\delta_\tau\chi^n,v_h)+a_h(\chi^n,v_h)+(\mathscr{G}_{c_h}(t_n,\bullet)-\mathscr{G}_{c_h^n}(t_n,\bullet),v_h)=(\delta_\tau c_h-\partial_t c_h,v_h)+\langle f-f^n,Qv_h\rangle.
\end{align}
Set $v_h=\chi^n$ in the above displayed equation, apply Cauchy inequality and the bound $\langle f-f^n,Qv_h\rangle \lesssim \|f-f^n\|_{H^{-s}(\Omega)}\|v_h\|_h$ from $\|Qv_h\|_{H^{s}_0(\Omega)}\lesssim \|v_h\|_h$ in Remark~\ref{rem:Qv_h} to get
\begin{align*}
    (\delta_\tau\chi^n,\chi^n)+a_h(\chi^n,\chi^n)\lesssim L_\mathfrak{g}\|\chi^n\|^2+\|\delta_\tau c_h(t_n,\bullet)-\partial_t c_h(t_n,\bullet)\|\|\chi^n\|+\|f-f^n\|_{H^{-s}(\Omega)}\|\chi^n\|_h.
\end{align*} 
AM--GM inequality and Young's inequality with $\epsilon>0$ applied to  RHS of the above displayed inequality, plus the hypothesis~\hyperlink{HCb}{\textbf{(H.C)(b)}} and the identity $(\delta_\tau\chi^n,\chi^n)=\frac{1}{2}(\delta_\tau\|\chi^n\|^2+\tau\|\delta_\tau \chi^n\|^2)$  for $n\geq 1$ lead to
\begin{multline}\label{ref:key_FDSpr_a}
    \frac{1}{2}(\delta_\tau\|\chi^n\|^2+\tau\|\delta_\tau \chi^n\|^2)+\Big(\beta \eta -\frac{\epsilon}{2}\Big)\|\chi^n\|_h^2\lesssim \Big(L_\mathfrak{g}+\frac{1}{2}\Big)\|\chi^n\|^2\\+\frac{1}{2}\|\delta_\tau c_h(t_n,\bullet)-\partial_t c_h(t_n,\bullet)\|^2+\frac{1}{2\epsilon}\|f-f^n\|^2_{H^{-s}(\Omega)}.
\end{multline}
 A Taylor formula with integral form of the error and Fubini's theorem give
\begin{align*}
    \|\delta_\tau c_h(t_n,\bullet)-\partial_t c_h(t_n,\bullet)\|^2\leq &\int_\Omega\Bigg(\int_{t_{n-1}}^{t_n}\partial_{tt}c_h(\widetilde{t},\bullet)\mathrm{~d}\widetilde{t}\Bigg)^2\mathrm{~d}\boldsymbol{x}\\
    \leq &\tau \int_\Omega\int_{t_{n-1}}^{t_n}|\partial_{tt}c_h(\widetilde{t},\bullet)|^2\mathrm{~d}\widetilde{t}\mathrm{~d}\boldsymbol{x}\\
    \leq &  \tau\int_{t_{n-1}}^{t_n}\|\partial_{tt}c_h(\widetilde{t},\bullet)\|^2\mathrm{~d}\widetilde{t} \;\;\;\;\;\;\; \text{for}\;\; n\geq 1.
\end{align*}
Integrate~\eqref{ref:key_FDSpr_a} over $(t_{n-1}, t_n)$ and  sum over $1 \leq n \leq m.$  The nonnegativeness of $\tau\|\delta_\tau \chi^n\|^2$ with a sufficiently small choice of $\epsilon$ leads to
\begin{multline*} 
    \|\chi^m\|^2+2\eta \int_{0}^{t_m}\|\chi^n\|_h^2\mathrm{~d}\widetilde{t}\lesssim (2L_\mathfrak{g}+1)\sum_{n=1}^m\tau\|\chi^n\|^2\\+ \tau^2\int_0^{t_m}\|\partial_{tt}c_h(\widetilde{t},\bullet)\|^2\mathrm{~d}\widetilde{t}
    +\sum_{n=1}^m\int_{t_{n-1}}^{t_n}\|f-f^n\|^2_{H^{-s}(\Omega)}\mathrm{~d}\widetilde{t}.
\end{multline*}
The use of stability estimate $\int_0^t\|\partial_{tt}c_h(\widetilde{t},\bullet)\|^2\mathrm{~d}\widetilde{t}\leq \mathrm{C_{s}}$ from Theorem~\ref{thrm:St_SD} and~\eqref{ineq:f^n-f2}  leads to
\begin{align*}
   [1-(2L_\mathfrak{g}+1)\tau]\|\chi^m\|^2\lesssim  (2L_\mathfrak{g}+1)\sum_{n=1}^{m-1}\tau\|\chi^n\|^2+\tau^2(\mathrm{C_{s}}+\mathrm{C}_f\|f\|^2_{H^1(0,T;H^{-s}(\Omega))}).
\end{align*}
Choose $\tau <1/(2L_\mathfrak{g}+1).$  An application of discrete Gronwall's inequality (see Theorem~\ref{ref:DGI}) to the last displayed inequality gives
\begin{align*}
    \|\chi^m\|^2\lesssim(\mathrm{C_{s}}+\mathrm{C}_f\|f\|^2_{H^1(0,T;H^{-s}(\Omega))}) \tau^2\exp((2L_\mathfrak{g}+1)t_{m-1}).
\end{align*}
The use of $t_{m-1}\leq t_m\leq T$ reveals $\|\chi^m\|^2\lesssim(\mathrm{C_{s}}+\mathrm{C}_f\|f\|^2_{H^1(0,T;H^{-s}(\Omega))})\tau^2 \exp((2L_\mathfrak{g}+1)T).$
Thus, $\|c_h(t_m,\bullet)-c_h^m\|\lesssim \tau.$ 

\emph{Proof of Theorem~\ref{thrm:chi}(b).} Set $v_h=t_n\delta_\tau\chi^n$ in~\eqref{ref:keyid_6} to get
\begin{multline} \label{ref:keyid_6b}
t_n\|\delta_\tau\chi^n\|^2+a_h(\chi^n,t_n\delta_\tau\chi^n)\lesssim t_n(L_\mathfrak{g}\|\chi^n\|\|\delta_\tau\chi^n\|+\\\|\delta_\tau c_h(t_n,\bullet)-\partial_t c_h(t_n,\bullet)\|\|\delta_\tau\chi^n\|+ \|f-f^n\|_{H^{-s}(\Omega)}\|\delta_\tau\chi^n\|_h), 
\end{multline}
with Cauchy inequality  and bound  $\langle f-f^n,Q\delta_\tau\chi^n\rangle \lesssim \|f-f^n\|_{H^{-s}(\Omega)}\|\delta_\tau\chi^n\|_h$ from $\|Qv_h\|_{H^{s}_0(\Omega)}\lesssim \|v_h\|_h$ in Remark~\ref{rem:Qv_h}. Observe that 
\begin{align*}
    a_h(\chi^n,t_n\delta_\tau\chi^n)=\frac{1}{2}\delta_\tau(t_na_h(\chi^n,\chi^n))-\frac{1}{2}a_h(\chi^{n-1},\chi^{n-1})+\frac{1}{2}t_n\tau a_h(\delta_\tau\chi^n,\delta_\tau\chi^n).
\end{align*}
This in~\eqref{ref:keyid_6b} with an AM--GM  inequality and Young's inequality with $\epsilon >0$ to the RHS of~\eqref{ref:keyid_6b}, and  hypothesis~\hyperlink{HCb}{\textbf{(H.C)(b)}} lead to
\begin{multline} \label{ref:keyid6b}
    t_n\|\delta_\tau\chi^n\|^2+\frac{1}{2}\delta_\tau(t_na_h(\chi^n,\chi^n))+\frac{t_n}{2}(\beta \eta\tau-\epsilon) \|\delta_\tau\chi^n\|_h^2\lesssim \frac{t_n}{2}L_\mathfrak{g}^2\|\chi^n\|^2\\+\frac{t_n}{2}\|\delta_\tau c_h(t_n,\bullet)-\partial_t c_h(t_n,\bullet)\|^2+t_n\|\delta_\tau\chi^n\|^2+\frac{t_n}{2\epsilon}\|f-f^n\|_{H^{-s}(\Omega)}^2+\frac{1}{2}a_h(\chi^{n-1},\chi^{n-1}).
\end{multline}
A Taylor's formula with an integral form of the error and Fubini's theorem give 
\begin{align*}
    t_n\|\delta_\tau c_h(t_n,\bullet)-\partial_t c_h(t_n,\bullet)\|^2\leq \tau t_n\int_{t_{n-1}}^{t_n}\|\partial_{tt}c_h(\widetilde{t},\bullet)\|^2\mathrm{~d}\widetilde{t}\;\;\; \text{for}\; n\geq 1.
\end{align*}
Note that $L_\mathfrak{g}^2 t_n\|\chi^n\|^2\lesssim (\mathrm{C_{s}}+\mathrm{C}_f\|f\|^2_{H^1(0,T;H^{-s}(\Omega))})\tau^2L_\mathfrak{g}^2t_n\exp\big((2L_\mathfrak{g}+1)T\big).$ The nonnegativeness of  $\|\delta_\tau \chi^n\|_h^2$ in~\eqref{ref:keyid6b} with a sufficiently small choice of $\epsilon$ leads to
\begin{multline*}
  \delta_\tau(t_na_h(\chi^n,\chi^n)) \lesssim (\mathrm{C_{s}}+\mathrm{C}_f\|f\|^2_{H^1(0,T;H^{-s}(\Omega))})\tau^2L_\mathfrak{g}^2t_n\exp\big((2L_\mathfrak{g}+1)T\big)\\+\tau t_n\int_{t_{n-1}}^{t_n}\|\partial_{tt}c_h(\widetilde{t},\bullet)\|^2\mathrm{~d}\widetilde{t}+ t_n\|f-f^n\|_{H^{-s}(\Omega)}^2+a_h(\chi^{n-1},\chi^{n-1}).
\end{multline*}
Integrate the last displayed inequality over $(t_{n-1}, t_n)$ and  sum over $1 \leq n \leq m$  to get
\begin{multline*}
    t_ma_h(\chi^m,\chi^m)\lesssim (\mathrm{C_{s}}+\mathrm{C}_f\|f\|^2_{H^1(0,T;H^{-s}(\Omega))})\tau^2 L_\mathfrak{g}^2\exp\big((2L_\mathfrak{g}+1)T\big)\sum_{n=1}^m\int_{t_{n-1}}^{t_n} t_n\mathrm{~d}t\\+\tau^2t_m\int_0^{t_m}\|\partial_{tt}c_h(\widetilde{t},\bullet)\|^2\mathrm{~d}\widetilde{t}+t_m\sum_{n=1}^m\int_{t_{n-1}}^{t_n}\|f-f^n\|_{H^{-s}(\Omega)}^2\mathrm{~d}t+\tau \sum_{n=1}^{m-1}a_h(\chi^n,\chi^n).
\end{multline*}
Observe that $\sum_{n=1}^m\int_{t_{n-1}}^{t_n}t_n\mathrm{~d}t =\sum_{n=1}^m\tau t_n \leq \int_{t_1}^{t_{m+1}}t\mathrm{~d}t=\frac{1}{2}(t_m^2+2t_{m}\tau).$ This,    $\int_0^t\|\partial_{tt}c_h(\widetilde{t},\bullet)\|^2\mathrm{~d}\widetilde{t}\leq \mathrm{C_{s}}$ from Theorem~\ref{thrm:St_SD}, and~\eqref{ineq:f^n-f2} in the above displayed inequality with a multiplication by $t_m^{-1}$  lead to 
\begin{multline*}
    a_h(\chi^m,\chi^m)\lesssim (\mathrm{C_{s}}+\mathrm{C}_f\|f\|^2_{H^1(0,T;H^{-s}(\Omega))})\Big(\frac{1}{2}L_\mathfrak{g}^2\exp\big((2L_\mathfrak{g}+1)T\big)(t_m+2\tau)+1\Big)\tau^2+ t_m^{-1}\tau\sum_{n=1}^{m-1}a_h(\chi^n,\chi^n). 
\end{multline*}
Discrete Gronwall's inequality (see Theorem~\ref{ref:DGI}) applied to the above displayed inequality  leads to
\begin{align*}
    a_h(\chi^m,\chi^m)\lesssim \mathrm{C_{gw}}\tau^2 \exp\Bigg(\sum_{n=1}^{m-1} t_m^{-1}\tau \Bigg)
    = \mathrm{C_{gw}}\tau^2 \exp\big(t_m^{-1}t_{m-1}\big),
\end{align*}
where $\mathrm{C_{gw}}=(\mathrm{C_{s}}+\mathrm{C}_f\|f\|^2_{H^1(0,T;H^{-s}(\Omega))})(\frac{1}{2}L_\mathfrak{g}^2\exp\big((2L_\mathfrak{g}+1)T\big)(t_m+2\tau)+1).$ The use of $t_{m-1}/t_m\leq 1$ gives $a_h(\chi^m,\chi^m)\lesssim \mathrm{C_{gw}}\tau^2 \exp\big(1\big).$ The coercivity of $a_h(\bullet,\bullet)$ from~\hyperlink{HCb}{\textbf{(H.C)(b)}} leads to  $\|\chi^m\|_h^2\lesssim \beta^{-1}\eta^{-1} \mathrm{C_{gw}}\tau^2 \exp\big(1\big).$ Thus, $\|c_h(t_m,\bullet)-c_h^m\|_h\lesssim\eta^{-1/2}\tau.$ 
\begin{remark}[If $f(t,\bullet)$ is smooth]
    Similar proof of Theorem~\textnormal{\ref{thrm:Rhc-ch}}$\mathrm{(a)}$ \textnormal{(}resp. Theorem~\textnormal{\ref{thrm:Rhc-ch}}$\mathrm{(b)}$\textnormal{)} works with $Q=\mathrm{id},\|\bullet\|\leq\|\bullet\|_h,$ and $s=0$ in Lemma~\textnormal{\ref{lem:f^n}}  to obtain the same estimates as above, $\|c_h(t_m,\bullet)-c_h^m\|\lesssim \tau$ \textnormal{(}resp. $\|c_h(t_m,\bullet)-c_h^m\|_h\lesssim\eta^{-1/2}\tau$\textnormal{)}.
\end{remark}

\emph{Proof of Theorem~\ref{thrm:FDEA}(a).} The use of triangle inequality leads to
\begin{align*}
     \|c(t_n,\bullet)-c_h^n\|\leq \|c(t_n,\bullet)-c_h(t_n,\bullet)\|+\|c_h(t_n,\bullet)-c_h^n\|.
 \end{align*}
This gives $\|c(t_n,\bullet)-c_h^n\|\lesssim \eta^{-2}h^{}+\tau ,$
where Theorem~\ref{thrm:SDEA}(a) and Theorem~\ref{thrm:chi}(a) are used. 

\emph{Proof of Theorem~\ref{thrm:FDEA}(b).}  Triangle inequality,   Theorem~\ref{thrm:SDEA}(b), and Theorem~\ref{thrm:chi}(b) lead to 
\begin{align*}
    \|c(t_n,\bullet)-c_h(t,\bullet)\|_h\lesssim \eta^{-5/2}h^{\sigma}+\eta^{-1/2}\tau.
\end{align*}
\begin{remark}[Fully discrete error estimates for a smooth $f(t,\bullet)$]
    For a smooth $f(t,\bullet),$ we obtain $\|c(t_n,\bullet)-c_h^n\|\lesssim \eta^{-2}h^{1+\sigma}+\tau ,$ and $\|c(t_n,\bullet)-c_h(t,\bullet)\|_h\lesssim \eta^{-5/2}h^{\sigma}+\eta^{-1/2}\tau.$
\end{remark}

\section{Lowest--Order FE Schemes} \label{sec:LOFE}
This section instantiates the abstract framework discussed earlier in previous sections to two lowest--order FE schemes: CRFEM and dGFEM. The discrete space and bilinear forms (resp. mesh--dependent $h-$norm) associated with each FEMs are explicitly discussed in Section~\ref{subsec:Examples} (resp. Section~\ref{subsec:hnorm}). Section~\ref{subsec:AuxR} shows some discrete norm equivalences and trace inequalities  used for the verification. Verifications of the hypotheses imposed in the abstract analysis are carried out separately for CR and dG schemes in Section~\ref{subsec:VerH}.
\subsection{Examples} \label{subsec:Examples}
\begin{enumerate} [label= (E.\arabic*), ref= (E.\arabic*), left=1em]
    \item \label{ex:E1} For CRFEM, set $V_h:=S$ with the norm defined as $\|\bullet\|_\mathrm{CR}:=\|\bullet\|_{\rm pw}.$ The bilinear form $a_h(\bullet,\bullet):=\eta a_{\rm pw}(\bullet,\bullet)$ is defined for all $v_{\mathrm{CR}},w_{\mathrm{CR}}\in V_h$ by 
    \begin{align*}
        a_{\rm pw}(v_{\mathrm{CR}},w_{\mathrm{CR}}):= \sum_{K\in \mathcal{T}}\int_K\nabla v_{\mathrm{CR}} \cdot \nabla w_{\mathrm{CR}}\mathrm{~d}\boldsymbol{x}.
    \end{align*}
    \item \label{ex:E2} For dGFEM, set $V_h=P_1(\mathcal{T}).$ The bilinear form $a_h(\bullet,\bullet):=a_{\mathrm{dG}}(\bullet,\bullet)$ is defined by 
    \begin{align*}
        a_{\mathrm{dG}}(v,w):=\eta a_\mathrm{pw}(v,w)+\eta b_h(v,w)+\eta p_h(v,w) ,\;\;\; \text{for all}\; v,w \in V_h,
    \end{align*}
    where $ b_h(v,w):=-\mathcal{J}_\mathrm{G}(w,v)-\mathcal{J}_\mathrm{G}(v,w),\;\;\text{and} \;\; p_h(v,w):=p_\mathrm{dG}(v,w)$ with
    \begin{align*}
        \mathcal{J}_\mathrm{G}(v,w):=\sum_{E \in \mathcal{E}}\int_E [w]_E \langle \nabla_\mathrm{pw}v\rangle_E\cdot \nu_E\mathrm{~d}s, \;\; \text{and} \;\; p_{\mathrm{dG}}(v,w) :=\sum_{E \in \mathcal{E}}\int_E \frac{\gamma_\mathrm{IP}}{h_E}[v]_E[w]_E\mathrm{~d}s
    \end{align*}
where   $\gamma_\mathrm{IP} >0$ is a penalty parameter. The associated dG norm (equivalent to $\|\bullet\|_h$ norm) for all $v+v_1\in V+P_1(\mathcal{T})$  is defined by 
\begin{align*}
\|v+v_1\|_\mathrm{dG}:=(\|v+v_1\|_\mathrm{pw}^2+p_\mathrm{dG}(v+v_1,v+v_1))^{1/2}.
\end{align*}
\end{enumerate}
The following summarizes the above two lowest--order schemes with their notations in Table~\ref{tab:Notation}.

\begin{table}[h!]
\centering
\small
\caption{\textbf{Two lowest--order discrete schemes with some notations}} 
\vspace{-3pt}
\label{tab:Notation}
\renewcommand{\arraystretch}{1.1}
\newcolumntype{C}{>{\centering\arraybackslash}m{2.5cm}}
\resizebox{0.6\textwidth}{!}{%
\begin{tabular}{|C|C|>{\centering\arraybackslash}p{2.5cm}|}
\hline
\multirow{2}{*}{\parbox{2cm}{\centering \textbf{Notations}}} &
\multicolumn{2}{c|}{\textbf{Finite element methods}} \\ \cline{2-3}
& CRFEM  &
dGFEM \\
\hline
$V_h$ & $S$ & $P_1(\mathcal{T})$ \\
\hline
$a_h$ & $\eta  a_\mathrm{pw}$ & $a_\mathrm{dG}$ \\
\hline
$b_h$ & $0$ & $b_h$ \\ \hline
$p_h$ & $0$ & $p_\mathrm{dG}$ \\
\hline
$I_h:S\to V_h$ & $\mathrm{id}$ & $\mathrm{id}$ \\
\hline
\end{tabular}%
}
\end{table}

\subsection{Abstract discrete $h$--norm} \label{subsec:hnorm}
 Define the abstract discrete norm for all $v_\mathrm{pw}\in H^1(\mathcal{T})$ by $\|\bullet\|_h:=\|\bullet\|_\mathrm{dG}.$ Thus, for $v\in V,v_1 \in P_1(\mathcal{T}),$ and for such $v_\mathrm{pw}= v+v_1 \in H^1(\mathcal{T}),$ we have 
\begin{align} \label{ineq:hnorm}
    \|v_\mathrm{pw}\|_h:=\|v_\mathrm{pw}\|_\mathrm{dG}=(\|v_\mathrm{pw}\|_\mathrm{pw}^2+p_\mathrm{dG}(v_\mathrm{pw},v_\mathrm{pw}))^{1/2}.
\end{align}
\subsection{Some auxiliary results} \label{subsec:AuxR}
\begin{lemma}[Discrete norm equivalence]
    The norm defined in~\eqref{ineq:hnorm} satisfies
    \begin{align*}
        \mathrm{(a)}\;\|\bullet\|_h=\|\bullet\|_\mathrm{CR}\;\; \text{on}\; V+S,\;\;\;\;\; \text{and}\;\;\;\;\;\mathrm{(b)}\;\|\bullet\|_h\approx\|\bullet\|_\mathrm{dG}\;\; \text{on}\; V+P_1(\mathcal{T}).
    \end{align*}
\end{lemma}
\begin{lemma}[Trace inequality~\cite{Ern2004TheoryAP}] \label{lem:Trace} 
     There exists $\mathrm{C_{tr}}>0$ such that for all $K \in \mathcal{T}$ and $E \subset \partial K,$
    \begin{enumerate}
    \renewcommand{\labelenumi}{\rm{(\alph{enumi})}}
        \item $\|\zeta\|_{L^2(E)}\leq\mathrm{C_{tr}}h_K^{-1/2}\|\zeta\|_{L^2(K)}$ for all $\zeta \in P_r(K),$ \;and
        \item $\|\zeta\|_{L^2(E)}\leq\mathrm{C_{tr}}(h_K^{s-1/2}\|\zeta\|_{H^s(K)}+h_K^{-1/2}\|\zeta\|_{L^2(K)})$ for all $\zeta \in H^s(K)$ with $s >1/2.$
    \end{enumerate}
\end{lemma}

\subsection{Verification of Hypotheses} \label{subsec:VerH}
The following are the verifications of hypotheses~\hyperlink{HA}{\textnormal{\textbf{(H.A)}}}--\hyperlink{HE}{\textnormal{\textbf{(H.E)}}} and~\hyperlink{hyp:H_1}{(H.1)}--\hyperlink{hyp:H_5}{(H.5)} on norms, bilinear forms $a_h(\bullet,\bullet),a_\mathrm{pw}(\bullet,\bullet),b_h(\bullet,\bullet),$ and $p_h(\bullet,\bullet),$ with a property of the interpolation operator $I_\mathrm{CR}$ and transfer operator $I_h,$ for all $v,w\in V,v_h,w_h \in V_h,v_\mathrm{CR},w_\mathrm{CR}\in S,$ and $v_1,w_1\in P_1(\mathcal{T}).$
\subsubsection{CRFEM} \label{subsubsec:CR}
\emph{Verification of~\hyperlink{HA}{\textnormal{\textbf{(H.A)}}}.} Since CRFEM is free of edge based jump--average and penalty contributions,~\hyperlink{HA}{\textbf{(H.A)}} holds trivially. 

\emph{Verification of~\hyperlink{HB}{\textnormal{\textbf{(H.B)}}}.} Hypotheses~\hyperlink{HB}{\textnormal{\textbf{(H.B)(a)}}} and~\hyperlink{HB}{\textnormal{\textbf{(H.B)(b)}}} hold true since there is no penalty contribution. 

\emph{Verification of~\hyperlink{HC}{\textnormal{\textbf{(H.C)}}}.} For~\hyperlink{HC}{\textnormal{\textbf{(H.C)(a)}}}, the definition of $a_h(\bullet,\bullet)$ with $b_h(\bullet,\bullet)=0=p_h(\bullet,\bullet),$ Cauchy inequality, and its discrete version yield 
\begin{multline} \label{ineq:ahHC}
a_h(v_\mathrm{CR},w_\mathrm{CR})\leq\eta\sum_{K \in \mathcal{T}}\|\nabla v_\mathrm{CR}\|_{L^2(K)}\|\nabla w_\mathrm{CR}\|_{L^2(K)} \leq\\\eta \Big(\sum_{K\in \mathcal{T}}\|\nabla v_\mathrm{CR}\|^2_{L^2(K)}\Big)^{1/2}\Big(\sum_{K\in \mathcal{T}}\|\nabla w_\mathrm{CR}\|^2_{L^2(K)}\Big)^{1/2}= \eta \|v_\mathrm{CR}\|_h\|w_\mathrm{CR}\|_h ,  
\end{multline}
with $\|\bullet\|_\mathrm{pw}= \|\bullet\|_h$ from~\hyperlink{HB}{\textnormal{\textbf{(H.B)(a)}}} in the last step and $M=\eta$. For~\hyperlink{HC}{\textnormal{\textbf{(H.C)(b)}}}, $a_h(v_\mathrm{CR},v_\mathrm{CR})=\eta \|v_\mathrm{CR}\|_h^2$ as above with $\beta=1.$

\emph{Verification of~\hyperlink{HD}{\textnormal{\textbf{(H.D)}}}.} This holds true for any $\Lambda_\mathrm{CR}\geq 0$ since $(1-I_\mathrm{CR})v_\mathrm{CR}=0.$

\emph{Verification of~\hyperlink{HE}{\textnormal{\textbf{(H.E)}}}.} Clearly $I_h=\mathrm{id}$ and $(1-I_h)v_\mathrm{CR}=0.$ Thus,~\hyperlink{HE}{\textnormal{\textbf{(H.E)}}} holds for any $\Lambda_h \geq 0.$ 
 
\emph{Verification of~\hyperlink{hyp:H_1}{\textnormal{(H.1)}}.} For $v_h=v_\mathrm{CR},w_h=w_\mathrm{CR} \in S,$ a  Cauchy inequality and its discrete version lead to
\begin{multline} 
    a_\mathrm{pw}(v_\mathrm{CR},w_\mathrm{CR})\leq \sum_{K \in \mathcal{T}}\|\nabla v_\mathrm{CR}\|_{L^2(K)}\|\nabla w_\mathrm{CR}\|_{L^2(K)} \leq\\ \Big(\sum_{K\in \mathcal{T}}\|\nabla v_\mathrm{CR}\|^2_{L^2(K)}\Big)^{1/2}\Big(\sum_{K\in \mathcal{T}}\|\nabla w_\mathrm{CR}\|^2_{L^2(K)}\Big)^{1/2}= \|v_\mathrm{CR}\|_\mathrm{pw}\|w_\mathrm{CR}\|_\mathrm{pw},
\end{multline}
with $\mathrm{M}_a=1.$

\emph{Verification of~\hyperlink{hyp:H_2}{\textnormal{(H.2)}}.} Since there is no edge based jump--average contribution, $b_h(\bullet,\bullet)=0.$ Therefore,~\hyperlink{hyp:H_2}{\textnormal{(H.2)}} holds for any $\mathrm{M}_b\geq 0. $

\emph{Verification of~\hyperlink{hyp:H_3}{\textnormal{(H.3)}}.} There is no edge based jump--average contribution as in~\hyperlink{hyp:H_2}{\textnormal{(H.2)}},  thus $b_h(\bullet,\bullet)=0.$

\emph{Verification of~\hyperlink{hyp:H_4}{\textnormal{(H.4)}}.} There is no penalty contribution, $p_h(\bullet,\bullet)=0.$ Thus,~\hyperlink{hyp:H_4}{\textnormal{(H.4)}} holds for any $\Lambda_c\geq 0. $

\emph{Verification of~\hyperlink{hyp:H_5}{\textnormal{(H.5)}}.} LHS is reduced to $0$  since $b_h(\bullet,\bullet)=0$ and $(1-I_\mathrm{CR})w_\mathrm{CR}=0.$ Thus,~\hyperlink{hyp:H_5}{\textnormal{(H.5)}} holds for any $\Lambda_{\rm dc}\geq 0.$


\subsubsection{dGFEM} \label{subsubsec:dG}
\emph{Verification of~\hyperlink{HA}{\textnormal{\textbf{(H.A)}}}.} For $v,w\in V,$ $[v]_E=0=[w]_E$ on an interior edge $E.$ This vanishes $b_h(\bullet,\bullet)$ and $p_h(\bullet,\bullet)$ on $V \times V.$

\emph{Verification of~\hyperlink{HA}{\textnormal{\textbf{(H.B)}}}.} The same works for~\hyperlink{HB}{\textnormal{\textbf{(H.B)(a)}}} as in Section~\ref{subsubsec:CR}. Hypothesis~\hyperlink{HB}{\textnormal{\textbf{(H.B)(b)}}} follows from~\eqref{ineq:hnorm} trivially with the penalty contribution $p_h(\bullet,\bullet)$.

\emph{Verification of~\hyperlink{HC}{\textnormal{\textbf{(H.C)}}}.} A  Cauchy inequality and its discrete version lead to
\begin{multline} 
    a_\mathrm{pw}(v_1,w_1)\leq \sum_{K \in \mathcal{T}}\|\nabla v_1\|_{L^2(K)}\|\nabla w_1\|_{L^2(K)} \leq\\ \Big(\sum_{K\in \mathcal{T}}\|\nabla v_1\|^2_{L^2(K)}\Big)^{1/2}\Big(\sum_{K\in \mathcal{T}}\|\nabla w_1\|^2_{L^2(K)}\Big)^{1/2}= \|v_1\|_h\|w_1\|_h,
\end{multline}
with $\|\bullet\|_\mathrm{pw}\leq \|\bullet\|_h$ from~\hyperlink{HB}{\textnormal{\textbf{(H.B)(b)}}}. An application of trace inequality (see Lemma~\ref{lem:Trace}\rm{(a)}) with $r=0$ and $\zeta=\nabla_\mathrm{pw}{v_1}_{\vert K_\pm}$  gives $\|\nabla_\mathrm{pw}{v_1}_{\vert K_\pm}\|_{L^2(E)}\leq \mathrm{C_{tr}}h_{K_\pm}^{-1/2}\|\nabla_\mathrm{pw} {v_1}_{\vert K_\pm}\|_{L^2(K_{\pm})}.$ Thus,
\begin{align*}
 \|\langle\nabla_\mathrm{pw}v_1\rangle_E\|_{L^2(E)}^2\leq\frac{1}{2}\mathrm{C_{tr}}^2(h_{K_+}^{-1}\|\nabla_\mathrm{pw} {v_1}_{\vert K_+}\|^2_{L^2(K_+)}+h_{K_-}^{-1}\|\nabla_\mathrm{pw} {v_1}_{\vert K_-}\|^2_{L^2(K_-)}).
\end{align*}
Multiply the above displayed inequality  throughout by $h_E, $ use the shape regularity $h_E\lesssim h_{K_\pm},$ and sum over $E \in \mathcal{E}$ to get
\begin{align} \label{ineq:Ctr}
    \sum_{E\in \mathcal{E}}h_E\|\langle\nabla_\mathrm{pw}v_1\rangle_E\|_{L^2(E)}^2\leq \frac{1}{2}\mathrm{C_{tr}}^2\sum_{K\in \mathcal{T}}\|\nabla_\mathrm{pw} v_1\|^2_{L^2(K)}=\frac{1}{2}\mathrm{C_{tr}}^2\|v_1\|_\mathrm{pw}^2.
\end{align}
Cauchy inequality applied to $\mathcal{J}_\mathrm{G}(v_1,w_1)$  leads to 
\begin{align} \label{ineq:H2dG}
    \mathcal{J}_\mathrm{G}(v_1,w_1)&\leq \sum_{E\in \mathcal{E}}\|[w_1]\|_{L^2(E)}\|\langle\nabla_\mathrm{pw}v_1\rangle_E\|_{L^2(E)}\nonumber\\&\leq\Big( \sum_{E\in \mathcal{E}}\frac{\gamma_\mathrm{IP}}{h_E}\|[w_1]\|_{L^2(E)}^2\Big)^{1/2}\Big( \sum_{E\in \mathcal{E}}\frac{h_E}{\gamma_\mathrm{IP}}\|\langle\nabla_\mathrm{pw}v_1\rangle_E\|_{L^2(E)}^2\Big)^{1/2} 
    \nonumber\\&\leq \frac{\mathrm{C_{tr}}}{\sqrt{2\gamma_\mathrm{IP}}}p_\mathrm{dG}(w_1,w_1)^{1/2}\|v_1\|_\mathrm{pw},
\end{align}
with definition of $p_\mathrm{dG}(\bullet,\bullet)$ and~\eqref{ineq:Ctr} in the last step. Thus, $b_h(v_1,w_1)\leq \mathrm{M}_b\|v_1\|_h\|w_1\|_h$ from~\eqref{ineq:hnorm} and~\hyperlink{HB}{\textnormal{\textbf{(H.B)(b)}}} with $\mathrm{M}_b=\sqrt{2}\mathrm{C_{tr}}/\sqrt{\gamma_\mathrm{IP}}.$ Again, apply Cauchy inequality to $p_h(\bullet,\bullet)$ to get 
\begin{multline*}
p_h(v_1,w_1)=\sum_{E \in\mathcal{E}}\int_E\frac{\gamma_\mathrm{IP}}{h_E}[v_1]_E[w_1]_E\mathrm{~d}s\leq\\ \Big( \sum_{E\in \mathcal{E}}\frac{\gamma_\mathrm{IP}}{h_E}\|[v_1]\|_{L^2(E)}^2\Big)^{1/2}\Big( \sum_{E\in \mathcal{E}}\frac{\gamma_\mathrm{IP}}{h_E}\|[w_1]\|_{L^2(E)}^2\Big)^{1/2}=\|v_1\|_h\|w_1\|_h,
 \end{multline*}
with $p_\mathrm{dG}(\bullet,\bullet)^{1/2}\leq \|\bullet\|_\mathrm{dG}.$ Thus,~\hyperlink{HC}{\textnormal{\textbf{(H.C)(a)}}} holds with $M=\eta(1+M_b+1).$ For~\hyperlink{HC}{\textnormal{\textbf{(H.C)(b)}}}, substitute $v_1=w_1$ in~\eqref{ineq:H2dG}, apply Young's inequality, and obtain the coercivity of $a_h(\bullet,\bullet)$ using~\eqref{ineq:hnorm} with $\beta=\mathrm{min}\{1-2\epsilon,1-\mathrm{C_{tr}}^2/\epsilon\gamma_\mathrm{IP}\}$ for $\epsilon\in (0,1/2)$.

\emph{Verification of~\hyperlink{HD}{\textnormal{\textbf{(H.D)}}}.}  The definition of $\|\bullet\|_\mathrm{dG}$, adding and subtracting $v$ in its $\|\bullet\|_\mathrm{pw}$ and penalty term, with AM--GM inequality on the former and the fact that $[v]_E=0=[I_\mathrm{CR}v_1]_E$ on the latter  lead to
\begin{align} \label{ineq:hd}
    \|(1-I_\mathrm{CR})v_1\|^2_{\rm dG}\leq 2\|v-v_1\|^2_\mathrm{pw}+2\|v-I_\mathrm{CR}v_1\|^2_\mathrm{pw}+\sum_{E \in \mathcal{E}}\int_E \frac{\gamma_\mathrm{IP}}{h_E}[v-v_1]_E^2\mathrm{~d}s.
\end{align}
The orthogonality property of $I_\mathrm{CR}$ i.e., $\nabla_{\mathrm{ pw}} I_{\mathrm{ CR}}v_1=\Pi_0 \nabla v_1$ and   since $\nabla v_1$ being a constant vector, $\Pi_0\nabla v_1=\nabla v_1$ show 
\begin{align*}
    \|v-I_\mathrm{CR}v_1\|^2_\mathrm{pw}=\|\nabla_\mathrm{pw}(v-I_\mathrm{CR}v_1)\|^2=\|\nabla(v-v_1)\|^2=\|v-v_1\|^2_\mathrm{pw}.
\end{align*}
This in~\eqref{ineq:hd} leads to~\hyperlink{HD}{\textnormal{\textbf{(H.D)}}} with $\Lambda_\mathrm{CR}=2.$  

\emph{Verification of~\hyperlink{HE}{\textnormal{\textbf{(H.E)}}}.} Similar arguments work as in Section~\ref{subsubsec:CR}.

\emph{Verification of~\hyperlink{hyp:H_1}{\textnormal{(H.1)}}.} This is trivial with the  choice of $v_h=v_1,w_h=w_1 \in P_1(\mathcal{T}),$ and the  same arguments as in Section~\ref{subsubsec:CR}.

\emph{Verification of~\hyperlink{hyp:H_2}{\textnormal{(H.2)}}.} Set $v=v_1+v_\mathrm{CR},\;w=w_1+w_\mathrm{CR}\in P_1(\mathcal{T}).$ 
Cauchy inequality to $\mathcal{J}_\mathrm{G}(v,w)$  leads to 
\begin{align*} 
    \mathcal{J}_\mathrm{G}(v,w)&\leq \sum_{E\in \mathcal{E}}\|[w]\|_{L^2(E)}\|\langle\nabla_\mathrm{pw}v\rangle_E\|_{L^2(E)}\\&\leq\Big( \sum_{E\in \mathcal{E}}\frac{\gamma_\mathrm{IP}}{h_E}\|[w]\|_{L^2(E)}^2\Big)^{1/2}\Big( \sum_{E\in \mathcal{E}}\frac{h_E}{\gamma_\mathrm{IP}}\|\langle\nabla_\mathrm{pw}v\rangle_E\|_{L^2(E)}^2\Big)^{1/2}\nonumber 
    \leq \frac{\mathrm{C_{tr}}}{\sqrt{2\gamma_\mathrm{IP}}}p_\mathrm{dG}(w,w)^{1/2}\|v\|_\mathrm{pw},
\end{align*}
with the definition of $p_\mathrm{dG}(\bullet,\bullet)$ and the trace inequality (see Lemma~\ref{lem:Trace}\rm{(a)}) with $r=0$ and $\zeta=\nabla_\mathrm{pw}{v}_{\vert K_\pm}$ using similar arguments as in~\eqref{ineq:Ctr} in the last step. Thus, $b_h(v,w)\leq \mathrm{M}_b\|v\|_\mathrm{dG}\|w\|_\mathrm{dG}$ from~\eqref{ineq:hnorm} and~\hyperlink{HB}{\textnormal{\textbf{(H.B)(b)}}} with $\mathrm{M}_b=\sqrt{2}\mathrm{C_{tr}}/\sqrt{\gamma_\mathrm{IP}}.$

\emph{Verification of~\hyperlink{hyp:H_3}{\textnormal{(H.3)}}.} The fact that $\int_E[v_\mathrm{CR}]_E\mathrm{~d}s=0$ and the constant $\langle \nabla_{\mathrm{pw}}v_\mathrm{CR}\rangle_E$ on an edge $E$ for all $v_\mathrm{CR}\in S$ result in 
\begin{align*}
\mathcal{J}_\mathrm{G}(v_\mathrm{CR},w_\mathrm{CR})=\sum_{E \in \mathcal{E}}\int_E [w_\mathrm{CR}]_E \langle \nabla_\mathrm{pw}v_\mathrm{CR}\rangle_E \cdot\nu_E\mathrm{~d}s=\sum_{E \in \mathcal{E}}\Big(\int_E [w_\mathrm{CR}]_E \mathrm{~d}s\Big) \langle \nabla_\mathrm{pw}v_\mathrm{CR}\rangle_E\cdot \nu_E=0.
\end{align*}
 Therefore,  $b_h(v_\mathrm{CR},w_\mathrm{CR})=-\mathcal{J}_\mathrm{G}(w_\mathrm{CR},v_\mathrm{CR})-\mathcal{J}_\mathrm{G}(v_\mathrm{CR},w_\mathrm{CR})=0.$

 \emph{Verification of~\hyperlink{hyp:H_4}{\textnormal{(H.4)}}.}  The fact that $[v-v_1]_E=-[v_1]_E$ and $[w-w_1]_E=-[w_1]_E$ due to $[v]_E=0=[w]_E$ on an interior edge $E$ lead to $p_h(v-v_1,w-w_1)=p_h(v_1,w_1).$ This and Cauchy inequality result in
 \begin{multline*}
p_h(v_1,w_1)=\sum_{E \in\mathcal{E}}\int_E\frac{\gamma_\mathrm{IP}}{h_E}[v-v_1]_E[w-w_1]_E\mathrm{~d}s\leq\\ \Big( \sum_{E\in \mathcal{E}}\frac{\gamma_\mathrm{IP}}{h_E}\|[v-v_1]\|_{L^2(E)}^2\Big)^{1/2}\Big( \sum_{E\in \mathcal{E}}\frac{\gamma_\mathrm{IP}}{h_E}\|[w-w_1]\|_{L^2(E)}^2\Big)^{1/2}=\|v-v_1\|_\mathrm{dG}\|w-w_1\|_\mathrm{dG},
 \end{multline*}
with $p_\mathrm{dG}(\bullet,\bullet)^{1/2}\leq \|\bullet\|_\mathrm{dG}$ and $\Lambda_c=1.$

\emph{Verification of~\hyperlink{hyp:H_5}{\textnormal{(H.5)}}.} The boundedness of $a_\mathrm{pw}(\bullet,\bullet)$ from~\hyperlink{hyp:H_1}{\textnormal{(H.1)}}, $\|\bullet\|_\mathrm{pw}\leq \|\bullet\|_\mathrm{dG},$ and~\hyperlink{HD}{\textnormal{\textbf{(H.D)}}}  yield 
\begin{align*} 
    a_\mathrm{pw}(v_\mathrm{CR},(1-I_\mathrm{CR})w_1)\leq \mathrm{M_a}\|v_\mathrm{CR}\|_\mathrm{pw}\|(1-I_\mathrm{CR})w_1\|_\mathrm{pw}\leq 2\mathrm{M_a}\|v_\mathrm{CR}\|_\mathrm{pw}\|w-w_1\|_\mathrm{dG}.
\end{align*}
The fact that $\int_E[v_\mathrm{CR}]_E\mathrm{~d}s=0,$  the constant $\langle \nabla_{\mathrm{pw}}(1-I_\mathrm{CR})w_1\rangle_E$ using the orthogonality property  $\nabla_{\mathrm{ pw}} I_{\mathrm{ CR}}w_1=\Pi_0 \nabla w_1,$ and $\Pi_0\nabla w_1=\nabla w_1$  result in 
\begin{align*} 
\mathcal{J}_\mathrm{G}((1-I_\mathrm{CR})w_1,v_\mathrm{CR})=\sum_{E \in \mathcal{E}}\Big(\int_E [v_\mathrm{CR}]_E \mathrm{~d}s\Big) \langle \nabla_\mathrm{pw}(1-I_\mathrm{CR})w_1 \rangle_E \cdot\nu_E=0.
\end{align*}
Cauchy inequality applied to $\mathcal{J}_\mathrm{G}(v_\mathrm{CR},(1-I_\mathrm{CR})w_1),$~\hyperlink{HD}{\textnormal{\textbf{(H.D)}}}, and the trace inequality (see Lemma~\ref{lem:Trace}\rm{(a)}) with $r=0$ and $\zeta=\nabla_\mathrm{pw}{v_\mathrm{CR}}_{\vert K_\pm}$ using similar arguments as in~\eqref{ineq:Ctr} lead to 
\begin{align*} 
    \mathcal{J}_\mathrm{G}((v_\mathrm{CR},(1-I_\mathrm{CR})w_1)&\leq \sum_{E\in \mathcal{E}}\|[(1-I_\mathrm{CR})w_1]\|_{L^2(E)}\|\langle\nabla_\mathrm{pw}v_\mathrm{CR}\rangle_E\|_{L^2(E)}\\ &\leq\Big( \sum_{E\in \mathcal{E}}\frac{\gamma_\mathrm{IP}}{h_E}\|[(1-I_\mathrm{CR})w_1]\|_{L^2(E)}^2\Big)^{1/2}\Big( \sum_{E\in \mathcal{E}}\frac{h_E}{\gamma_\mathrm{IP}}\|\langle\nabla_\mathrm{pw}v_\mathrm{CR}\rangle_E\|_{L^2(E)}^2\Big)^{1/2}\\ &\leq \frac{\mathrm{C_{tr}}}{\sqrt{2\gamma_\mathrm{IP}}}p_\mathrm{dG}(w-w_1,w-w_1)^{1/2}\|v_\mathrm{CR}\|_\mathrm{pw} \leq \frac{\mathrm{C_{tr}}}{\sqrt{2\gamma_\mathrm{IP}}}\|w-w_1\|_\mathrm{dG}\|v_\mathrm{CR}\|_\mathrm{pw},
\end{align*}
with the definition of $p_\mathrm{dG}(\bullet,\bullet)$ and  $p_\mathrm{dG}(\bullet,\bullet)^{1/2}\leq \|\bullet\|_\mathrm{dG}$   in the last step. Combining all yields~\hyperlink{hyp:H_5}{\textnormal{(H.5)}}  by setting $v=0$ and $\displaystyle\Lambda_\mathrm{dc}=2\mathrm{M_a}+\frac{\mathrm{ C_{tr}}}{\sqrt{2\gamma_\mathrm{IP}}}$.



\section{Numerical experiments}
\label{sec:numerical_experiments}

We use a manufactured solution with a known source term to assess the spatial and temporal convergence of 
Crouzeix--Raviart finite element method (CRFEM) and the piecewise
linear symmetric interior penalty discontinuous Galerkin method
(SIPG--dG). In all experiments, the temporal derivative is discretised using a backward Euler method. 
We employ a uniform triangular mesh $\mathcal T$ of
$\Omega=(0,1)^2$ obtained by dividing each square in an 
$N \times N$ grid into two triangles. We solve the nonlinear system at
each time level with a Newton's method. The modified load $\langle f,Qv_h\rangle$ in
Theorem~\ref{thrm:FDEA} accommodates rough sources and requires
the computationally intensive construction of the smoother $Q,$ and hence is omitted in the computations. Instead, we employ a smooth source term $f$ and the classical evaluation $(f, v_h).$

\subsection{Manufactured solution}\label{sec:manufactured}

Consider the semilinear parabolic problem
\begin{equation}\label{eq:num_manufactured_problem}
\begin{aligned}
\partial_t u-\Delta u+\sin(u)
&=f
&&\text{in }(0,T]\times\Omega,\\
u
&=0
&&\text{on }(0,T]\times\partial\Omega,\\
u(0,\bullet)
&=u_0
&&\text{in }\Omega.
\end{aligned}
\end{equation}
The exact solution is prescribed as
$u(t,x,y)=e^{-t}x(1-x)y(1-y)$, with the corresponding
initial condition $u_0(x,y)=x(1-x)y(1-y)$.
Substitution into~\eqref{eq:num_manufactured_problem} yields
the source term
\begin{align*}
f(t,x,y)
={}&-e^{-t}x(1-x)y(1-y)
+2e^{-t}\bigl[x(1-x)+y(1-y)\bigr]\\
&+\sin\bigl(e^{-t}x(1-x)y(1-y)\bigr).
\end{align*}
The reaction $\mathfrak g(s)=\sin(s)$ is globally Lipschitz
with Lipschitz constant one. At $T=0.5$, set $e_h^M=u_h^M-u(T,\bullet)$, where $u_h^M$ is the discrete solution at $t_{M} = T = M\tau$ with $M \in \mathbb{N}$.
We measure the error in the $L^2$ norm $\|\bullet\|$ and the
discrete energy norm $\|\bullet\|_h$. The energy norm is the
broken $H^1$ seminorm for CRFEM and includes the penalty--weighted
jump terms for SIPG--dG. The smooth benchmark has the reference bounds
\begin{equation}\label{eq:num_expected_rates}
\|e_h^M\|\lesssim h^2+\tau
\qquad\text{and}\qquad
\|e_h^M\|_h\lesssim h+\tau.
\end{equation}

\medskip
\noindent
\emph{Spatial convergence.}
We set $\tau=h^2$ in~\eqref{eq:num_expected_rates}, which gives
$\|e_h^M\|\lesssim h^2$ and $\|e_h^M\|_h\lesssim h$. Both methods exhibit second--order convergence in $L^2$ and
first--order convergence in the discrete energy norm
(Tables~\ref{tab:num_spatial_cr} and~\ref{tab:num_spatial_dg}), which is in agreement with the theoretical predictions. 

\begin{table}[htbp]
\centering
\small
\renewcommand{\arraystretch}{1.3}
\setlength{\tabcolsep}{3pt}

\begin{minipage}[t]{0.48\textwidth}
\centering
\caption{CRFEM, spatial}
\label{tab:num_spatial_cr}

\begin{tabularx}{\linewidth}{|c|Y|c|Y|c|}
\hline
$N$ & $\|e_h^M\|_h$ & Rate & $\|e_h^M\|$ & Rate \\ \hline
4  & 2.8079e-2 & --   & 1.4252e-3 & --   \\ \hline
8  & 1.4267e-2 & 0.98 & 3.7320e-4 & 1.93 \\ \hline
16 & 7.1629e-3 & 0.99 & 9.4527e-5 & 1.98 \\ \hline
32 & 3.5852e-3 & 1.00 & 2.3712e-5 & 2.00 \\ \hline
\end{tabularx}
\end{minipage}
\hfill
\begin{minipage}[t]{0.48\textwidth}
\centering
\caption{SIPG--dG, spatial}
\label{tab:num_spatial_dg}

\begin{tabularx}{\linewidth}{|c|Y|c|Y|c|}
\hline
$N$ & $\|e_h^M\|_h$ & Rate & $\|e_h^M\|$ & Rate \\ \hline
4  & 3.5784e-2 & --   & 2.4196e-3 & --   \\ \hline
8  & 1.8097e-2 & 0.98 & 6.8689e-4 & 1.82 \\ \hline
16 & 9.0327e-3 & 1.00 & 1.8080e-4 & 1.93 \\ \hline
32 & 4.5043e-3 & 1.00 & 4.6219e-5 & 1.97 \\ \hline
\end{tabularx}
\end{minipage}
\end{table}

\medskip
\noindent
\emph{Temporal convergence.}
Here, we set $\tau=h/10.$ Since $h\approx\tau$, \eqref{eq:num_expected_rates} gives
\[
\|e_h^M\|\lesssim \tau^2+\tau\lesssim\tau
\qquad\text{and}\qquad
\|e_h^M\|_h\lesssim\tau.
\]
Thus, the reference order in $\tau$ is one in both norms.
Tables~\ref{tab:num_temporal_cr} and~\ref{tab:num_temporal_dg}
show that discrete energy norm rate is linear, while the
$L^2$ rate is quadratic. The linear convergence in the discrete energy norm is in agreement with the predicted rate $\|e_h^M\|_h\lesssim\tau.$ The improved quadratic $L^2$ rate can be possibly attributed to
the smoothness of the manufactured solution. Establishing this
connection rigorously requires further analysis, which the
authors are currently pursuing in an ongoing study.

\begin{table}[h!]
\centering
\small
\renewcommand{\arraystretch}{1.3}
\setlength{\tabcolsep}{3pt}

\begin{minipage}[t]{0.48\textwidth}
\centering
\caption{CRFEM, temporal}
\label{tab:num_temporal_cr}

\begin{tabularx}{\linewidth}{|c|Y|c|Y|c|}
\hline
$\tau$ & $\|e_h^M\|_h$ & Rate & $\|e_h^M\|$ & Rate \\ \hline
2.5000e-2 & 2.8064e-2 & --   & 1.4194e-3 & --   \\ \hline
1.2500e-2 & 1.4266e-2 & 0.98 & 3.7277e-4 & 1.93 \\ \hline
6.2500e-3 & 7.1631e-3 & 0.99 & 9.4840e-5 & 1.97 \\ \hline
3.1250e-3 & 3.5853e-3 & 1.00 & 2.4012e-5 & 1.98 \\ \hline
\end{tabularx}
\end{minipage}
\hfill
\begin{minipage}[t]{0.48\textwidth}
\centering
\caption{SIPG--dG, temporal}
\label{tab:num_temporal_dg}

\begin{tabularx}{\linewidth}{|c|Y|c|Y|c|}
\hline
$\tau$ & $\|e_h^M\|_h$ & Rate & $\|e_h^M\|$ & Rate \\ \hline
3.3333e-2 & 3.5783e-2 & --   & 2.4543e-3 & --   \\ \hline
1.7241e-2 & 1.8097e-2 & 0.98 & 6.9287e-4 & 1.83 \\ \hline
8.7719e-3 & 9.0326e-3 & 1.00 & 1.8038e-4 & 1.94 \\ \hline
4.3860e-3 & 4.5043e-3 & 1.00 & 4.5148e-5 & 2.00 \\ \hline
\end{tabularx}
\end{minipage}
\end{table}

\medskip \noindent \textbf{Data availability.} Authors ensure the availability of codes used in this article. Any data, specifically, Matlab codes generated during and/or analysed during the current study will be made available on request.

\medskip \noindent \textbf{Declaration.} Authors declare no conflict of interest.

\appendix
\section{Standard Classical Results}

\begin{appthm}\rm{\textbf{(Existence of orthonormal basis).(\cite{EvansPDEs}, Theorem 1, p. 355)}}\label{SCR:IntroPDEGBFolland} Suppose that $\mathcal{L}$ is a strongly elliptic operator of order $2\mathrm{m}$ on $\widebar{\Omega}$ which is also self--adjoint. Then, there is a orthonormal basis $(\phi_j)_{j\geq 1}$ of $L^2(\Omega),$ where $\phi_j\in H_0^\mathrm{m}(\Omega)$ is an eigenfunction corresponding to  eigenvalue $\lambda_j$ in $\Omega$ and satisfy the homogeneous Dirichlet condition $\partial_n^i\phi_j=0$ on $\partial\Omega$ for $0\leq i\leq \mathrm{m}-1.$
\end{appthm}
\begin{appthm}\rm{\textbf{(Gronwall's inequality).\label{ref:GI}(\cite{ODE_DS}, Lemma 2.7, p. 42)}} Suppose $\psi(t)$ satisfies 
\begin{align*}
    \psi(t)\leq \alpha(t)+\int_0^t\beta(s)\psi(s)\mathrm{~d}s, \;\; t\in[0,T],
\end{align*}
with $\alpha(t)\in \mathbb{R}, \beta(t)\geq 0$  and $\alpha(s)\leq \alpha(t)$ for $s\leq t,$ then
\begin{align*}
    \psi(t)\leq \alpha(t)\exp\bigg(\int_0^t\beta(s)\mathrm{~d}s\bigg), \;\; t \in[0,T].
\end{align*}
\end{appthm}
\begin{appthm}\rm{\textbf{(Banach--Alaoglu theorem).(\cite{FASSPDE}, Theorem 2.2.1(ii), p. 66)}} \label{SCR:FASSPDE}The closed unit ball $B_E=\{f \in E^*:\|f\|\leq 1\}$ is compact in the weak * topology.
 \end{appthm}
 \begin{appthm}\rm{
 \textbf{(Aubin--Lions--Simon compactness theorem).(\cite{MathtoolInNS}, Theorem II 5.16 p. 102)}} \label{SCR:MathtoolInNS} Suppose that $X\hookrightarrow Y \hookrightarrow Z$ are Banach spaces, where $X$ and $Z$ are reflexive and $X$ is compactly embedded in $Y.$ If the functions $u_n:(0,T)\to X$ are such that $(u_n)_{n\geq 1}$ is uniformly bounded in $L^2(0,T;X)$ and $(\partial_tu_n)_{n\geq1}$ is uniformly bounded in $L^p(0,T;Z),$ where $1\leq p\leq \infty.$ Then, there is a subsequence that converges strongly in $L^2(0,T;Y).$
 \end{appthm}
 \begin{appthm}\rm{
 \textbf{(Lions--Magenes theorem).(\cite{TRou}, Theorem 7.3, p. 191)}} \label{SCR:TRou} Suppose that $V\hookrightarrow H\equiv H^*\hookrightarrow V^*$ is a Gelfant triple, $1< p < \infty$ and $p^*=p/(p-1)$ is the conjugate exponent of $p.$ Define the space $$W^{1,p,p^*}(0,T;V,V^*)=\{u\in L^p(0,T;V): \frac{du}{dt}\in L^{p^*}(0,T;V^*) \}.$$ Then, the embedding $W^{1,p,p^*}(0,T;V,V^*)\hookrightarrow \mathcal{C}([0,T]; H)$ is continuous.
 \end{appthm}
 \begin{appthm}\rm{
 \textbf{(Elliptic regularity).(\cite{Ell_reg}, Equation 4.1,  p. 16 )}} \label{SCR:Ell_reg} Let $\Omega\subset \mathbb{R}^2$ be a planar bounded Lipschitz domain with polygonal boundary $\partial\Omega.$ Let $0<\sigma\leq 1$ and $0<\mathrm{C_{reg}}<\infty$ such that for any  $F\in H^{-s}(\Omega)$ with $\mathrm{m}-\sigma\leq s \leq \mathrm{m} ,$ the weak solution $z\in V=H_0^\mathrm{m}(\Omega)$ to the problem $(-1)^\mathrm{m}\Delta ^\mathrm{m}z=F$ satisfies $z\in V\cap H^{2\mathrm{m}-s}(\Omega)$ and 
\begin{align*}
    \|z\|_{H^{2\mathrm{m}-s}(\Omega)}\leq \mathrm{C_{reg}}(s)\|F\|_{H^{-s}(\Omega)}.
\end{align*}
\end{appthm}
{\begin{appthm}\rm{\textbf{(Application of Hahn--Banach Theorem).(\cite{FASSPDE}, Corollary 1.3,1.4)}} \label{SCR:Appl_HB} 
 Suppose that $E$ is a normed linear space with norm $\|\bullet\|_E$ and $E^*$ is the topological dual of $E$ endowed with the dual norm defined by $\|\ell\|_{E^*}:=\sup_{x \in E,\|x\|=1}|\ell(x)|$ for $\ell \in E^*.$ Then, for every $x \in E,$ it holds $\|x\|_E=\sup_{\ell \in E^*,\|\ell\|_{E^*}=1}|\ell(x)|.$ Moreover, corresponding to $x \in E, $ there exists some $\ell_x\in E^*$ with $\ell_x(x)=\|x\|_E$ and $\|\ell_x\|_{E^*}=1.$
 \end{appthm}
 \begin{appthm}
 \rm{\textbf{(Lax--Milgram). (\cite{BrennerScottFiniteEl}, Theorem 2.7.7, p. 62)}} \label{SCR:LM}Given a Hilbert space $(V,(\bullet,\bullet)),$ a continuous, coercive bilinear form $a(\bullet,\bullet)$ and a continuous linear functional $F\in V',$ there exists a unique $u\in V$ such that $a(u,v)=F(v) \ \forall v\in V.$
 \end{appthm}
 \begin{appthm}
 \rm{\textbf{(Consequence of Brouwer Fixed Point theorem).(\cite{Topisin_FA_Kesavan}, Theorem 5.2.5 p. 238)}} \label{SCR:Topisin_FA_Kesavan} Let $H$ be a finite dimensional Hilbert space with inner product $(\bullet,\bullet)_H$ and induced norm $\|\bullet\|_H.$ Let $F$ be a continuous mapping from $H$ into itself and be such that $\big(F(\zeta),\zeta\big)_H>0$ for all $\zeta \in H$ with $\|\zeta\|_H=\mathrm{R}>0.$ Then, there exists $\zeta^*\in H$ with $\|\zeta^*\|_H\leq \mathrm{R}$ such that $F(\zeta^*)=0.$
 \end{appthm}
\begin{appthm}
 \rm{\textbf{(Discrete Gronwall's inequality).\label{ref:DGI}(\cite{Vidal}, Lemma 10.5, p. 175)}} Assume that $w_n,n\geq 0,$ satisfy
\begin{align*}
    w_n \leq \alpha_n+\sum_{k=0}^{n-1}\beta_kw_k, \;\;\; \text{for }\;\; n\geq 0,
\end{align*}
where $\alpha_n$ is nondecreasing and $\beta_n\geq 0.$ Then, $w_n\leq \alpha_n\exp\Big(\sum_{k=0}^{n-1}\beta_k\Big).$
\end{appthm}



\printbibliography

\end{document}